\documentclass[10pt]{amsart}
\usepackage[latin1]{inputenc}  \usepackage[T1]{fontenc}
\usepackage{amscd, amsmath, amsthm, amssymb, amsfonts}
\usepackage{graphicx}
\usepackage{mathrsfs, mathtools}
\usepackage[all]{xy}
\usepackage[pagebackref]{hyperref}

\hypersetup{
    colorlinks,
    linkcolor={blue!50!black},
    citecolor={blue!50!black},
    urlcolor={blue!80!black}}
\usepackage{xcolor}
\usepackage{braket}
\usepackage{cancel}
\usepackage[mathscr]{eucal}
\usepackage{ytableau}
\usepackage{tikz}
\usetikzlibrary{math,intersections,spath3,calc}

\let\oldtocsection=\tocsection
\let\oldtocsubsection=\tocsubsection

\renewcommand{\tocsection}[2]{\hspace{0em}\oldtocsection{#1}{#2}}
\renewcommand{\tocsubsection}[2]{\hspace{2em}\oldtocsubsection{#1}{#2}}

\makeatletter\usepackage{microtype}\g@addto@macro\@verbatim{\microtypesetup{activate=false}}\makeatother%

\theoremstyle{plain}
\newtheorem{theorem}{Theorem}[section]
\newtheorem*{theorem*}{Theorem}
\newtheorem{lemma}[theorem]{Lemma}
\newtheorem{proposition}[theorem]{Proposition}
\newtheorem*{proposition*}{Proposition}

\newtheorem{corollary}[theorem]{Corollary}

\theoremstyle{definition}
\newtheorem{definition}[theorem]{Definition} 
 
\newtheorem{listnot}[theorem]{List} 
\newtheorem{example}[theorem]{Example}

\newtheorem{setting}[theorem]{Setting} 
\newtheorem{construction}[theorem]{Construction}

\theoremstyle{remark}
\newtheorem{remark}[theorem]{Remark}

\newtheorem{step}{Step}

\theoremstyle{plain}

\newtheorem*{thm*}{Th\'{e}or\`{e}me}

\theoremstyle{definition}

\numberwithin{equation}{section}

\definecolor{mypink}{HTML}{CC6677}

\definecolor{myblue}{HTML}{88CCEE}

\definecolor{mybluetext}{HTML}{21A0DF}

\definecolor{mygelb}{HTML}{DDCC77}

\definecolor{mygelbtext}{HTML}{CDB438}

\definecolor{mygreen}{HTML}{41540B}

\newcommand\OO{{\mathcal{O}}}

\newcommand\CC{{\mathbb{C}}}
\newcommand\FF{{\mathbb{F}}}
\newcommand\KK{{\mathbb{K}}}
\newcommand\NN{{\mathbb{N}}}
\newcommand\PP{{\mathbb{P}}}
\newcommand\QQ{{\mathbb{Q}}}
\newcommand\RR{{\mathbb{R}}}
\newcommand\ZZ{{\mathbb{Z}}}

\newcommand\Amp{{\rm Amp}} 
 \newcommand\Aut{{\rm Aut}} 
 
\newcommand\Bigc{{\rm Big}} 
\newcommand\Eff{{\rm Eff}} 
\newcommand\Effp{{\rm Eff}^{+}} 
\newcommand\Pseff{\overline{{\rm Eff}}}

\newcommand\NE{\overline{{\rm NE}}}  
\newcommand\Nef{{\rm Nef}}
\newcommand\Nefe{{\rm Nef}^e} \newcommand\Nefp{{\rm Nef}^{+}} 

\newcommand\Mov{\overline{{\rm Mov}}}
\newcommand\Move{\overline{{\rm Mov}}^e}

\newcommand\Movp{{\rm Mov}^{+}}
\newcommand\Movo{{\rm Mov}^{\circ}}

\newcommand\Exc{{\rm Exc}}

\newcommand\id{{\rm id}}
\newcommand\ri{{\rm ri}}

\DeclareRobustCommand{\looongrightarrow}{%
\DOTSB\relbar\joinrel\relbar\joinrel\relbar\joinrel\relbar\joinrel\rightarrow
}

\DeclareRobustCommand{\looongleftarrow}{%
\leftarrow\DOTSB\joinrel\relbar\joinrel\relbar\joinrel\relbar\joinrel\relbar\joinrel\relbar
}

\newcommand{\ol}{\overline}

\newcommand{\vast}{\bBigg@{4}}
\newcommand{\Vast}{\bBigg@{5}}

\newcommand{\bA}{\mathbf{A}}
\newcommand{\bB}{\mathbf{B}}

\newcommand{\cC}{\mathcal{C}}

\newcommand{\cK}{\mathcal{K}}

\newcommand{\cN}{\mathcal{N}}
\newcommand{\cO}{\mathcal{O}}

\newcommand{\BC}{\mathrm{BC}}

\newcommand{\Ext}{\mathrm{Ext}}

\newcommand{\Ind}{\mathrm{Ind}}

\newcommand{\op}

\newcommand{\Span}{\mathrm{Span}\,}

\renewcommand{\BC}{\mathrm{BC}}

\newcommand{\colonec}{\mathrel{:=}}
\newcommand{\cnec}{\mathrel{:=}}
\newcommand{\ptimes}{\times_{\mathbb{P}^1}}

\title[Mori cones of minimal models of Schoen threefolds]{The Mori cones of the minimal models of the Schoen threefolds}

	\author{C\'ecile Gachet}
    \address{Fakult\"at f\"ur Mathematik, Ruhr-Universit\"at Bochum, Universit\"atsstr. 150, Postfach IB 45, 44801 Bochum, Germany.}
	\email{cecile.gachet@rub.de}
	
	\author{Long Wang}
	\address{Center for Mathematics and Interdisciplinary Sciences, Fudan University, Shanghai, 200433, China; Shanghai Institute for Mathematics and Interdisciplinary Sciences (SIMIS), Shanghai, 200433, China.}
	\email{wanglll@fudan.edu.cn}

    \thanks{The first author receives support from the DFG TRR 195 - Projektnumber@ 286237555. The second author is supported by the National Natural Science Foundation of China (No. 12401052), the Shanghai Institute for Mathematics and Interdisciplinary Sciences (SIMIS) under the Startup Research Fund (Grant No. 2302-SRFP-2026-0084), and the National Key Research and Development Program of China (No. 2023YFA1010600).}

\begin{document}

	\begin{abstract}
		Schoen threefolds are a class of smooth Calabi--Yau threefolds with Picard number $19$. In our previous work with H.-Y. Lin, and I. Stenger, we proved that each of the many minimal models of a Schoen threefold, has a rational polyhedral nef cone, except for the Schoen threefold itself. Motivated by this result, we now describe the Mori cone of each of these minimal models explicitly by listing its extremal rays with a geometric interpretation. Along the way, we classify all fibrations and all primitive birational contractions of each minimal model in terms of simple combinatorial data. We also provide an explicit description of the Mori cone as a Minkowski sum of smaller cones of geometric origin.
	\end{abstract}
	
	\maketitle

    \thispagestyle{empty}

	\tableofcontents

\section{Introduction}\label{sec_introduction}

    In the 1980s, Mori's celebrated cone theorem popularized the idea that certain natural convex cones capture many of the birational geometric properties of projective varieties. One of these is the so-called Mori cone. When $Z$ is a Fano manifold, the cone theorem shows that the Mori cone $\NE(Z)$ is rational polyhedral; it also gives a one-to-one correspondence between the facets of $\NE(Z)$ and morphisms with connected fibers from $Z$.
    This description of the Mori cone plays a key role in the classification of smooth Fano threefolds \cite{MM81}. More recently, it was deployed together with state-of-the-art birational techniques to obtain an effective bound on the Picard rank of smooth Fano fourfolds \cite{Cas24}: Smooth Fano fourfolds have Picard ranks no greater than $18$.

    Meanwhile, the shape of the Mori cones of most smooth Calabi--Yau varieties remains extremely mysterious, even in dimension $3$. Unlike Fano varieties, Calabi--Yau varieties can have non-polyhedral Mori cones; see \cite{Bo91, GM93, GLW22} for examples. Certain Calabi--Yau threefolds are known to have extremely high Picard rank, as high as 491 in \cite[Section 4.2]{BLMSS20}, and it is extremely difficult to describe a Mori cone in such a high dimensional vector space. Even when a Calani--Yau threefold has a polyhedral Mori cone, it may still be difficult to describe that cone precisely.
    For instance, if $X$ is a Calabi--Yau threefold of Picard rank $2$, we know that its Mori cone $\NE(X)$ is generated by two extremal rays. The work of \cite{Og14} heavily hints at the fact that these two extremal rays must have rational slope, but that remains unproven. 
    
    There are still a few general results giving us some insights on the shape of the Mori cones of numerous examples of Calabi--Yau threefolds. In \cite{Wi92,Wi93}, Wilson shows that the nef cone $\Nef(X)$ of a smooth Calabi--Yau threefold $X$ is sliced out by countably many hyperplanes inside a cone $\cK$ over a cubic; the hyperplanes correspond to primitive birational contractions of $X$ and can only accumulate near the boundary of $\cK$. See also some partial results by Oguiso--Peternell \cite{OP98} and Uehara \cite{Ue04} following up on Wilson's work. In \cite{Ko91}, Koll\'ar presents a natural class of smooth Calabi--Yau varieties with rational polyhedral Mori cones.  He shows that, for a Fano manifold $Z$ of dimension at least $4$, a smooth member $X$ of $|-K_Z|$ is a Calabi--Yau manifold with Mori cone
    $\NE(X)\cong \NE(Z).$ This remark allows to construct examples of Calabi--Yau threefolds with polyhedral Mori cones of Picard rank less than or equal to 18.
    
    Note that a smooth Calabi--Yau threefold $X$ may admit many non-isomorphic minimal models, which all are smooth Calabi--Yau threefolds of the same Picard rank as $X$. But even when we can describe the Mori cone of $X$ in an extremely detailed way, this tells us nothing of the Mori cones of the other minimal models. This kind of situation provides many interesting examples of Calabi--Yau threefolds with large Picard rank and unknown Mori cones.

\medskip

The goal of this paper is to give a detailed description of the Mori cones of certain smooth Calabi--Yau threefolds of Picard rank $19$, called \textit{Schoen threefolds}, and of their numerous minimal models. A Schoen threefold $X$ is a certain fiber product of rational elliptic surfaces; see Construction \ref{setting_Schoen_threefold} for a definition. The nef cone $\Nef(X)$ is described in \cite{GM93}; this description was framed as the first positive evidence for the then freshly formulated Morrison cone conjecture \cite{Mo93}. In particular, its dual, the Mori cone $\NE(X)$ has infinitely many extremal rays. Shortly before then, a skillful paper of Namikawa \cite{Na91} classified the minimal models of a Schoen threefold up to isomorphism and inventoried over $5\cdot 10^{19}$ of them. Using techniques from the minimal model program, we showed in our joint work \cite[Corollary 1.7]{GLSW24} with H.-Y. Lin and I. Stenger that every minimal model of a Schoen threefold, except for the Schoen threefold itself, has a rational polyhedral Mori cone.

\medskip

It is quite remarkable to have so many non-isomorphic minimal models for $X$, all with rational polyhedral Mori cones, and to not be able to describe their geometry intrinsically. Another surprising consequence of \cite{GLSW24} is that there must exist a minimal model of $X$ that admits a primitive divisorial contraction, but by \cite{Na91,GM93}, $X$ itself does not admit any.

As we explain in Section \ref{sec:birnotation}, Namikawa \cite{Na91} constructs a one-to-one correspondence between the minimal models of $X$ and some combinatorial data. One direction is easy to state: Write $X$ as a fiber product of two rational elliptic surfaces $S_1\ptimes S_2$. If we take $r$ disjoint $(-1)$-curves in $S_1$, say $\ell_1,\ldots,\ell_r$, $c$ disjoint $(-1)$-curves in $S_2$, say $m_1,\ldots,m_c$, and a Young diagram $T$ with $r$ rows and $c$ columns, then the elementary modification of $X$ along the following set of disjoint $(-1,-1)$-curves
\[\{\ell_u\ptimes m_v\mid (u,v)\in T\}\]
is a smooth (projective) Calabi--Yau threefold $Y$, and thus a minimal model of $X$. Namikawa also proves that every minimal model of $X$ arises in this way and analyses whether different data can give rise to isomorphic minimal models.

These ideas give rise to a very natural question: Can we describe the geometry of a minimal model $Y$ purely in terms of the corresponding $(-1)$-curves in $S_1$ and $S_2$ and of the Young diagram $T$?
The current paper answers this question affirmatively. In fact, the Mori cone of $Y$ can be fully described in terms of the Young diagram $T$, and of a very small piece of additional information:
In the case when $r=8$, the surface obtained by blowing down the curves $\ell_1,\ldots,\ell_r$ in $S_1$ is isomorphic to $\PP^1\times\PP^1$ or to the Hirzebruch surface $\FF_1$, and a similar dichotomy holds in the case when $c=8$. These different cases will play a role in the classification of the primitive divisorial contractions of $Y$.

\medskip
    
	In order to state our main result, we will need some more notation. Let us introduce two distinguished fibrations of a minimal model $Y$, as well as a few interesting surfaces and curves in $Y$. See also Figure \ref{fig:surfaces_in_model}.

\begin{proposition}[= Section \ref{ssec_distinguished_fibration}, Propositions \ref{prop-ratsections} and \ref{prop_flopped_curves}(1)]\label{prop_summarize}
    Let $X=S_1\ptimes S_2$ be a Schoen threefold. Let $Y$ be a minimal model of $X$ that is not isomorphic to $X$. Let $T$ be the Young diagram associated to $Y$, and let $r$ and $c$ be its number of rows and columns. Let $\ell_1,\ldots,\ell_r$ and $m_1,\ldots,m_c$ be collections of disjoint $(-1)$-curves in $S_1$ and $S_2$ respectively, such that the elementary modification of the curves in  
    $$\{\ell_u\ptimes m_v\mid (u,v)\in T\}$$ is an isomorphism $\alpha\colon X\dashrightarrow Y$ in codimension one. Let $\Sigma_1$ and $\Sigma_2$ denote the surfaces obtained by blowing down $\ell_1,\ldots,\ell_r$ and $m_1,\ldots,m_c$ in $S_1$ and $S_2$ respectively. Then the following hold.
    \begin{itemize}
        \item  $\Sigma_1$ and $\Sigma_2$ are smooth del Pezzo surfaces of degree $r$ and $c$.
        \item For $i=1,2$, the fibration $p_i\colon X\to S_i$ induces a fibration $\pi_i\colon Y\to \Sigma_i$. 
        \item For each $1\le v\le c$, the surface $\Sigma_1^v\cnec \alpha_*(S_1\ptimes m_v)$ is a smooth del Pezzo surface in $Y$ and a rational section of $\pi_1$. It is a section of $\pi_1$ if and only if $v$ labels a column of maximal length $($i.e., of length $r$$)$ in $T$.
        \item Symmetrically, for each $1\le u\le r$, the surface $\Sigma_2^u\cnec \alpha_*(\ell_u\ptimes S_2)$ is a smooth del Pezzo surface in $Y$ and a rational section of $\pi_2$. It is a section of $\pi_2$ if and only if $u$ labels a row of maximal length $($i.e., of length $c$$)$ in $T$.
        \item For $(u,v)\in T$, let $C_{uv}$ be the curve in $Y$ that corresponds to $\ell_u\ptimes m_v$ through the elementary modification $\alpha$. Then the surfaces $\Sigma_2^u$ and $\Sigma_1^v$ are disjoint and $C_{uv}$ intersects each of them transversely in one point.
    \end{itemize}
\end{proposition}

We can now state our first main result. For an isomorphism $\alpha\colon X\to Y$ in codimension $1$ and a curve $B$ in $X$ that is \emph{disjoint from the indeterminacy locus} of $\alpha$, we will write $\alpha(B)$ to denote the image. For a Young diagram $T$ with $r$ rows and $c$ columns, the \emph{complementary diagram} $T^{\vee}$ is defined as the complement of $T$ in the $r\times c$ rectangle. We refer to Section \ref{sec:young} for more detail on $T^{\vee}$ and for the definition of the \emph{block corners} of a Young diagram. See Figure \ref{fig:surfaces_in_model_diagram} for an illustration.
    
    \begin{theorem}\label{th:main}
	Keep the same notation as in Proposition \ref{prop_summarize}. The extremal rays of the Mori cone $\NE(Y)$ are spanned by the following classes of rational curves, each of which corresponds to a primitive birational contraction of $Y$.
    \begin{enumerate}
    \item Corresponding to small contractions: 
    
    \begin{itemize}
    
    \item the curve $C_{uv}$, for every $(u,v)$ labeling a cell of a block corner of $T$;
    
    \item the curve $\alpha(\ell_i\ptimes m_j)$, for every $(i,j)$ labeling a cell of a block corner of $T^{\vee}$;
    
    \item the curve $\alpha(\ell\ptimes m_v)$, for every $(-1)$-curve $\ell$ on $S_1$ that is disjoint from $\ell_1,\ldots, \ell_r$ and every integer $1\le v\le c$ that labels a column of length $r$ of $T$;
    
    \item the curve $\alpha(\ell_u\ptimes m)$, for every $(-1)$-curve $m$ on $S_2$ that is disjoint from $m_1,\ldots, m_c$ and every integer $1\le u\le r$ that labels a row of length $c$ of $T$.
    
    \end{itemize}
    
    \item Corresponding to divisorial contractions:
    \begin{itemize}
    
    \item the image of the curves defining Mori fiber space structures for $\Sigma_1$ under
    $$\NE(\Sigma_1)\cong \NE(\Sigma_1^v)\hookrightarrow\NE(Y),$$
    for every $v$ labeling a column of length $r$ of $T$;
    
    \item the image of the extremal rays defining Mori fiber space structures for $\Sigma_2$ under
    $$\NE(\Sigma_2)\cong \NE(\Sigma_2^u)\hookrightarrow\NE(Y),$$
    for every $u$ labeling a row of length $c$ of $T$.
    \end{itemize}
    \end{enumerate}
	\end{theorem}

In particular, this shows that a minimal model of a Schoen threefold admits a primitive divisorial contraction if and only if the corresponding Young diagram has at least $8$ rows or columns. This explains why it was initially hard to build minimal models with primitive divisorial contractions ``by hand''.

This theorem has several consequences. First, if we de-emphasize the geometric interpretation of each ray, we can give a more concise description of the extremal rays of $\NE(Y)$. 

\begin{corollary}\label{cor_otherpresentation}
Keep the same notation as in Proposition \ref{prop_summarize}. The extremal rays of $\NE(Y)$ can be classified as follows:
    \begin{itemize}
    \item the extremal rays of the cones $\NE(\Sigma_1^v)$, for every $v$ labeling a column of length $r$ in $T$;
    \item the extremal rays of the cones $\NE(\Sigma_2^u)$, for every $u$ labeling a row of length $c$ in $T$;
    \item the extremal rays spanned by the curve classes $[C_{uv}],$ where $(u,v)$ labels a cell of a block corner of $T$;
    \item and the extremal rays spanned by the curve classes $[\ell_i\ptimes m_j],$ where $(i,j)$ labels a cell of a block corner of $T^{\vee}$.
\end{itemize}
\end{corollary}

We illustrate the notation involved in Corollary \ref{cor_otherpresentation} in Figures \ref{fig:surfaces_in_model_diagram}, \ref{fig:surfaces_in_model} below.

\tikzset{
  invclip/.style={
    clip even odd rule,
    overlay,
    insert path={
      [reset cm]
      (-16383.99999pt,-16383.99999pt) rectangle (16383.99999pt,16383.99999pt)
    },
  },
  clip even odd rule/.code={%
    \pgfseteorule
  }
}

\begin{figure}[h!]
\centering
\renewcommand{\arraystretch}{1.7}
\begin{tabular}{ccccc}
& $m_1$ & $m_2$ & $m_3$ & $m_4$\\
\cline{2-5}
$\ell_1$ & \multicolumn{1}{|c|}{} & \multicolumn{1}{|c|}{} & \multicolumn{1}{|c|}{} & \multicolumn{1}{|c|}{\textcolor{red}{$\times$}}\\
\cline{2-5}
$\ell_2$ & \multicolumn{1}{|c|}{} & \multicolumn{1}{|c|}{\textcolor{red}{$\times$}}& \multicolumn{1}{|c|}{\textcolor{red}{$\times$}} & \textcolor{blue}{$\ast$}\\
\cline{2-4}
$\ell_3$ & \multicolumn{1}{|c|}{\textcolor{red}{$\times$}} & \textcolor{blue}{$\ast$}& \textcolor{blue}{$\ast$} &\\
\cline{2-2}
$\ell_4$ & \multicolumn{1}{|c|}{\textcolor{red}{$\times$}} & \textcolor{blue}{$\ast$} & \textcolor{blue}{$\ast$} &\\
\cline{2-2}
\end{tabular}
\caption{A Young diagram $T$, with $r=c=4$ rows and columns.}\label{fig:surfaces_in_model_diagram}

\vspace{1cm}

\begin{tikzpicture}[out=90,in=90,relative]
\def\xv{2.4}
\def\widthellv{0.7}
\def\heightellv{3.6}
\def\yh{1.6}
\def\heightellh{0.4}
\def\widthellh{5.8}
\coordinate (S11) at (-1.5*\xv,0);
\coordinate (S12) at (-0.5*\xv,0);
\coordinate (S13) at (0.5*\xv,0);
\coordinate (S14) at (1.5*\xv,0);
\path[draw, ultra thick, mygreen, fill=mygreen!10, spath/save=pathS11] (S11) ellipse (\widthellv  cm and \heightellv cm);
\path[spath/save=pathS12] (S12) ellipse (\widthellv cm and \heightellv cm);
\path[spath/save=pathS13] (S13) ellipse (\widthellv cm and \heightellv cm);
\path[spath/save=pathS14] (S14) ellipse (\widthellv cm and \heightellv cm);
\coordinate (S21) at (0,1.5*\yh);
\coordinate (S22) at (0,0.5*\yh);
\coordinate (S23) at (0,-0.5*\yh);
\coordinate (S24) at (0,-1.5*\yh);
\path[spath/save=pathS22] (S22) ellipse (\widthellh cm and \heightellh cm);
\path[spath/save=pathS23] (S23) ellipse (\widthellh cm and \heightellh cm);
\path[spath/save=pathS24] (S24) ellipse (\widthellh cm and \heightellh cm);

\begin{scope}
    \begin{pgfinterruptboundingbox}
	\clip[spath/use={transform={scale around={1.1:(S11)}},pathS11}, invclip];
	\clip[spath/use={transform={scale around={1.1:(S12)}},pathS12}, invclip];
	\clip[spath/use={transform={scale around={1.1:(S13)}},pathS13}, invclip];
	\clip[spath/use={transform={scale around={1.1:(S14)}},pathS14}, invclip];
    \end{pgfinterruptboundingbox} 
    \path[draw, ultra thick, mygreen, fill=mygreen!10, spath/save=pathS21] (S21) ellipse (\widthellh cm and \heightellh cm);
\end{scope}

\path [name intersections={of=pathS22 and pathS14}];
\coordinate (R24) at ($ (intersection-2)!.8!(intersection-1) $);
\coordinate (S24) at ($ (intersection-4)!.2!(intersection-3) $);
\path[spath/save=pathR24, red] (R24) -- (intersection-1) -- (intersection-3) -- (S24) -- cycle;
\path[spath/save=pathL24, red] (R24) -- (intersection-2) -- (intersection-4) -- (S24) -- cycle;

\path [name intersections={of=pathS23 and pathS12}];
\coordinate (R32) at ($ (intersection-2)!.2!(intersection-1) $);
\coordinate (S32) at ($ (intersection-4)!.8!(intersection-3) $);
\path[spath/save=pathR32] (R32) -- (intersection-2) -- (intersection-4) -- (S32) -- cycle;
\path[spath/save=pathL32] (R32) -- (intersection-1) -- (intersection-3) -- (S32) -- cycle;

\path [name intersections={of=pathS23 and pathS13}];
\coordinate (R33) at ($ (intersection-2)!.2!(intersection-1) $);
\coordinate (S33) at ($ (intersection-4)!.8!(intersection-3) $);
\path[spath/save=pathR33] (R33) -- (intersection-2) -- (intersection-4) -- (S33) -- cycle;
\path[spath/save=pathL33] (R33) -- (intersection-1) -- (intersection-3) -- (S33) -- cycle;

\path [name intersections={of=pathS23 and pathS14}];
\coordinate (R34) at ($ (intersection-2)!.2!(intersection-1) $);
\coordinate (S34) at ($ (intersection-4)!.8!(intersection-3) $);
\path[spath/save=pathR34] (R34) -- (intersection-2) -- (intersection-4) -- (S34) -- cycle;
\path[spath/save=pathL34] (R34) -- (intersection-1) -- (intersection-3) -- (S34) -- cycle;

\path [name intersections={of=pathS24 and pathS12}];
\coordinate (R42) at ($ (intersection-2)!.2!(intersection-1) $);
\coordinate (S42) at ($ (intersection-4)!.8!(intersection-3) $);
\path[spath/save=pathR42] (R42) -- (intersection-2) -- (intersection-4) -- (S42) -- cycle;
\path[spath/save=pathL42] (R42) -- (intersection-1) -- (intersection-3) -- (S42) -- cycle;

\path [name intersections={of=pathS24 and pathS13}];
\coordinate (R43) at ($ (intersection-2)!.2!(intersection-1) $);
\coordinate (S43) at ($ (intersection-4)!.8!(intersection-3) $);
\path[spath/save=pathR43] (R43) -- (intersection-2) -- (intersection-4) -- (S43) -- cycle;
\path[spath/save=pathL43] (R43) -- (intersection-1) -- (intersection-3) -- (S43) -- cycle;

\path [name intersections={of=pathS24 and pathS14}];
\coordinate (R44) at ($ (intersection-2)!.2!(intersection-1) $);
\coordinate (S44) at ($ (intersection-4)!.8!(intersection-3) $);
\path[spath/save=pathR44] (R44) -- (intersection-2) -- (intersection-4) -- (S44) -- cycle;
\path[spath/save=pathL44] (R44) -- (intersection-1) -- (intersection-3) -- (S44) -- cycle;

\draw[ultra thick, blue] (R24) --  (S24);
\draw (2.2*\xv,0.85*\yh) node {{\footnotesize \textcolor{blue}{$\alpha(\ell_2\ptimes m_4)$}}};
\draw[ultra thick, blue] (R32) -- (S32);
\draw (-0.32*\xv,-0.1*\yh) node {{\footnotesize \textcolor{blue}{$\alpha(\ell_3\ptimes m_2)$}}};
\draw[ultra thick, blue] (R33) -- (S33);
\draw (0.67*\xv,-0.1*\yh) node {{\footnotesize \textcolor{blue}{$\alpha(\ell_3\ptimes m_3)$}}};
\draw[thick] (R34) -- (S34);
\draw (2.2*\xv,-0.2*\yh) node {\footnotesize {$\alpha(\ell_3\ptimes m_4)$}};
\draw[ultra thick, blue] (R42) -- (S42);
\draw (-0.23*\xv,-1.9*\yh) node {{\footnotesize \textcolor{blue}{$\alpha(\ell_4\ptimes m_2)$}}};
\draw[ultra thick, blue] (R43) -- (S43);
\draw (0.92*\xv,-1.9*\yh) node {{\footnotesize \textcolor{blue}{$\alpha(\ell_4\ptimes m_3)$}}};
\draw[thick] (R44) -- (S44);
\draw (2.2*\xv,-1.2*\yh) node {\footnotesize {$\alpha(\ell_4\ptimes m_4)$}};

	\begin{scope}
    \begin{pgfinterruptboundingbox}
	\clip[spath/use={transform={scale around={1.1:(-1.5*\xv,0)}},pathS11}, invclip];
	\clip[spath/use={transform={scale around={1.1:(-0.5*\xv,0)}},pathS12}, invclip];
	\clip[spath/use={transform={scale around={1.1:(0.5*\xv,0)}},pathS13}, invclip];
	\end{pgfinterruptboundingbox}
	\begin{scope}
	\begin{pgfinterruptboundingbox}
	\clip[spath/use={transform={scale around={1.1:(R24)}},pathR24}, invclip];
	\clip[spath/use={transform={scale around={1.05:(S24)}},pathR24}, invclip];
	\end{pgfinterruptboundingbox} 
	\draw[spath/use=pathS22];
	\end{scope}
	\draw[spath/use=pathS22, dashed];
	\end{scope}
	
	\begin{scope}
    \begin{pgfinterruptboundingbox}
	\clip[spath/use={transform={scale around={1.1:(-1.5*\xv,0)}},pathS11}, invclip];
    \end{pgfinterruptboundingbox} 
	\begin{scope}
	\begin{pgfinterruptboundingbox}
	\clip[spath/use={transform={scale around={1.1:(R32)}},pathR32}, invclip];
	\clip[spath/use={transform={scale around={1.05:(S32)}},pathR32}, invclip];
	\clip[spath/use={transform={scale around={1.1:(R33)}},pathR33}, invclip];
	\clip[spath/use={transform={scale around={1.05:(S33)}},pathR33}, invclip];
	\clip[spath/use={transform={scale around={1.1:(R34)}},pathR34}, invclip];
	\clip[spath/use={transform={scale around={1.05:(S34)}},pathR34}, invclip];
	\end{pgfinterruptboundingbox} 
	\draw[spath/use=pathS23];
	\end{scope}
	\draw[spath/use=pathS23, dashed];
	\begin{scope}
	\begin{pgfinterruptboundingbox}
	\clip[spath/use={transform={scale around={1.1:(R42)}},pathR42}, invclip];
	\clip[spath/use={transform={scale around={1.05:(S42)}},pathR42}, invclip];
	\clip[spath/use={transform={scale around={1.1:(R43)}},pathR43}, invclip];
	\clip[spath/use={transform={scale around={1.05:(S43)}},pathR43}, invclip];
	\clip[spath/use={transform={scale around={1.1:(R44)}},pathR44}, invclip];
	\clip[spath/use={transform={scale around={1.05:(S44)}},pathR44}, invclip];
	\end{pgfinterruptboundingbox} 
	\draw[spath/use=pathS24];
	\end{scope}
	\draw[spath/use=pathS24, dashed];
\end{scope}

	\begin{scope}
	\begin{pgfinterruptboundingbox}
	\clip[spath/use={transform={scale around={1.1:(R32)}},pathL32}, invclip];
	\clip[spath/use={transform={scale around={1.05:(S32)}},pathL32}, invclip];
	\clip[spath/use={transform={scale around={1.1:(R42)}},pathL42}, invclip];
	\clip[spath/use={transform={scale around={1.05:(S42)}},pathL42}, invclip];
	\end{pgfinterruptboundingbox} 
	\draw[spath/use=pathS12];
	\end{scope}
	
	\begin{scope}
	\begin{pgfinterruptboundingbox}
	\clip[spath/use={transform={scale around={1.1:(R33)}},pathL33}, invclip];
	\clip[spath/use={transform={scale around={1.05:(S33)}},pathL33}, invclip];
	\clip[spath/use={transform={scale around={1.1:(R43)}},pathL43}, invclip];
	\clip[spath/use={transform={scale around={1.05:(S43)}},pathL43}, invclip];
	\end{pgfinterruptboundingbox} 
	\draw[spath/use=pathS13];
	\end{scope}
	
	\begin{scope}
	\begin{pgfinterruptboundingbox}
	\clip[spath/use={transform={scale around={1.1:(R24)}},pathL24}, invclip];
	\clip[spath/use={transform={scale around={1.05:(S24)}},pathL24}, invclip];
	\clip[spath/use={transform={scale around={1.1:(R34)}},pathL34}, invclip];
	\clip[spath/use={transform={scale around={1.05:(S34)}},pathL34}, invclip];
	\clip[spath/use={transform={scale around={1.1:(R44)}},pathL44}, invclip];
	\clip[spath/use={transform={scale around={1.05:(S44)}},pathL44}, invclip];
	\end{pgfinterruptboundingbox} 
	\draw[spath/use=pathS14];
	\end{scope}

\coordinate (A11) at (-2*\xv, 1.5*\yh);
\fill (A11) circle [radius=2pt];
\coordinate (B11) at (-1.5*\xv,2*\yh);
\fill (B11) circle [radius=2pt];
\draw[thick] (A11) to node[left=4pt]  {\footnotesize{$C_{11}$}} (B11);

\coordinate (A12) at (-\xv, 1.5*\yh);
\fill (A12) circle [radius=2pt];
\coordinate (B12) at (-0.5*\xv,2*\yh);
\fill (B12) circle [radius=2pt];
\draw[thick] (A12) to node[left=4pt]  {\footnotesize{$C_{12}$}} (B12);

\coordinate (A13) at (0, 1.5*\yh);
\fill (A13) circle [radius=2pt];
\coordinate (B13) at (0.5*\xv,2*\yh);
\fill (B13) circle [radius=2pt];
\draw[thick] (A13) to node[left=4pt]  {\footnotesize{$C_{13}$}} (B13);

\coordinate (A14) at (\xv, 1.5*\yh);
\fill[red] (A14) circle [radius=2pt];
\coordinate (B14) at (1.5*\xv,2*\yh);
\fill[red] (B14) circle [radius=2pt];
\draw[ultra thick, red] (A14) to node[left=4pt]  {{\footnotesize\textcolor{red}{$C_{14}$}}} (B14);

\coordinate (A21) at (-2*\xv, 0.5*\yh);
\fill (A21) circle [radius=2pt];
\coordinate (B21) at (-1.5*\xv,\yh);
\fill (B21) circle [radius=2pt];
\draw[thick] (A21) to node[left=4pt] {\footnotesize{$C_{21}$}} (B21);

\coordinate (A22) at (-\xv, 0.5*\yh);
\fill[red] (A22) circle [radius=2pt];
\coordinate (B22) at (-0.5*\xv,\yh);
\fill[red] (B22) circle [radius=2pt];
\draw[ultra thick, red] (A22) to node[left=4pt] {\footnotesize{\textcolor{red}{$C_{22}$}}} (B22);

\coordinate (A23) at (0, 0.5*\yh);
\fill[red] (A23) circle [radius=2pt];
\coordinate (B23) at (0.5*\xv,\yh);
\fill[red] (B23) circle [radius=2pt];
\draw[ultra thick, red] (A23) to node[left=4pt] {\footnotesize{\textcolor{red}{$C_{23}$}}} (B23);

\coordinate (A31) at (-2*\xv, -0.5*\yh);
\fill[red] (A31) circle [radius=2pt];
\coordinate (B31) at (-1.5*\xv,0);
\fill[red] (B31) circle [radius=2pt];
\draw[ultra thick, red] (A31) to node[left=4pt] {\footnotesize{\textcolor{red}{$C_{31}$}}} (B31);

\coordinate (A41) at (-2*\xv, -1.5*\yh);
\fill[red] (A41) circle [radius=2pt];
\coordinate (B41) at (-1.5*\xv,-\yh);
\fill[red] (B41) circle [radius=2pt];
\draw[ultra thick, red] (A41) to node[left=4pt] {{\footnotesize \textcolor{red}{$C_{41}$}}} (B41);

\draw[mygreen] (-2.7*\xv,1.5*\yh) node {$\Sigma_2^1$};
\draw (-2.7*\xv,0.5*\yh) node {$\Sigma_2^2$};
\draw (-2.7*\xv,-0.5*\yh) node {$\Sigma_2^3$};
\draw (-2.7*\xv,-1.5*\yh) node {$\Sigma_2^4$};
\draw[mygreen] (-1.5*\xv,2.6*\yh) node {$\Sigma_2^1$};
\draw (-0.5*\xv,2.6*\yh) node {$\Sigma_1^2$};
\draw (0.5*\xv,2.6*\yh) node {$\Sigma_1^3$};
\draw (1.5*\xv,2.6*\yh) node {$\Sigma_1^4$};
\end{tikzpicture}

\caption{The distinguished sections and relevant curves appearing in Corollary \ref{cor_otherpresentation} for the minimal model $Y$ associated to the Young diagram in Figure \ref{fig:surfaces_in_model_diagram} above.}\label{fig:surfaces_in_model}
\end{figure}

We can also easily count the number of extremal rays of $\NE(Y)$. Our formula only depends on the Young diagram $T$ associated to $Y$. For a Young diagram $T$, in general, we denote by $r_T,c_T$ its number of rows and columns and by $\BC_T$ the number of cell in its block corners; see Section \ref{sec:young} for more detail. The formula also involves the function $P$, that counts the number of extremal rays of the Mori cone
of a del Pezzo surface in each degree; see Definition \ref{def_number_extremal_rays_Mori_cone_del_pezzo_surface}.

\begin{corollary}\label{cor:count}
Let $X$ be a Schoen threefold, and let $Y$ be a minimal model of $X$ that is not isomorphic to $X$ $($or for short, a \emph{non-isomorphic} minimal model of $X$$)$.
Let $T$ be the Young diagram associated to $Y$ with $r$ rows and $c$ columns. Then the Mori cone $\NE(Y)$ is rational polyhedral, spanned by
$$(r-r_{T^{\vee}}) \cdot P(c)+(c-c_{T^{\vee}}) \cdot P(r)+\BC_{T}+\BC_{T^{\vee}}$$
extremal rays.
\end{corollary}

Next, we can single out some interesting minimal models of $X$ by the shape of their Mori cone. Recall that a cone in $\RR^n$ is called \textit{simplicial} if, after a suitable base change, it is realized as the positive orthant $(\RR_{\ge 0})^{n}$. Simplicial cones are particularly easy to work with, notably because they are self-dual.

\begin{proposition*}[= Proposition \ref{prop:simplicialchar}]
    Let $Y$ be a non-isomorphic minimal model of a Schoen threefold. Then $\NE(Y)$ is simplicial if and only if the Young diagram associated to $Y$ is a staircase with $r\in\{7,8,9\}$ many steps.
\end{proposition*}

Other interesting examples are discussed in Section \ref{sec-exmples} and in Example \ref{ex_nef_cone_certain_minimal_model}.

We also provide a formula to describe the Mori cone of $Y$ as a rather simple Minkowski sum. For $n\ge 1$, let $\Delta(n)\subset\RR^n$ denote the positive orthant. The snake product will be properly defined in Section \ref{sec_shape_Mori_cone}. For a cone $\cC\subset V$, we denote by $(\cC)^-$ the image of $\cC$ by $-\id_V$. This inversion does not change the cone in itself, but it changes its embedding in $V$ (which is relevant for the Minkowski sum).

\newpage

\begin{theorem*}[= Theorem \ref{thm_Mori_cone_snake_cone}]
Let $Y$ be a non-isomorphic minimal model of a Schoen threefold. Let $\Sigma_1,\Sigma_2$ be the bases of its two distinguished fibrations as in Proposition \ref{prop_summarize}. Let $T$ be the Young diagram associated to $Y$ and let $R_1,\ldots, R_k$ denote the block corners of $T$, listed from the bottom-left to the top-right. 
Then the Mori cone $\NE(Y)$ is isomorphic to the snake product
$$\sum_{i=0}^{k}A_i\cdot B_i + \sum_{j=0}^{k-1} (A_{j+1})^-\cdot (B_{j})^-$$
of the following two collections of cones
    \begin{equation*}
        \begin{split}
            A_0 &= \NE(\Sigma_1) ;\; A_i = \Delta(c_{R_i}) \mbox{ for all } 1\le i\le k , \\
    B_k &= \NE(\Sigma_2);\;
    B_{i-1} = \Delta(r_{R_{i}})\mbox{ for all } 1\le i\le k
    .
        \end{split}
    \end{equation*}
\end{theorem*}

To prove this theorem, we use a simple but powerful fact: two closed strictly convex cones are isomorphic if and only if there is a linear isomorphism that relates their extremal rays one-to-one. Thus, in order to fully describe a cone whose extremal rays are classified, one may simply come up with a formula for a cone with the same list of extremal rays.

Let us briefly explain the intuition behind our formula. If $Y$ is a minimal model of a Schoen threefold and $\Sigma_1$, $\Sigma_2$ denote the bases of its two distinguished fibrations, then we have a surjective pushforward map between cones
$$\NE(Y)\overset{({\pi_1}_*,{\pi_2}_*)}{\looongrightarrow}\NE(\Sigma_1)\oplus\NE(\Sigma_2).$$
It has many sections: if $r_{\rm m}$ and $c_{\rm m}$ denote the number of rows and columns of maximal length of $T$, there are already $c_{\rm m}$ disjoint copies of the cone $\NE(\Sigma_1)$ and $r_{\rm m}$ disjoint copies of the cone $\NE(\Sigma_2)$ in $\NE(Y)$ on which ${\pi_1}_*$ and ${\pi_2}_*$ respectively restrict to the identity. There are also many curve classes in $Y$ that both ${\pi_1}_*$ and ${\pi_2}_*$ contract. The last two items of Corollary \ref{cor_otherpresentation} gives some rough structure to these curves, by grouping them into natural blocks. We then just worked on coming up with a formula for $\NE(Y)$ that reflects all of these specifications.

\medskip

Along the way, we also prove the following result of independent interest. It helps construct many extremal rays of the Mori cone of a fibered Calabi--Yau variety. In this result, a \emph{Calabi--Yau} (respectively \emph{Fano}) \emph{variety} is a normal $\QQ$-factorial projective variety with its canonical divisor numerically trivial (respectively anti-ample).

\begin{proposition*}[= Proposition \ref{prop_inclsec}]
Let $\pi\colon W\to S$ be a fibration of relative dimension $1$ from a klt Calabi--Yau variety $W$ to a klt Fano variety $S$, with a section $\iota\colon S\hookrightarrow W$. Assume that $\iota(S)$ is a Cartier divisor on $W$. Then the pushforward map $\iota_*\colon N_1(S)_{\RR}\to N_1(W)_{\RR}$ is injective and 
sends every extremal ray of $\NE(S)$ to an extremal ray of $\NE(W)$. 
\end{proposition*}

Last, for the sake of being exhaustive, it is worth mentioning that we can also describe the Mori cone of a Schoen threefold $X$ and list its extremal rays. They only come in two geometric types: most induce primitive small contractions of $X$, and the remaining two induce the two fibrations $p_i\colon X\to S_i$ to rational elliptic surfaces ($i=1,2$) that are so characteristic of $X$. See Section \ref{sec_mori_schoen} and Corollary \ref{cor_Mori_cone_fiber_product} for precise statements.

\medskip
\noindent\textbf{Acknowledgments.} We thank Hsueh-Yung Lin and Isabel Stenger for many interesting discussions at the early stages of this work. 

\medskip
\noindent\textbf{AI disclosure.} Generative AI was not used in any capacity in the research and preparation of this paper. We do not consent for this paper to be processed by any generative AI system, and in particular, we do not authorize any use of this paper in the training of AI models.

    \section{Preliminaries}\label{sec_prep}
     
    \subsection{Convex geometry} 
Let $V_{\ZZ}$ be a free $\ZZ$-module of finite rank in the real vector space $V\cnec V_{\ZZ}\otimes \RR$. 
A convex cone $C\subset V$ is called \emph{strictly convex} if its closure $\ol{C}$ contains no line. A \emph{polyhedral} cone is a cone generated by finitely many vectors. Furthermore, a cone is said to be \emph{rational polyhedral} if it is generated by finitely many elements of the lattice $V_{\ZZ}$.

For any convex cone $C$ in $V$, we define $C^+$ to be the convex cone generated by $\ol{C}\cap V_{\ZZ}$. Clearly, the operator $^+$ preserves inclusions.

For any subset $S$ in $V$, we may consider its $\RR$-\emph{linear span}, which we denote by $\Span S$. We define the \emph{relative interior} of $C$, denoted by ${\rm ri}(C)$, to be the interior of $C$ in the $\RR$-linear span of $C$. If the $\RR$-linear span of $C$ is the whole space $V$, we say that $C$ has \emph{full dimension} and denote by $C^{\circ}$ the (relative) interior of $C$. 
    
 The \emph{dual cone} $C^{\vee}$ of $C$ in the dual vector space $V^{\vee}$ of $V$ is defined as 
	\[ C^{\vee} = \{ \phi \in V^{\vee} \mid \phi(c) \geq 0 \ \text{ for all } c \in C \}. \] 
Note that $C^{\vee}$ is always convex and closed. If $C$ is closed, then we have $C = C^{\vee\vee}$. Moreover, the cone $C$ is strictly convex if and only if $C^{\vee}$ is of full dimension. 
    
For two convex sets $K_1,K_2$ in $V$, we define their \emph{Minkowski sum}
$$K_1 + K_2 = \left\{ v_1 + v_2 \mid v_1 \in K_1, v_2 \in K_2 \right\},$$
which is still convex. If $K_1$ and $K_2$ are convex cones, then so is $K_1+K_2$.

 There are several non-equivalent definitions of a face of a cone. Here, we follow Rockafellar \cite{Ro70}.

    \begin{definition}[{\cite[p. 162]{Ro70}}]\label{def-face}
    	Let $C$ be a convex cone. 
    	
    	\begin{itemize}
    	\item[(i)] A {\it face} of $C$ is a convex subcone $F$ of $C$, such that every closed line segment in $C$ with a relative interior point in $F$ has both of its endpoints in $F$.

    	\item[(ii)] An \emph{exposed face} of $C$ is a convex subcone of $C$ of the form
        $$F = \{ x \in C \mid \phi(x) = 0 \}$$
        for some linear function $\phi\in V^{\vee}$ taking non-negative values on $C$. We call $\phi$ a \emph{supporting function} of $F$. 
    	
    	\item[(iii)] An \emph{extremal ray} of $C$ is a face of $C$ that is also a half-line. An \emph{exposed ray} of $C$ is an exposed face of $C$ that is also a half-line.
    	\end{itemize}
    \end{definition}

While exposed faces are always faces (\cite[p. 162, last paragraph]{Ro70}), the converse is not true in general (\cite[p. 163, second paragraph]{Ro70}).

To describe a closed strictly convex cone, it is enough to classify its extremal rays thanks to the following well-known result.

\begin{proposition}[{\cite[Corollary 18.5.2]{Ro70}}]\label{prop_generating_cone_extremal_rays}Let $C$ be a closed strictly convex cone. Then $C$ is generated by its extremal rays.
\end{proposition}

The next result, known as Straszewicz's theorem, shows that it is in fact enough to know the exposed rays of the cone.

\begin{theorem}[{\cite[Theorem 18.6]{Ro70}}]\label{thm_approx_extremal_by_exposed} Let $C$ be a closed convex cone. Every extremal ray of $C$ is a limit of a sequence of exposed rays of $C$. 
\end{theorem}

    We now state and prove several elementary auxiliary results in convex geometry.

    \begin{lemma}\label{lem_exposed_ray} Let $C$ be a closed convex cone and let $C^{\vee}$ be its dual cone. Denote by $\cdot$ the evaluation pairing $V\times V^{\vee}\to \RR$.
    Let $R$ be an extremal ray of $C$, and define $$F:= \{ z \in C^{\vee} \mid  R \cdot z = 0 \}.$$  
    Take an element $z_0$ in the relative interior $\ri(F)$ of $F$, and define $$\Phi\colonec \{ \xi \in C \mid \xi \cdot z_0 = 0 \}.$$ 
    Then $R \subset \Phi$, with equality if and only if $R$ is an exposed ray. 
    \end{lemma}
    
    \begin{proof} Note that $F \subset C^{\vee}$ and $\Phi \subset C$ are both exposed faces. The only non-trivial claim is that, if $R$ is an exposed ray, then $\Phi \subset R$. Let us prove it. Assume that $R$ is exposed and let $z_1 \in C^{\vee}$ be such that $R = \{ \xi \in C \mid \xi \cdot z_1 = 0 \}$. Then $z_1 \in F$. Since $z_0 \in \ri(F)$, we can write $$z_0 = t z_1 + (1-t) z_2$$ for some $z_2 \in F$ and $t \in (0, 1)$. Take an arbitrary element $\xi \in \Phi$. Since $z_i \in C^{\vee}$ and $\xi \in C$, we have $\xi\cdot z_i \ge 0$ for $i=1,2$ and $$t \xi \cdot z_1 + (1-t)\xi \cdot z_2 = \xi \cdot z_0 = 0.$$ So $\xi \cdot z_1 = 0$, and thus $\Phi \subset R$. 
    \end{proof}

    \begin{lemma}\label{lem_sum_cone} Let $C_1$ and $C_2$ be two convex cones in $V$.
    	
    	\begin{enumerate} 
    		\item We have $\mathrm{ri}(C_1+C_2) = \mathrm{ri}(C_1) + \mathrm{ri}(C_2)$. 
    		
    		\item Assume that there is a linear form $\alpha \in V^{\vee}$ taking positive values on $\left(\overline{C_1} \cup \overline{C_2}\right)\setminus\{0\}$. Then the cone $\overline{C_1+C_2}$ is strictly convex and we have 
            $$\overline{C_1+C_2} = \overline{C_1} + \overline{C_2}.$$ 
    	\end{enumerate}
    \end{lemma}
    
    \begin{proof} (1) is established as \cite[Corollary 6.6.2]{Ro70}. For (2), note first that the existence of $\alpha$ shows that $\overline{C_1} + \overline{C_2}$ is strictly convex. Apply \cite[Corollary 9.1.3]{Ro70} to get the equality. 
    \end{proof}

    \begin{lemma}\label{lem_extremal_ray_sum_of_cones} Let $C_1$ and $C_2$ be two closed convex cones in $V$ such that $C\colonec C_1 + C_2$ is strictly convex. Denote by $\Ext(\cdot)$ the set of extremal rays of a closed convex cone.  

    \begin{enumerate}
        \item We have the inclusion $\Ext(C) \subset \Ext(C_1) \cup \Ext(C_2)$.

        \item Let $W\colonec \Span C_1 \cap \Span C_2$. Assume that $W \cap C_1 = W \cap C_2$ and
        \begin{equation*}
          \{ R \in \Ext(C_1) \mid R \subset W \} = \{ R' \in \Ext(C_2) \mid R' \subset W \}.
          \end{equation*} 
        Then $\Ext(C) = \Ext(C_1) \cup \Ext(C_2)$.
    \end{enumerate}
    \end{lemma}

    \begin{proof} By Lemma \ref{lem_sum_cone} (2), we see that $C$ itself is closed.

    (1) Let $v\in C$ spanning an extremal ray $R$. Write $v=v_1+v_2$ with $v_i \in C_i$. If $v_1=0$ then $R\in\Ext(C_2)$. Otherwise, $v_1 \neq 0$ and so by extremality, $v_1$ spans $R$. So $R \in \Ext(C_1)$, as wished. 

    (2) Under these assumptions, let $w$ be a generator an extremal ray of $C_1$. Write $w = u + u'$ with $u, u' \in C$. We aim to show that $w, u, u'$ are proportional. Let us further write $u = u_1 + u_2$ and $u' = u'_1 + u'_2$ with $u_i, u'_i \in C_i$. From 
    \begin{equation}\label{eq-wuu'}
        w - u_1 - u'_1 = u_2 + u'_2, 
    \end{equation}
    it follows that
    $u_2 + u'_2 \in  W,$
    and hence, we have $u_2 + u'_2\in W \cap C_2 = W \cap C_1$. So by \eqref{eq-wuu'} and by extremality of $w$ in $C_1$, we have $u_2 + u'_2 = \lambda w$ for some $\lambda \in [0, 1]$. If $\lambda = 0$, then by strict convexity of $C$, we get $u_2 = u'_2 = 0$, so the decomposition $w=u_1+u'_1$ in $C_1$ shows that $w,u,u'$ are all proportional. If $\lambda\neq 0$, then $w \in C_2$ and in particular, $w\in W$. From our assumption on extremal rays contained in $W$, we deduce that $w$ generates an extremal ray of $C_2$. This implies that $u_2, u'_2$ are proportional to $w$, and hence $u_1, u'_1$ are also proportional to $w$. Therefore, $w, u, u'$ are all proportional. This shows the inclusion $\Ext(C_1)\subset \Ext(C)$. The other one $\Ext(C_2)\subset \Ext(C)$ holds similarly. 
    \end{proof}

    \begin{lemma}\label{lem_closure_convex_hull} Let $S \subset V \setminus \{0\}$ be a set, and let $C$ be the closed convex cone generated by $S$. Assume that $C$ is moreover strictly convex.  
    Then for any $v\in V$ that spans an extremal ray of $C$, there exist $s_n \in S$ and $a_n > 0$ such that $\lim\limits_{n
    \to +\infty} a_n s_n = v$. 
    \end{lemma}

    \begin{proof} Since $C$ is strictly convex, let us pick an element $\alpha\in (C^{\vee})^{\circ}$ normalized by the condition $\alpha(v) = 1$. 
    Consider the compact convex slice
    $$\Gamma \colonec \left\{ w \in C \mid \alpha(w) = 1 \right\},$$
    of which $v$ is an extremal point. Consider also the set
    $$S'\colonec \left\{ \left.\frac{s}{\alpha(s)} \right\vert s \in S \right\}.$$
    Clearly, we have the inclusion
    $\rm Conv\; \overline{S'} \subset \Gamma.$ If we show the opposite inclusion, we can then use that $v\in \Gamma$ is extremal to get that $v\in \overline{S'}$. This will conclude the proof. 
    
    We are left to show that $\Gamma\subset \rm Conv\; \overline{S'}$. By \cite[Theorem 17.2]{Ro70}, we have $\rm Conv\; \overline{S'}= \overline{\rm Conv\; S'}$. Now take an arbitrary element $w \in \Gamma$. By definition of $C$, to approximate $w$, we can build a sequence of elements of the form
    $$x_n = \lambda^n_1 s'_1 + \cdots + \lambda^n_{k_n} s'_{k_n}$$ with $k_n\in\NN$, $s'_j\in S'$, and $\lambda^n_j > 0$ for all $n\in\NN$ and $j\le k_n$. An easy computation shows that
    $$\frac{x_n}{\alpha(x_n)} \in {\rm Conv\; S'}.$$
    Since $\alpha(w) = 1$, we see that
    the sequence of general term $\dfrac{x_n}{\alpha(x_n)}$ converges to $w$. So $w$ is indeed an element of $\overline{\rm Conv\; S'}$.
    \end{proof}

    \subsection{Birational geometry}

    We work over the field $\CC$ of complex numbers and refer to \cite{KM98, KawamataBook} for classical facts on the minimal model program and singularities.

Let $X$ be a projective variety. We denote by $\Aut(X)$ the automorphism group of $X$. We denote by $N^1(X)$ the group of Cartier divisors on $X$ modulo numerical equivalence. It is a free abelian group; its rank is finite, denoted by $\rho(X)$, and called \emph{Picard rank} (or \emph{Picard number}) of $X$. For $\KK = \QQ$ or $\RR$, we will write $N^1(X)_{\KK} \colonec N^1(X) \otimes_{\ZZ} \KK$. This $\KK$-vector space is called the N\'eron--Severi space of $X$. Dually under the intersection pairing, we will consider the group of $1$-cycles on $X$ modulo numerical equivalence, denoted by $N_1(X)$, and also write $N_1(X)_{\KK} \colonec N_1(X) \otimes_{\ZZ} {\KK}$. 

The \emph{cone of curves} is defined as the convex cone generated by the numerical classes of all curves on $X$ in $N_1(X)_{\RR}$ and denoted by ${\rm NE}(X)$. Its closure $\NE(X)$ is called the \emph{Mori cone}. Its dual under the intersection pairing is called the \emph{nef cone} of $X$, denoted by $\Nef(X)$.

Recall that an effective divisor $D$ on $X$ is called \emph{movable} if the base locus of the complete linear system $|D|$ has codimension at least $2$ in $X$. The cones generated by movable, respectively effective, Cartier divisor classes in $N^1(X)_{\RR}$ are denoted by ${\rm Mov}(X)$, respectively $\Eff(X)$. The \emph{movable cone} and the \emph{effective cone} are neither open nor closed in general. We denote by $\Mov(X)$ the closure and by $\Movo(X)$ the interior of ${\rm Mov}(X)$. We also define the \emph{effective nef cone} and the \emph{effective movable cone} as 
\begin{align*}
    \Nefe(X) &\colonec \Nef(X)\cap \Eff(X) \\
    \Move(X) &\colonec \Mov(X)\cap \Eff(X).
\end{align*}
The above notions can be generalized to the relative case; for that, we refer to \cite[Chapter 2]{Fu17}. 

Note that, in the case when $X$ is a normal $\QQ$-factorial surface, we can identify curves and effective divisors on $X$ and obtain that ${\rm NE}(X) \cong \Eff(X)$.

\medskip

A \emph{minimal model} of the variety $X$ is a normal projective $\QQ$-factorial variety $X^{\prime}$ with terminal singularities and nef canonical divisor $K_{X'}$ which admits a birational map $\alpha \colon X \dashrightarrow X^{\prime}$. 
The pair $(X^{\prime}, \alpha)$ is called a \emph{marked minimal model} of $X$. When $X'$ is fixed or clear from context, we refer to the map $\alpha$ as a \emph{marking}. 

Two minimal models of $X$ are said to be \emph{isomorphic} if they are isomorphic as varieties. In contrast, two marked minimal models $(X_i, \alpha_i)$ of $X$ are said to be \emph{isomorphic} if there exists an isomorphism $\beta \colon X_1 \to X_2$ such that $\alpha_2 = \alpha_1 \circ \beta$.

\medskip

Let $X$ be a terminal $\QQ$-factorial projective variety with $K_X$ nef and let $(X',\alpha)$ be a marked minimal model of $X$. Then it is a well-known fact that $\alpha$ is an isomorphism in codimension $1$ (\cite[Corollary 3.54]{KM98}). In particular, it induces linear maps
$\alpha_{\ast}: N^1(X^{\prime})_{\RR} \to N^1(X)_{\RR}$ and
$\alpha^*\colon N^1(X)_{\RR} \to N^1(X')_{\RR}$ that are inverses to each other, and both
preserve the movable cones and the effective cones.

    \subsection{On surfaces}  We start with some notation. In this paper, we denote by $\FF_n \colonec \PP(\mathcal {O}_{\PP^1}\oplus \mathcal {O}_{\PP^1}(-n))$ the Hirzebruch surface of degree $n$. Note that $\FF_0 \cong \PP^1 \times \PP^1$ and $\FF_1$ is isomorphic to $\PP^2$ blown up at one point.

Let us also properly define and tabulate the function $P$, that appears in Corollary \ref{cor:count}.

\begin{definition}\label{def_number_extremal_rays_Mori_cone_del_pezzo_surface} We define the function $P$
that counts the number of extremal rays of the Mori cone
of a del Pezzo surface in each degree (between $1$ and $9$). We recall its values in the following table. 
\[\begin{array}{|c|c|c|c|c|c|c|c|c|c|}
	\hline
	d & 1 & 2 & 3 & 4 & 5 & 6 & 7 & 8 & 9 \\
	\hline
	P(d) & 240 & ~56 & ~27 & ~16 & ~10 & ~6~ & ~3~ & ~2~ & ~1~ \\
	\hline
	\end{array} \]
Note that $P(8)$ is well-defined, as the two del Pezzo surfaces of degree $8$ both have Picard rank $2$, hence both have Mori cones spanned by $2$ extremal rays.
\end{definition}
    
    We record a few basic but useful facts on effective classes on rational elliptic surfaces. Those are essentially due to Totaro (\cite[Theorem 8.2]{To08}).

    	\begin{lemma}\label{lem_to8.2} Let $f\colon S \to \PP^1$ be a minimal rational elliptic surface with irreducible fibers that admits a section. The following hold. 
		
		\begin{enumerate} 
			\item 
            The extremal rays of $\overline{\Eff}(S)$ are exactly spanned by $(-1)$-curves and $-K_S$. 
			
			\item We have $\Eff(S) = \Effp(S) = \Pseff(S)$ and $\Nefe(S) = \Nefp(S) = \Nef(S)$. Moreover, each nef $\RR$-divisor on $S$ is semiample. 

            \item Let $D \in \Eff(X)$ which is not proportional to $-K_S$. 

            \begin{enumerate}
                \item The class $D - \varepsilon K_S $ is in the interior of $\Eff(S)$ for every $\varepsilon > 0$. 

                \item  If $D \in \partial\,\Eff(S)$, then for every $\varepsilon > 0$, we have $D + \varepsilon K_S \notin \Eff(S)$. 
            \end{enumerate}

        \item  Each class in $\partial\,\Eff(S)$ is either on $\RR_{\geq 0}(-K_S)$, or a positive linear combination of classes of $(-1)$-curves on $S$. 
		\end{enumerate}
	\end{lemma}
	
	\begin{proof} First, it is worth noting that the anticanonical system $|-K_S|$ is a basepoint free pencil corresponding to the fibration $f$, and that $-K_S$ has Iitaka dimension $1$; see \cite[Proof of Theorem 8.2, 2nd paragraph]{To08}.
    
    Item (1) is proven in \cite[Proof of Theorem 8.2, p. 1193, 4th paragraph]{To08}.

	Regarding (2), the equalities for the variants of the effective cone follow from (1). They directly imply that $\Nefe(S)=\Nef(S)$. For $\Nef(S)=\Nefp(S)$, this is proven in \cite[Proof of Theorem 8.2, p. 1193, last paragraph]{To08}. For the second assertion, note that for a general member $\Delta \in |-2K_S|$, the pair $(S, \Delta/2)$ is a klt Calabi--Yau pair. Thus by \cite[Corollary C]{LP20}, each nef $\QQ$-divisor on $S$ is semiample. Since $\Nef(S) = \Nefp(S)$, the same hold for nef $\RR$-divisors.

        We prove (3)(a). Assume by contradiction that $D - \varepsilon K_S \in \partial\,\Eff(S)$ for some $\varepsilon > 0$. Then by the duality between $\Eff(S)$ and $\Nef(S)$, there exists a non-zero nef $\RR$-divisor $\Delta$ on $S$ such that $\left( D - \varepsilon K_S \right)\cdot \Delta = 0$. Since $D \cdot \Delta \geq 0$ and $-K_S \cdot \Delta \geq 0$, we conclude 
        $$D \cdot \Delta = -K_S \cdot \Delta = 0.$$ 
        Since $(-K_S)^2=0$, by the Hodge index theorem, we obtain that $\Delta$ and $-K_S$ are proportional, so $-K_S\cdot D = 0.$ Since by (1), the cone $\overline{\Eff}(S)$ is generated by the $(-1)$-curves and $-K_S$, we can write 
        $$D = \sum_{i=1}^n a_iC_i + b(-K_S)$$
        where the $C_i$ are $(-1)$-curves, and $a_i, b \geq 0$. Since $D \cdot (-K_S) = 0$ and $C_i \cdot (-K_S) = 1$, we have $a_i = 0$ for every $i$. So $D$ is proportional to $-K_S$, a contradiction. 
        
        We prove (3)(b) by contraposition. Suppose that $D + \varepsilon K_S \in \Eff(S)$ for some $\varepsilon > 0$. Note that $D + \varepsilon K_S$ is still not proportional to $-K_S$, so we can apply (3a) to it directly. We get
        $D = (D + \varepsilon K_S) - \varepsilon K_S\; \in \Eff(S)^{\circ}$, which is a contradiction. 
        
        We prove (4). Let $D \in \partial\,\Eff(S)$ not proportional to $-K_S$. We write 
        $$D = \sum_{i=1}^n a_iC_i + b(-K_S)$$
        where the $C_i$ are $(-1)$-curves and $a_i, b \geq 0$. Not all $a_i$ are zero since $D$ is not proportional to $-K_S$. So $\sum_{i=1}^n a_iC_i$ is not proportional to $-K_S$. By (3a), if $b>0$, then $D$ is in the interior of $\Eff(S)$. But $D$ is on the boundary, so $b = 0$, which proves (4).
       	\end{proof}

    \subsection{Contractions and exposed rays of the Mori cone}\label{ssec_contraction} We discuss the notion of a contraction and related facts.

    A \emph{contraction} is a surjective morphism $f: X \to Y$ between normal projective varieties with connected fibers (or equivalently, $f_{\ast}\cO_X = \cO_Y$). 
    A contraction is called \emph{non-trivial} if it is not an isomorphism and does not map to a single point. In what follows, we only consider \emph{non-trivial contractions}.
    A contraction is called \emph{birational} if $\dim X = \dim Y$. It is called \emph{of fiber type}, or \emph{a fibration}, if $\dim X > \dim Y$. Note that for a birational contraction $f: X \to Y$, the inverse $f^{-1}$ does not contract divisors (cf. \cite{GLSW24} for a general notion of a birational contraction).
    A contraction $f\colon X \to Y$ is called \emph{primitive} if, for any factorization $f = g\circ f'$, where $f'\colon X \to Y'$ is a contraction and $g\colon Y' \to Y$ is a morphism, we have that $g$ is an isomorphism.

    Let $f\colon X \to Y$ be a contraction. We define the \emph{relative cone of curves} and the \emph{relative Mori cone} with respect to $f$ as 
    \begin{equation}
        \begin{aligned}
          {\rm NE}(f) &\colonec \{ \xi \in {\rm NE}(X) \mid f_{\ast} \xi = 0 \}, \\  
          \NE(f) &\colonec \{ \xi \in \NE(X) \mid f_{\ast} \xi = 0 \}.
        \end{aligned}
    \end{equation}
    We do not know whether $\NE(f)$ is the closure of ${\rm NE}(f)$ in general. 

    Two contractions $f\colon X \to Y$ and $f': X \to Y'$ from the same variety are called \emph{identically isomorphic} if there exists an isomorphism $g\colon Y \to Y'$ such that $f' = g \circ f$ (\cite[p. 48]{OS01}). Note that two identically isomorphic contractions have the same relative cones of curves and the same relative Mori cones. Up to identical isomorphism, a contraction is in fact determined by its relative cone of curves  (\cite[Proposition 1.14]{Deb01}). In view of this, identically isomorphic contractions will hereinafter be considered to be identical. 

    \medskip

    The following results describe the relation between contractions and faces of the Mori cone. 
    \begin{lemma}\label{lem_from_contraction_to_cone} Let $f\colon X \to Y$ be a contraction. Then $\NE(f)$ is an exposed face of $\NE(X)$. Moreover, if $\NE(f)$ is an exposed ray, then $f$ is primitive.
    \end{lemma}
    
  \begin{proof} Take an ample Cartier divisor $H$ on $Y$. Then, by the projection formula,
    	$$\NE(f) = \{ \xi \in \NE(X) \mid \xi \cdot f^{\ast}H = 0 \},$$
        which is an exposed face by definition. 
        
        Now assume that $\NE(f)$ is an exposed ray. Then $\NE(f) = {\rm NE}(f)$ is generated by an irreducible curve. Let $f =  g \circ f'$ where $f'\colon X \to Y'$ is a contraction and $g\colon Y' \to Y$ is a (surjective) morphism.
        By the first claim of the lemma for $f'$, $\NE(f')$ is an exposed face of $\NE(X)$. Moreover, since $f'$ is not an isomorphism, $\NE(f') \neq \{0\}$. Thus, as $\NE(f') \subseteq \NE(f)$, we have $\NE(f) = \NE(f')$,
        which implies that $f$ and $f'$ contract exactly the same curves. This implies that $g$ is a finite morphism. But $g_{\ast}\cO_{Y'} = g_{\ast}(f'_{\ast}\cO_X) = f_{\ast}\cO_X = \cO_Y$, so $g$ is an isomorphism. 
    \end{proof}
    \begin{proposition}\label{prop_from_ray_to_contraction} Let $X$ be a normal projective variety. Assume that the cone $\Nef(X)$ is generated by semiample Cartier divisor classes. Then each exposed ray of $\NE(X)$ is generated by an irreducible curve which can be contracted by a primitive contraction. 
    	Thus, the set of exposed rays of the Mori cone $\NE(X)$ maps injectively into the set of primitive contractions of $X$. 
    \end{proposition}

    \begin{proof} Let $R$ be an exposed ray of $\NE(X)$. Then the set 
    	\[ F\cnec \{ z \in \Nef(X) \mid z \cdot R = 0 \}
    	\]
    	is an exposed face of $\Nef(X)$. Since the cone $\Nef(X)$ is generated by semiample Carter divisor classes, we can take a semiample $\RR$-Cartier divisor $D$ (\cite[Definition 2.1.9]{Fu17}) whose class is in the relative interior of $F$. Define
    	$$\Phi\colonec \{ \xi \in \NE(X)\mid \xi \cdot D = 0 \}.$$ 
    	 By Lemma \ref{lem_exposed_ray}, we know that $\Phi = R$.
    	
    	By \cite[Lemma 2.1.11]{Fu17} (and the Stein factorization), there is a contraction $f\colon X \to X'$ and an ample $\RR$-Cartier divisor $H'$ on $X'$ such that $D \sim_{\RR} f^{\ast}H'$. On one hand, we can check that $\Phi = \NE(f)$, which implies $R = \NE(f)$. 
    	On the other hand, ${\rm NE}(f)$ is generated by the classes of curves contracted by $f$ (\cite[Paragraph 1.12]{Deb01}). So the extremal ray $R$ is spanned by the class of an irreducible curve contracted by $f$. Since $R$ is an exposed ray and by Lemma \ref{lem_from_contraction_to_cone}, $f$ is indeed primitive. 
    	
    	The injectivity follows from that fact that two exposed rays of $\NE(X)$ give the same contraction if and only if they are equal. 
    \end{proof}

    We do not know whether the following statement, closely related to Lemma \ref{lem_from_contraction_to_cone} and Proposition \ref{prop_from_ray_to_contraction}, is true. Let $f\colon X \to Y$ be a primitive contraction and assume that $\Nef(X)$ is generated by semiample Carter divisor classes. Is $\NE(f)$ an exposed \emph{ray} of $\NE(X)$?

        The following result answers in a very special case. It will be used later. 
        \begin{lemma}\label{lem_from_contraction_to_ray_irr_fiber} Let $\pi \colon X \to Y$ be a fibration whose fibers are irreducible curves. Suppose that ${\rm NE}(X)$ is closed. Then $\NE(\pi)$ is an exposed ray of $\NE(X)$. 
        \end{lemma}

        \begin{proof} Since ${\rm NE}(X)$ is closed, we have $\NE(\pi) = {\rm NE}(\pi)$. By assumption, an irreducible curve is contracted if and only if it is a fiber. Moreover, the classes of all fibers are algebraically equivalent, and hence numerically equivalent. This shows that $\NE(\pi)$ is a ray. By Lemma \ref{lem_from_contraction_to_cone}, it is exposed. 
        \end{proof}

    The following example demonstrates that primitive contractions may cause the Picard rank to drop by more than one.
    
    \begin{example} Let $\pi\colon S \to \PP^1$ be a minimal rational elliptic surface with section whose singular fibers are all irreducible. Then by Lemma \ref{lem_to8.2} (1), the divisor $-K_S$ generates an extremal ray of $\Eff(S)$. It induces the elliptic fibration $\pi$. It is an exposed ray: By Lemma \ref{lem_to8.2} (4), we may take $-K_S \in N^1(S)_{\RR} = N_1(S)_{\RR}^{\vee}$ as a supporting function for it. By Lemma \ref{lem_from_contraction_to_cone}, this shows that $\pi$ is a primitive fibration. But note that $\rho(S) - \rho(\PP^1) = 9$. 
    \end{example}

    Now we discuss the contraction associated with a $(K_X + \Delta)$-negative face in the minimal model program. Let $(X, \Delta)$ be a normal $\QQ$-factorial klt pair, and let $F$ be a $(K_X+\Delta)$-negative face of $\NE(X)$. By the cone and contraction theorems (\cite[Theorems 2.4.1 and 2.4.3]{KawamataBook}), the face $F$ is always exposed, and can be associated to a contraction $\pi_{F}\colon X \to Y$ satisfying $\NE(\pi_F) = F$. 
    
    More specifically, let $R$ be a $(K_X+\Delta)$-negative extremal ray of $\NE(X)$. Then the associated contraction $\pi_{R}$ is primitive. 
    When $\pi_{R}$ is a birational contraction, it turns out that the exceptional locus $\Exc(\pi_R)$ is either a prime divisor, or has codimension $\geq 2$ (\cite[Proposition 2.5]{KM98}). We call $\pi_R$ a \emph{primitive divisorial contraction} in the former case and a \emph{primitive small contraction} in the latter.
    
    We do not know whether, for a general primitive birational contraction $\pi\colon X\to Y$ with ${\rm codim}\,\Exc(\pi) = 1$, the locus $\Exc(\pi)$ is a prime divisor.

    We conclude this section with a well-known fact about primitive divisorial contractions.

    \begin{lemma}\label{lem_extremality_exceptional_divisor} Let $(X, \Delta)$ be a normal $\QQ$-factorial klt pair, and let $f\colon X \to Z$ be a primitive divisorial contraction given by a $(K_X+\Delta)$-negative extremal ray. Then the exceptional divisor $E$ of $f$ spans an extremal ray of the cone $\Eff(X)$. Moreover, if $E'$ is a prime divisor on $X$ that is numerically equivalent to a multiple of $E$, then $E=E'$.
    \end{lemma}

    \begin{proof} Note that $Z$ is also $\QQ$-factorial (\cite[Corollary 3.18]{KM98}). We only need to show the following claim: Suppose that $E\equiv u_1 E_1+\ldots + u_s E_s$ with $u_1,\ldots u_s\in\RR_{> 0}$ and $E_1,\ldots, E_s$ prime divisors on $X$. Then each $E_i$ is exactly $E$. 
    
    But we have $u_1 f_{\ast} E_1+\ldots + u_s f_{\ast} E_s \equiv f_{\ast} E = 0$. This implies $f_{\ast} E_i \equiv 0$ for each $i$. But $f_{\ast}E$ is effective, so $f_{\ast} E_i = 0$, which means that $E_i$ is an $f$-exceptional divisor. But $E$ is the unique $f$-exceptional prime divisor, so $E_i=E$.
    \end{proof}

    \subsection{Birational contractions of Calabi--Yau varieties}\label{ssec_contraction_cy} 
The main object of interest in this paper are the minimal models of specific varieties, that are, strict Calabi--Yau manifolds. In this section, we partly work with singular Calabi--Yau varieties and collect some general facts on their birational contractions.
    
    \begin{definition}\label{def_cy}
    
    \begin{enumerate} 
    \item (\cite[Definition 2.2]{GLW22}) A smooth projective variety $X$ is called a \emph{Calabi--Yau manifold} if its canonical divisor $K_X$ is trivial (that is, linearly equivalent to zero) and $h^i(X,\OO_X)=0$ for any $0 < i < \dim X$. If in addition, $X$ is simply connected, we call it a {\it strict Calabi--Yau manifold}.
    
    \item A normal $\QQ$-factorial projective variety $X$ is called \textit{Calabi--Yau} if $K_X$ is numerically trivial. If in addition, $X$ has only terminal (resp. canonical, klt) singularities, we call it a \emph{terminal} (resp. \emph{canonical}, \emph{klt}) \emph{Calabi--Yau variety}.   
    \end{enumerate}
    \end{definition}

    Recall that the minimal models of a strict Calabi--Yau threefold are still strict Calabi--Yau threefolds (\cite{Ko89}). 

    We begin with a well-known fact. 

    \begin{lemma}\label{lem_from_contraction_to_ray_cy} Let $X$ be a klt Calabi--Yau variety, and let $\pi: X \to Y$ be a birational contraction. Then $\NE(\pi) = {\rm NE}(\pi)$ is an exposed face of $\NE(X)$. Furthermore, $\NE(\pi)$ is a ray, or equivalently, $\pi$ is primitive, if and only if $\rho(X/Y) = 1$. 
    \end{lemma}
    	
    	\begin{proof} Uehara explains in \cite[Paragraph below Definition 1.1]{Ue04} that there is a klt pair $(X,\Delta)$ for which $\pi$ is a $(K_X+\Delta)$-negative contraction. The cone and contraction theorems (\cite[Theorems 2.4.1 and 2.4.3]{KawamataBook}) conclude. 
    	\end{proof}

        In the rest of this paper, we will use Lemma \ref{lem_from_contraction_to_ray_cy} frequently without mentioning the boundary divisor $\Delta$ used in its proof. 

\medskip

    The following two results are well-known, describing the geometry of the exceptional divisor of a primitive divisorial contraction of a Calabi--Yau threefold. They are essentially due to Reid, Wilson; see \cite[Corollary 1.14]{Re80}, \cite[Theorem 2.2]{Wi92} together with \cite[p. 231]{Wi93} and \cite[Proposition 3.1]{Wi97}. Related useful discussions are present in \cite[p. 443]{Namikawa94} and \cite[p. 101, Item (v)]{Ue04}. However, please note that contrarily to what Wilson claims in the places cited above, it is still unclear why, for a primitive divisorial contraction $f\colon X\to Z$ of a smooth Calabi--Yau threefold that contracts a divisor $E$ to a curve $f(E)$, the curve  $f(E)$ should be smooth. This point was raised very recently by \cite[Remark 9.17]{BW26} and relayed in \cite[p. 13, footnote]{Lut26}. The issue propagates to some of the statements in other work, such as \cite[Proposition 2.4]{Ue04}. Out of caution and for the sake of completeness, we have decided to spell out the proofs of many facts that we use in the current paper, even when they are not particularly original or challenging.

    \begin{lemma}\label{lem_primitive_contraction_N_1_cy}
    Let $X$ be a smooth Calabi--Yau threefold. Let $f\colon X\to Z$ be a primitive divisorial contraction with exceptional divisor $E$. Denote the inclusion map by $\iota: E \hookrightarrow X$ with the natural linear map $\iota_*\colon N_1(E) \to N_1(X)$.
   Then $f(E)$ is either a point or a curve in $Z$. Moreover, when $f(E)$ is a point, $\dim \iota_*N_1(E) = 1$; when $f(E)$ is a curve, $\dim \iota_*N_1(E) = 2$. 
\end{lemma} 

\begin{proof} The first claim is clear. For the second claim, as in \cite[p. 103, Fact (iii)]{Ue04}, notice that $\dim N_1(X/Z) = 1$ and that the sequence $$0 \to N_1(X/Z) \to N_1(X) \xrightarrow{f_{\ast}} N_1(Z) \to 0$$ is exact. We have $\ker(f_{\ast}) = N_1(X/Z) \subset \iota_{\ast}N_1(E)$. Moreover, if $f(E)$ is a point, then $f_{\ast}(\iota_{\ast}N_1(E))$ is the zero space. If $f(E)$ is a curve, then $f_{\ast}(\iota_{\ast}N_1(E))$ is generated by the class of $f(E)$. This shows the lemma. 
\end{proof}

\begin{lemma}\label{lem_primitive_contraction_cy_easy}
    Let $X$ be a smooth Calabi--Yau threefold. Let $f\colon X\to Z$ be a primitive divisorial contraction with exceptional divisor $E$, and suppose that $f(E)$ is a curve in $Z$. Let $F$ be a general fiber of $f|_E$.
    \begin{enumerate}
        \item The surface $E$ is Gorenstein and the anticanonical divisor $\omega_E^*$ is $f|_E$-ample. 
        \item We have $c_1(\omega_E^*)\cdot F = -E\cdot F = 2.$
        \item The fiber $F$ is isomorphic either to $\PP^1$, or to the union of two copies of $\PP^1$ intersecting transversely in one point.
        \item The surface $E$ is singular along an $f$-horizontal curve $C_0$ if and only if the general fiber $F$ is the union of two copies of $\PP^1$ and $C_0\cap F$ is the node of $F$. In that case, the singularity of $E$ at a general point of $C_0$ is a node along $C_0$, and the normalization of $E$ is a smooth $\PP^1$-bundle over a smooth curve.
    \end{enumerate}
\end{lemma}

\begin{proof} We start by proving (1) and (2).
    Since $X$ is smooth, the effective divisor $E$ is Cartier. Recall that an effective Cartier divisor on a Gorenstein scheme is again Gorenstein (\cite[Lemmas 48.24.5]{stacks-project}). Hence, $E$ is Gorenstein. The same applies to $F\subset E$. Denote by $\omega_E$ the dualizing sheaf of $E$ defined in \cite[Lemmas 48.24.5]{stacks-project} or alternatively in \cite[Section 5.5]{KM98}. Since $E$ is Gorenstein, $\omega_E$ is an invertible sheaf.
The adjunction formula (\cite[Proposition 5.73]{KM98}), the fact that $X$ is Calabi--Yau, and the projection formula (\cite[Exercise II.5.1.(d)]{HarBook}) yield
\begin{align*}
    \omega_E &\cong i^*\cO_X(E)\\
    \omega_F & \cong j^*(\omega_E\otimes \cO_E(F)) \cong j^*\omega_E
\end{align*}
where $i\colon E\hookrightarrow X$ and $j\colon F\hookrightarrow E$ denote the inclusions, and where we use that $F$ is a general fiber to get that $j^*\cO_E(F) \cong \cO_F$. We can now compute
$$\deg\omega_F = c_1(\omega_E)\cdot F = c_1(\cO_X(E))\cdot F= E\cdot F.$$
Since $\cO_X(-E)$ is $f$-ample (\cite[Lemma 2.62]{KM98}), we get that $\omega_E^*$ is $f|_E$-ample. Thus,  $E\cdot F < 0$.

To conclude the proof of (2), we apply a weak version of Riemann--Roch \cite[Lemma 53.5.2 (2)]{stacks-project} and use that the curve $F$ is connected:
$$0 > E\cdot F  = \deg_F \omega_F = 2h^1(F, \cO_F) - 2.$$ 
So we must have $E \cdot F = -2$ and $h^1(F, \cO_F) = 0$.

Next we prove (3). By \cite[Corollary 1.14]{Re80}, the threefold $Z$ has a canonical singularity along the curve $f(E)$, and at a general point $P$ on that curve, the singularity is isomorphic to
$$(P\in f(E))\simeq \mathbb{A}_{\mathbb{C}}^1\times (0\in S),$$
where $0\in S$ is a Du Val surface singularity. Thus the fiber above $P$ is isomorphic to the exceptional divisor of the minimal resolution of the Du Val surface singularity. By (1) and (2), we have that $\omega_{E}^*$ is $f|_E$-ample and
$c_1(\omega_{E}^*)\cdot F = 2.$
Above each smooth point of $C$, the fiber of $f|_E$ is irreducible and non-reduced of multiplicity $2$; reduced with two irreducible components; or reduced irreducible.
This shows that our general fiber $F$ is either a smooth $\PP^1$, or the union of two copies of $\PP^1$ with one intersection point. Concurrently, the singularity of $X$ along $C$ is generically of Du Val type $A_1$ or $A_2$. 

We prove (4). If $F$ is isomorphic to $\PP^1$, then $E$ is smooth over the open set of $f(E)$ where the curve $f(E)$ is smooth and $f|_E$ has reduced irreducible fibers. So all irreducible components of codimension one in $E_{\rm sing}$ are $f$-vertical. This vacuously implies (4).

Suppose now that $F$ is isomorphic to the union of two copies of $\PP^1$ meeting transversely at one point. Let $E'\to E$ be the normalization of $E$ and $C\to f(E)$ be the normalization of the curve $f(E)$. By universal property of the normalization, the fibration $f|_E$ induces a morphism from $E'$ to $C$. We take its Stein factorization; $f'\colon E'\to C'$ is a fibration and $\pi\colon C'\to C$ is a finite cover. Since the normalization of $F$ has two connected components, the cover $\pi$ is of degree $2$.
Let $F'$ denote a general fiber of $f'$. An easy computation shows that
$$c_1(\omega_{E'}^*)\cdot F' = \frac{1}{\deg\pi}c_1(\omega_E^*)\cdot F = 1,$$
using (2) for the last equality.
Since $C'$ is a smooth curve, all fibers of $f'$ are linearly equivalent. Since $c_1(\omega_{E'}^*)$ is a Cartier divisor class, the fibers of $f'$ are all reduced and irreducible. We apply \cite[Theorem II.2.8]{KolRC} and conclude that $E'$ is a smooth $\PP^1$-bundle over $C'$.
\end{proof}

In the rest of this subsection, we focus on small birational contractions of smooth Calabi--Yau threefolds.

    We begin by discussing a general operation called an elementary modification. To define it, we work in the category of compact complex threefolds; the issue is indeed that, even when we start from a smooth projective threefold, its elementary modifications are often non-projective (in fact, they are not even K\"ahler). When an elementary modification happens to relate two projective varieties, it can also be viewed as a flop in the terminology of the minimal model program; see Definition \ref{def_flop_cy} and Remark \ref{remark_flop} (3).

    \begin{example}[{\cite[Section 7]{Fr91}}]\label{ex_elementary modification} 
    Let $X$ be a compact complex threefold (not necessarily projective). A smooth rational curve $C \subset X$ is called \emph{of type $(-1, -1)$}, if it has normal bundle 
    $$\cN_{C/X} \cong \cO_{\PP^1}(-1) \oplus \cO_{\PP^1}(-1).$$ 
    
    Let $C_1, \dots, C_k$ be disjoint smooth rational curves of type $(-1, -1)$ in $X$. Denote by $p: \widetilde{X}\rightarrow X$ their simultaneous blowup and by $E_i \subset \tilde{X}$ the exceptional divisor above $C_i$. Then $E_i\cong\mathbb{P}^{1}\times\mathbb{P}^{1}$ with normal bundle 
    $$\cO_{\tilde{X}}(E)\cong \pi_{i, 1}^{*}\mathcal{O}_{\mathbb{P}^{1}}(-1)\otimes\pi_{i, 2}^{*}\mathcal{O}_{\mathbb{P}^{1}}(-1),$$ where we choose the isomorphism so that $p|_{E_i} = \pi_{i, 1}$ for all $i$. It follows that each $E_i$, and hence each $C_i$, is contractible to an ordinary double point. Let $\overline{X}$ denote the singular complex threefold that results from contracting $C_1, \dots, C_k$ simultaneously to $k$ distinct ordinary double points. Then $\widetilde{X}$ is the blowup of $\overline{X}$ at these $k$ points. In $\widetilde{X}$, we may also contract each $E_i$ in the direction of its second ruling $\pi_{i,2}\colon E_i\to \PP^1$: This gives rise to a morphism $p'\colon \widetilde{X} \rightarrow X'$ to a smooth complex manifold $X'$, with $p'|_{E_i} =\pi_{i, 2}$. The construction is summarized by the following diagram: 
    
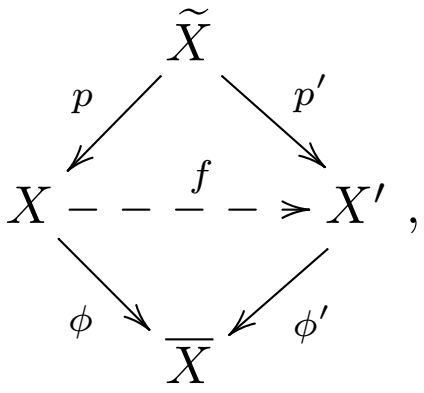
\begin{equation}\label{eq_elementary modification}
    \xymatrix@=1.5em{ & \widetilde{X} \ar[dl]_{p} 
    \ar[dr]^{p'}   \\ X \ar[dr]_{\phi} \ar@{-->}[rr]^{f} & & X' \ , \ar[dl]^{\phi'}   \\ & \overline{X} }
    \end{equation}
    where $f$ is the induced birational map. 
    We call $f \colon X \dashrightarrow X'$ or simply $X'$ the \emph{elementary modification} 
    of $X$ along the curves $C_1,\ldots,C_k$. 
    
    Let $C'_i$ be the image of $E_i$ in $X'$. Note that $C'_i$ is again a smooth rational curve of type $(-1,-1)$. The elementary modification of $X'$ along the curves $C^{\prime}_1,\ldots,C'_k$ is exactly the inverse map $f^{-1} \colon X' \dashrightarrow X$. 
    
    Note that $f$ is an isomorphism in codimension $1$. The map $f_{\ast}\colonec p'_{*}p^{*}$ gives linear isomorphisms $\mathrm{Pic}(X) \to \mathrm{Pic}(X')$ and $H^{*}(X, \mathbb{Z}) \to H^{*}(X', \mathbb{Z})$ (\cite[Lemma 7.1]{Fr91}). In particular, the canonical bundle of $X$ is trivial (resp. torsion) if and only if the canonical bundle of $X'$ is trivial (resp. torsion). Furthermore, the groups $H^{p}(X, \Omega_{X}^{q})$ and $H^{p}(X', \Omega_{X'}^{q})$ are isomorphic for all $p$ and $q$ (\cite[Lemma 7.2]{Fr91}).

    Finally, we notice that, even if $X$ is projective, its elementary modification $X'$ is not necessarily projective (see \cite[Examples 7.6 and 7.7]{Fr91}). 
    \end{example}

    We describe how intersection numbers behave under elementary modification.

    \begin{lemma}\label{lem_intersection_elementary_modification}
    Keep the notation as in Example \ref{ex_elementary modification}. Let $L \in H^{2}(X, \RR)$. 
   \begin{enumerate}
   \item We have $f_*L\cdot C^{\prime}_i = - L\cdot C_i$ for every $i$. 
       \item If we have $L \cdot C_i = 0$ for each $i$, then $p^{\ast}L = p'^{\ast}f_*L$.
       \item For any curve $C \subset X$ disjoint from all the $C_i$, we have 
       $f_*L\cdot f(C) = L\cdot C.$
   \end{enumerate}
    \end{lemma}

   \begin{proof} For (1), see \cite[Lemmas 7.4 and 7.5]{Fr91}. Note that (2) follows immediately from the equality
   \[ p^{\ast}L + \sum^k_{i=1} \ (L \cdot C_i) \cdot E_i = p'^{\ast}L' \]
   proved in \cite[Equation (7.4.1)]{Fr91}. This equality again, together with the projection formula, yields (3).
   \end{proof}

    The notion of a flop plays a role in the birational geometry of Calabi--Yau varieties. The terminology about flops tends to vary from author to author across the literature. Here, we follow Kawamata \cite{Ka88}: We reserve the name flop for birational maps that only involve projective varieties.

    \begin{definition}[{\cite[p. 114]{Ka88}}]\label{def_flop_cy}
    Let $\phi\colon X \to \overline{X}$ be a birational morphism of normal projective varieties,  satisfying
    \begin{itemize}
    \item $X, \overline{X}$ have at most canonical singularities, and $X$ is $\QQ$-factorial, 

    \item $\phi$ is an isomorphism in codimension $1$, 

    \item the relative Picard rank $\rho(X/\overline{X})$ is $1$. 
    \end{itemize}
    A \emph{flop} of $\phi$ is a birational morphism $\phi'\colon X' \to \overline{X}$ satisfying the following conditions:
    
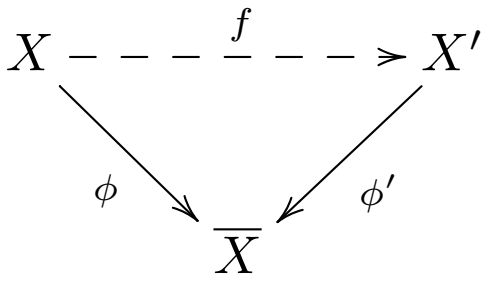
\begin{equation}
    \xymatrix{X \ar[dr]_{\phi} \ar@{-->}[rr]^{f} & & X' \ar[dl]^{\phi'}   \\ & \overline{X} }
    \end{equation}
    \begin{enumerate}
    \item[(i)] $X'$ has at most canonical singularities, and is $\QQ$-factorial, 

    \item[(ii)] $\phi'$ is an isomorphism in codimension $1$, 

    \item[(iii)] $\rho(X'/\overline{X})= 1$, 
    \item[(iv)] $f_{\ast}\Amp(X/\overline{X}) = - \Amp(X'/\overline{X})$, where $f \colonec \phi'^{-1} \circ \phi$. 
    \end{enumerate}
    
   Abusing terminology, we also call the birational map $f$ a flop.
   \end{definition}

    \begin{remark}\label{remark_flop} 
    \begin{enumerate}
    
        \item The above birational map $f \colon X \dashrightarrow X'$ is an isomorphism in codimension $1$, and hence  induces linear isomorphisms $$f_{\ast} = (f^{-1})^{\ast}: N^1(X)_{\RR} \to N^1(X')_{\RR}.$$
    Moreover, $f^{-1}$ is a flop of $\phi'$ by definition.
    
    \item When $X$ is a Calabi--Yau variety with canonical singularities and $\phi \colon X \to \overline{X}$ is a primitive small contraction, then a flop of $\phi$ exists (by \cite{Ka88, Ko89} in dimension $3$ and \cite{BCHM10} in arbitrary dimension) and is unique up to isomorphism. The latter makes us able to say ``the'' flop of $\phi$. 

    \item Let $X$ be a projective threefold  and let $C\subset X$ be a $(-1,-1)$-curve. Suppose that contracting $C$ to a point gives rise to a contraction $\phi\colon X\to \overline{X}$ with $\overline{X}$ projective. See Example \ref{ex_elementary modification} for $k=1$ and Diagram \eqref{eq_elementary modification} therein. In the notation of Diagram \eqref{eq_elementary modification}, note that $X'$ is projective by \cite[p. 123]{Fr91} and that $f$ is a flop. The only thing to check is Condition (iv) and it follows from Lemma \ref{lem_intersection_elementary_modification} (1).
     \end{enumerate}
    \end{remark}

    \subsection{Young diagrams}\label{sec:young}
    
	\begin{definition}
		A {\it Young diagram} is a finite collection of cells arranged in a sequence of left-justified rows of non-increasing length.
	\end{definition}

	\begin{definition}
		Let $T$ be a Young diagram. We introduce some \textit{ad hoc} notation. 
		\begin{itemize}
			\item[$c_T$] denotes the number of columns of $T$, equivalently the length of the longest row of $T$. We may write $c$ for short.
			\item[$r_T$] denotes the  number of rows of $T$, equivalently the length of the longest column of $T$. We may write $r$ for short.
			\item[--] A {\it block column} of $T$ is the
            union of all columns of $T$ that have a same given length. A {\it block row} of $T$ is the
            union of all rows of $T$ that have a same given length.
			\item[--] A {\it block corner} of $T$ is a collection of cells obtained as the intersection of a block column $C$ of $T$ with the shortest block row $R_C$ such that $R_C\cap C\neq\varnothing$. Equivalently, it is the intersection of a block row $R$ of $T$ with the shortest block column $C_R$ such that $C_R\cap R\neq\varnothing$.
            \item[--] The $r\times c$ rectangle can be viewed as the Young diagram made of $r$ identical rows of length $c$. We denote it by $T_{r,c}$.
            \item[--] We say that a cell of the $r\times c$ rectangle has \textit{coordinates} $(i,j)$ if it is at the intersection of the $i$-th row and $j$-th column. Rows are ordered from top to bottom and columns from left to right. As a shortcut, we may also denote by $(i,j)$ the cell with these coordinates. 
		\end{itemize}
	\end{definition}

    \begin{example}
        The rectangular diagram $T_{r,c}$ has exactly one block corner, consisting of all cells.
    \end{example}
	
\begin{example} 
	Let $T$ be the Young diagram with three rows, of lengths $5,4,1$. It has five columns, of lengths $3,2,2,2,1$. We have $c_T = 5$ and $r_T = 3$.
	The diagram $T$ admits three block corners, which we represent in three different colors.
    
\begin{figure}[h!]
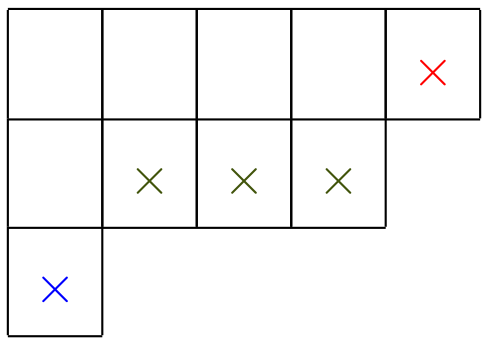

\centering
\renewcommand{\arraystretch}{1.7}
\begin{tabular}{ccccc}
\hline
\multicolumn{1}{|c|}{\phantom{$\times$}} 
& \multicolumn{1}{|c|}{\phantom{$\times$}}
& \multicolumn{1}{|c|}{}
& \multicolumn{1}{|c|}{}
& \multicolumn{1}{|c|}{\textcolor{red}{$\times$}}\\
\cline{1-5}
\multicolumn{1}{|c|}{} 
& \multicolumn{1}{|c|}{\textcolor{mygreen}{$\times$}} 
& \multicolumn{1}{|c|}{\textcolor{mygreen}{$\times$}}
& \multicolumn{1}{|c|}{\textcolor{mygreen}{$\times$}} 
& \\
\cline{1-4}
\multicolumn{1}{|c|}{\textcolor{blue}{$\times$}} 
& & & &\\
\cline{1-1}
\end{tabular}
\caption{The block corners of a Young diagram.}
\end{figure}
\end{example}

\begin{definition}
   Let $T$ be a Young diagram. We denote by $T^{\vee}$ the \textit{complementary Young diagram to $T$}, that is the collection of cells of the $r\times c$ rectangle that are outside of $T$. It can itself be viewed as a Young diagram (when rotated it by a half-turn), and in that sense we can refer to the block corners of $T^{\vee}$. Note that the cells in the block corners of $T^{\vee}$ are in the $r\times c$ rectangle but outside of $T$.
\end{definition}
	
	\begin{example}
        The following figure shows the block corners of $T$ and $T^{\vee}$ at once.
        \begin{figure}[h!]
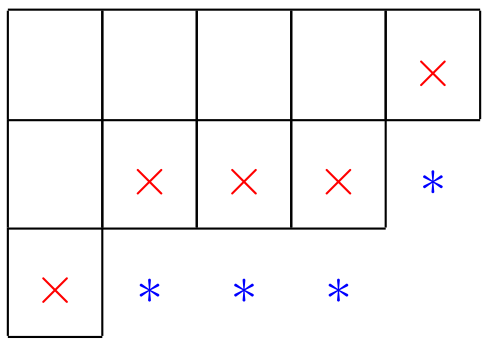

\centering
\renewcommand{\arraystretch}{1.7}
\begin{tabular}{ccccc}
\hline
\multicolumn{1}{|c|}{\phantom{$\times$}} 
& \multicolumn{1}{|c|}{\phantom{$\times$}}
& \multicolumn{1}{|c|}{}
& \multicolumn{1}{|c|}{}
& \multicolumn{1}{|c|}{\textcolor{red}{$\times$}}\\
\cline{1-5}
\multicolumn{1}{|c|}{} 
& \multicolumn{1}{|c|}{\textcolor{red}{$\times$}} 
& \multicolumn{1}{|c|}{\textcolor{red}{$\times$}}
& \multicolumn{1}{|c|}{\textcolor{red}{$\times$}} 
& \textcolor{blue}{$\ast$}\\
\cline{1-4}
\multicolumn{1}{|c|}{\textcolor{red}{$\times$}} 
& \textcolor{blue}{$\ast$}
& \textcolor{blue}{$\ast$}
& \textcolor{blue}{$\ast$}
&\\
\cline{1-1}
\end{tabular}
\caption{The block corners of a Young diagram and of its complement.}
\end{figure}
\end{example}

The following result is elementary enough that we include it without proof.

    \begin{lemma}\label{lem_elementary_young_diagram} Let $T$ be a Young diagram with $r$ rows and $c$ columns.
    \begin{enumerate}
        \item Let $x$ be a cell in $T$. There is a permutation of the rows and the columns of $T$ that arranges $T\setminus\{ x\}$ into a Young diagram if and only if $x$ is in a block corner of $T$. 
        \item Let $s$ be a cell in the rectangle of shape $(r+1,c+1)$ outside of $T$. There is a permutation of the rows and the columns of $T$ that arranges $T\cup\{ s\}$ into a Young diagram if and only if one of the following holds:
        \begin{enumerate}
            \item[(i)] $s$ is in a block corner of $T^{\vee}$;
            \item[(ii)] or $s$ is in the $(r+1)$-th row and in one of the columns of maximal length of $T$;
            \item[(iii)] or  $s$ is in the $(c+1)$-th column and in one of the rows of maximal length of $T$.
        \end{enumerate}
    \end{enumerate}
    \end{lemma}

    \section{Useful results on Schoen threefolds}\label{sec_cones_schoen} 
    Throughout this paper, we define a \textit{Schoen threefold} as a threefold arising from the following construction.

    \begin{construction}\label{setting_Schoen_threefold} For $i=1,2$, let $\phi_i: S_i \to \PP^1$ be a relatively minimal rational elliptic surface that admits a section. Note that $-K_{S_i}$ is globally generated. We assume the following three very general conditions:
		\begin{enumerate} 
			\item[(i)] The generic fibers of $\phi_1$ and $\phi_2$ are non-isogenous.
			\item[(ii)] All singular fibers of $\phi_1$ and $\phi_2$ are irreducible.  
			\item[(iii)] For each $t \in \PP^1$, either $\phi_1^{-1}(t)$ or $\phi_2^{-1}(t)$ is smooth.
        \end{enumerate}
		Then, the fiber product $X \cnec S_1 \ptimes S_2$ over $\PP^1$ is a smooth strict Calabi--Yau threefold, which we call a \textit{Schoen threefold}. 
        We further know that $\rho(X) = 19$ 
        by \cite[Proof of Proposition 1.1 (A), 1st paragraph]{Na91}. 
\end{construction} 

We will use the notation in Construction \ref{setting_Schoen_threefold} throughout the paper. It is summarized in the following Cartesian diagram:
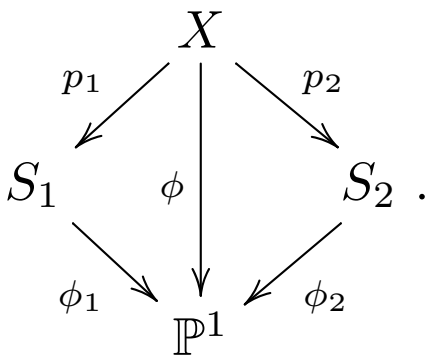
\[ \xymatrix@=1.5em{ & X \ar[dl]_{p_1} \ar[dd]_{\phi} \ar[dr]^{p_2}   \\
			S_1 \ar[dr]_{\phi_1} & &     S_2 \ . \ar[dl]^{\phi_2}   \\
			& \PP^1 } \]

\begin{remark}\label{rem_clarification_assumption} 
The name ``Schoen threefolds'' was introduced in \cite{GLW22} as a tribute to Schoen's work \cite{Sc88} on certain fiber products of rational elliptic surfaces. Note however that \cite{Sc88} only mentions Construction \ref{setting_Schoen_threefold} in passing and promptly relaxes Assumptions (i--iii) in order to focus on singular Calabi--Yau threefolds and their small resolutions.

Schoen threefolds as in Construction \ref{setting_Schoen_threefold} were notably studied by Namikawa in \cite{Na91} and Grassi--Morrison in \cite{GM93}. In some statements such as \cite[Proposition 2.2]{Na91}, it is additionally assumed that the surfaces $S_i$ are general, and in particular, that all singular fibers of $\phi_1$ and $\phi_2$ are irreducible rational nodal curves.
	\end{remark}

    \subsection{Cones of divisors of a Schoen threefold}\label{ssec-schoen-cones}
We recall a natural description of the N\'eron--Severi space of $X$ from \cite[Proof of Proposition 1.1 (A), 1st paragraph]{Na91} (see also \cite[Lemma 5.1]{GLW22}).
There is a decomposition: 
    \begin{equation}\label{eq_decomposition_NS_schoen} 
    N^1(X)_{\RR} = p_1^*N^1(S_1)_{\RR} + p_2^*N^1(S_2)_{\RR}.\end{equation}
    Moreover, the linear subspace
    $p_1^*N^1(S_1)_{\RR} \cap p_2^*N^1(S_2)_{\RR}$ is of dimension $1$ and is generated by the class $p_1^*K_{S_1}=p_2^*K_{S_2}$.  

The next proposition records results scattered across \cite{Na91,GM93,GLW22,GLSW24}.
	\begin{proposition}\label{prop_decomposition_cones} 
		Let $X$ be a Schoen threefold. Then we have 
		\begin{enumerate}
			\item $p_1^*\Eff(S_1) + p_2^*\Eff(S_2) = \Eff(X) = \Effp(X) = \Pseff(X)$, 
			
			\item $p_1^*\Nef(S_1) + p_2^*\Nef(S_2) = \Nef(X) = \Nefp(X) = \Nefe(X)$,
			
			\item $p_1^*\Bigc(S_1) + p_2^*\Bigc(S_2) = \Bigc(X)$, 
			
			\item  $p_1^*\Amp(S_1) + p_2^*\Amp(S_2) = \Amp(X)$,
			
			\item $\Move(X) = \Movp(X) = \Mov(X)$.   
		\end{enumerate}
	\end{proposition} 
	
	\begin{proof}	
	The first equality in (1) is due to Namikawa; see \cite[Proof of Proposition 1.1 (A)]{Na91}, \cite[Proposition 7.1]{GLSW24}. Since $\Eff(S_i)$ is a closed cone by Lemma \ref{lem_to8.2} (2) and since taking closure distributes over Minkowski sums of strictly convex cones (\cite[Corollary 9.1.1]{Ro70}), we derive that $\Eff(X) = \Pseff(X)$. The obvious inclusions $\Eff(X) \subset \Effp(X) \subset \Pseff(X)$ allow to conclude the proof of (1). 
		
	In (2), the first equality is \cite[Proposition 3.1]{GM93}. The other equalities are easy to derive and proven notably in \cite[Theorem 1.6]{GLW22}. 
		
	We note that (1) implies (3) and that (2) implies (4), since taking relative interiors distributes over Minkowski sums (\cite[Corollary 6.6.2]{Ro70}). 
		
	For	(5), we first recall the inclusions $\Move(X) \subset \Movp(X) \subset \Mov(X)$ from \cite[Proposition 2.4]{Ka97} (see also \cite[Corollary 4.9]{GLSW24}). But by (1), the cone $\Eff(X)$ is closed, so $\Move(X) = \Mov(X)$ as wished.
	\end{proof} 

The following corollary involves the relationship between the vertices of the Minkowski sum of two convex sets and the vertices of the two sets (Lemma \ref{lem_extremal_ray_sum_of_cones}). An analogous result also holds for the nef cone of $X$; see \cite[Corollary 1.5]{GLW22}.
    \begin{corollary}\label{cor_extremal_ray_cone_schoen} Let $X$ be a Schoen threefold. The extremal rays of $\Eff(X)$ are exactly the pullbacks of the extremal rays of $\Eff(S_1)$ and $\Eff(S_2)$.
    \end{corollary}

    \begin{proof} In order to apply Lemma \ref{lem_extremal_ray_sum_of_cones} (2), we note that
    $$\Span p_1^*\Eff(S_1)\cap \Span p_2^*\Eff(S_2)  = \Span \phi^*\cO_{\PP^1}(1),$$
    for the induced fibration $\phi\colon X\to\PP^1$ in Construction \ref{setting_Schoen_threefold}, where $\phi^*\cO_{\PP^1}(1)$ generates extremal rays of both $p_i^*\Eff(S_i)$ by Lemma \ref{lem_to8.2} (1). Corollary \ref{cor_extremal_ray_cone_schoen} now follows from Proposition \ref{prop_decomposition_cones} (1) and Lemma \ref{lem_extremal_ray_sum_of_cones} (2).  
    \end{proof}

To conclude this section, we want to describe the intersection $\Mov(X)\cap\partial\Eff(X)$ in terms of the geometry of $X$. This is the topic of Proposition \ref{prop_movnonbig} below, which will play an important role when we later describe the fibrations of the minimal models of $X$. But let us first show a technical lemma.

    \begin{lemma}\label{lem_non-pseudo-effective} Let $X=S_1\times_{\PP^1} S_2$ be a Schoen threefold. For $i=1,2$, let $D_i\in \overline{\Eff}(S_i)$ be a class that is not proportional to $-K_{S_i}$. Assume that $$D=p_1^*D_1+p_2^*D_2 \in \partial\,\Eff(X).$$ 
    Then, for any $\varepsilon > 0$ and $i=1,2$, the class $D_i + \varepsilon K_{S_i}$ is non-pseudoeffective. 
    \end{lemma}

    \begin{proof} Suppose by contradiction (and by symmetry) that $D_1 + \varepsilon_0 K_{S_1}$ is pseudoeffective for some $\varepsilon_0 > 0$. Since $-K_{S_1}$ is effective, the class $D_1 + \varepsilon K_{S_1}$ is also pseudoeffective for any $\varepsilon_0\ge \varepsilon > 0$. Consider the decomposition 
        $$D= p_1^*(D_1 + \varepsilon K_{S_1}) +p_2^*(D_2 -  \varepsilon K_{S_2}) \in \partial\,\Eff(X).$$ 
        By Lemma \ref{lem_to8.2} (3a), the class $D_2 -  \varepsilon K_{S_2}$ is big for any $\varepsilon > 0$, so by Proposition \ref{prop_decomposition_cones} (3), the class $D_1+ \varepsilon K_{S_1}$ is in $\partial\,\Eff(S_1)$. 
        Since $ \partial\,\Eff(S_1)$ is a closed set, we let $\varepsilon$ tend to zero and get that $D_1 \in \partial\,\Eff(S_1)$. But then Lemma \ref{lem_to8.2} (3b) creates a contradiction (as $D_1 + \varepsilon_0 K_{S_1}$ is pseudoeffective). 
        \end{proof}
        
	\begin{proposition}\label{prop_movnonbig} 
		Let $X=S_1\times_{\PP^1} S_2$ be a Schoen threefold. Then the following three sets are equal:  
        \begin{enumerate}
        \item[(i)] $\Mov(X)\cap \partial\,\Eff(X)$, 

        \item[(ii)] $\Nef(X)\cap\partial\,\Eff(X)$, 

        \item[(iii)] $p_1^{\ast}\Nef(S_1) \cup p_2^{\ast}\Nef(S_2) \cup \left\{p_1^*D_1+p_2^*D_2\mid D_i\in\Nef(S_i), \,{D_i}^2=0\right\}$.
        \end{enumerate}
	\end{proposition}
	
	\begin{proof} 
    The inclusion (ii) $\subset$ (i) is clear. 
    
    Next, we compute the cubic self-intersection form on $N^1(X)_{\RR}$. For a class of the form $D=p_1^*D_1+p_2^*D_2$ with $D_i\in N^1(S_i)_{\RR}$ for $i=1,2$, we claim that
    \begin{equation}\label{eq_cubicschoen}
    D^3 = 3 (-K_{S_2}\cdot D_2){D_1}^2 + 3 (-K_{S_1}\cdot D_1){D_2}^2.
    \end{equation}
   Indeed, the class $p_1^*({D_1}^2)$ is the pullback of a zero-cycle  of degree ${D_1}^2$ on $S_1$, hence is numerically equivalent to $({D_1}^2)F$, for $F$ denoting a general fiber of $p_1$. We then use the fact that ${p_1}_*F = 0$ and ${p_2}_*F = -K_{S_2}$ and the projection formula to conclude.
    
  Rewriting (ii) as the set 
  $\{ D\in\Nef(X)\mid D^3\neq 0\},$ we see that Identity \eqref{eq_cubicschoen} provides the inclusion (iii) $\subset$ (ii).
    
 We now show the inclusion (ii) $\subset$ (iii). Let $D \in \Nef(X)\cap\partial\,\Eff(X)$. By Proposition \ref{prop_decomposition_cones} (2), we can write $D=p_1^*D_1+p_2^*D_2$ with $D_i\in \Nef(S_i)$ for $i=1,2$. Using that $D$ is nef non-big and Identity \eqref{eq_cubicschoen} again, we obtain:
    $$(-K_{S_2}\cdot D_2) {D_1}^2 = (-K_{S_1}\cdot D_1){D_2}^2 = 0.$$
    If $D_1$ is proportional to $-K_{S_1}$, then we can use the identity $p_1^{\ast}(-K_{S_1}) = p_2^{\ast}(-K_{S_2})$ to rewrite $D$ as an element of $p_2^*\Nef(S_2)$, and obtain that $D\in$ (iii). The same argument works if $D_2$ is proportional to $-K_{S_2}$. Last, we can assume that neither $D_i$ is proportional to $-K_{S_i}$ and apply the Hodge index theorem to get $-K_{S_i}\cdot D_i > 0$. So we must have ${D_i}^2 = 0$ for both $i=1,2$ and again in this case, $D\in$ (iii).

    We finally show the inclusion (i) $\subset$ (iii). Let $D\in \Mov(X)\cap \partial\,\Eff(X)$. By Proposition \ref{prop_decomposition_cones} (1), we can write $D=p_1^*D_1+p_2^*D_2$ with $D_i\in \overline{\Eff}(S_i)$.
 If $D_1$ is proportional to $-K_{S_1}$, we rewrite $D$ as $p_2^*D'_2$ for a class $D'_2$ on $S_2$. Since $p_2^*$ preserves linear systems, we have that $D'_2\in \Mov(S_2)$. As $S_2$ is a surface, it means that $D'_2$ is nef, as wished. The same argument works for $D_2$. We can now assume that neither $D_i$ is proportional to $-K_{S_i}$. Our plan is to prove that $D_1$ and $D_2$ are nef. Indeed from there, we get that $D$ is nef and conclude by the equality (ii)=(iii).
   
   We argue by contradiction, supposing (by symmetry) that $D_2$ is not nef. By Lemma \ref{lem_to8.2} (1), there is a $(-1)$-curve $B$ on $S_2$ such that $D_2\cdot B < 0$ . Since $D\in\Mov(X)$, the restriction of $D$ to the surface $S_B = S_1\ptimes B$ is pseudoeffective. Since $B$ is a section of $\phi_1: S_1\to \PP^1$, the surfaces $S_1$ and $S_B$ are canonically isomorphic. Under this identification, we will show that
    \begin{equation}\label{eq_equality_divisors_S_1} D|_{S_B} = D_1 - (D_2\cdot B) K_{S_1}.
    \end{equation} 
Once this equality is established, we note that by Lemma \ref{lem_non-pseudo-effective}, every class of the form $D_1+\varepsilon K_{S_1}$ for $\varepsilon > 0$ is non-pseudo-effective. This is a contradiction, as wished.
    
To conclude, we last prove Equality \eqref{eq_equality_divisors_S_1}.  Since the $(-1)$-curves span the N\'eron--Severi space on $S_1$, it suffices to check that for a $(-1)$-curve $C$ on $S_1$, we have
$$D|_{S_B} \cdot (C \times_{\PP^1} B) = \left(D_1 - (D_2\cdot B) K_{S_1}\right)\cdot C.$$
But this immediately follows from the projection formula for $p_1$ and $p_2$.
	\end{proof}

    We now state an abundance result for minimal models of a Schoen threefold.

\begin{proposition}\label{prop_abundance_schoen}
    Let $Y$ be a minimal model of a Schoen threefold $X$. Then $\Nef(Y)$ is spanned by semiample Cartier divisor classes.
\end{proposition}

\begin{proof} By Proposition \ref{prop_decomposition_cones} (1), the cone $\Eff(X)$ is closed. So the cone $\Eff(Y)$ is closed as well. 
This implies that $\Nef(Y)=\Nefe(Y)$.
By \cite[Theorem 2.15]{LOP18}, we deduce $\Nef(Y)=\Nefp(Y)=\Nefe(Y)$, so every extremal ray of the cone $\Nef(Y)$ is spanned by an effective Cartier divisor class. By \cite[Theorem 2.1]{Og93}, any nef effective Cartier divisor on $Y$ is semiample, which concludes.
\end{proof}

    \subsection{Cone of curves of a Schoen threefold} \label{sec_mori_schoen}

The goal of this section is to prove the following result. 

\begin{proposition}\label{prop_mori_cone_schoen} Let $X$ be a Schoen threefold. The cone of curves ${\rm NE}(X)$ is closed and generated by its exposed rays. Its extremal rays are generated by the fibers of both fibrations $p_1,p_2$ and by all curves of the form $\ell \times_{\PP^1} m$ for $\ell\subset S_1$ and $m\subset S_2$ both $(-1)$-curves.
\end{proposition}

In particular, Proposition \ref{prop_mori_cone_schoen} implies that the two fibrations $p_1,p_2$ are primitive.

 Our strategy is to first show that the set of exposed rays of the Mori cone of $X$ is a subset of the set rays generated by the fibers of $p_1,p_2$ and by the curves of the form $\ell\ptimes m$. For that, we start by describing the primitive contractions of a Schoen threefold. 

     We describe the primitive birational contractions. The part of this proposition that concerns small contractions can be derived from Namikawa's result \cite[Proposition 1.1]{Na91} but is also easy to prove immediately. 
    \begin{proposition}\label{prop_primitive_small_contraction_schoen}  Let $X$ be a Schoen threefold. 
    
    \begin{enumerate}
        \item Let $\ell\subset S_1$ and $m\subset S_2$ be $(-1)$-curves. The class of the curve $\ell \times_{\PP^1} m$ generates an exposed ray of $\NE(X)$, that can be contracted by a primitive small contraction.
        \item Every primitive birational contraction on $X$ is the small contraction of an exposed ray of the form given in (1).
    \end{enumerate} 
    \end{proposition} 

    \begin{proof}
    (1) By Castelnuovo's contraction criterion, $i=1,2$, we can find nef and big divisors $D_i$ on $S_i$ that have positive intersection with every curve except for $\ell$ and $m$ respectively. The divisor $D=p_1^*D_1+p_2^*D_2$ is nef and big, and has positive intersection with every curve on $X$ except for $\ell\ptimes m$. Since $D$ is semiample by Proposition \ref{prop_abundance_schoen}, it induces a primitive small contraction of $X$, as wished.

    (2) Let $\varepsilon\colon X\to X_0$ be a primitive birational contraction. Let $D=\varepsilon^*H$ for a very ample Cartier divisor $H$ on $X_0$. By Proposition \ref{prop_decomposition_cones} (2), we can write $D=p_1^*D_1+p_2^*D_2$ where $D_i$ is nef on $S_i$. Since $D$ is big, by Proposition \ref{prop_movnonbig}, neither $D_i$ is proportional to $-K_{S_i}$, so $-K_{S_i}\cdot D_i > 0$ for $i=1,2$. Since the Mori cone $\NE(S_i)$ is generated by $-K_{S_i}$ and the $(-1)$-curves, we have a dichotomy: for $i=1,2$, either $D_i$ is ample or it has zero intersection with a $(-1)$-curve on $S_i$. 
    
    But if one of the two divisors, say $D_1$, is ample, then for any curve $C$ contracted by $\varepsilon$, we have
    $$0 = D\cdot C = D_1\cdot {p_1}_*(C) + D_2\cdot {p_2}_*(C) \ge 0,$$
    so $C$ is contained in a fiber of $p_1$. So ${p_2}_*C$ is contained in a fiber of $\phi_2$, hence is a fiber of $\phi_2$ (by the irreducibility assumption in Construction \ref{setting_Schoen_threefold}), thus $D_2\cdot {p_2}_*(C)  = D_2\cdot (-K_{S_2}) > 0$, a contradiction.
    
    Hence, we can find some $(-1)$-curves $\ell\subset S_1$ and $m\subset S_2$ such that $D_1\cdot \ell=D_2\cdot m = 0$. By the projection formula, $\varepsilon$ contracts $\ell\ptimes m$, thus by its primitivity, $\varepsilon$ must be the (small) contraction of $\ell\ptimes m$ constructed in (1). 
    \end{proof}

 We continue with the fibrations. 

 \begin{proposition}\label{prop_fibration_schoen} Let $X$ be a Schoen threefold. The set of primitive fibrations of $X$ is a subset of $\{p_1,p_2\}$.
 \end{proposition}

\begin{proof} Consider a fibration $f\colon X\to B$ and let $D$ be the pullback of a very ample Cartier divisor on $B$ to $X$. By Proposition \ref{prop_movnonbig}, we have 
    \begin{align*}
    \Nef(X)\cap\partial\,\Eff(X) = \ &p_1^{\ast}\Nef(S_1) \cup p_2^{\ast}\Nef(S_2) \\ 
    &\cup \left\{p_1^*D_1+p_2^*D_2\mid D_i\in\Nef(S_i), \,{D_i}^2=0, \,i = 1, 2\right\}.    
    \end{align*}  
If $D \in p_i^{\ast}\Nef(S_i)$, then $f$ factors through $p_i$. Hence, if $f$ is a primitive fibration, it must be $p_i$.

Now we assume that $D$ is not in the union $p_1^{\ast}\Nef(S_1) \cup p_2^{\ast}\Nef(S_2)$. We write $D = p_1^*D_1+p_2^*D_2$ with $D_i \in \Nef(S_i)$ and ${D_i}^2=0$. Since $p_1^*(-K_{S_1}) = p_2^*(-K_{S_2})$ is in the intersection $p_1^{\ast}\Nef(S_1) \cap p_2^{\ast}\Nef(S_2)$, we note that neither of the $D_i$ can be proportional to $-K_{S_i}$.  
This shows that $D_i\cdot (-K_{S_i}) > 0$. Since $D_i$ is not ample, it must have zero intersection with the generator of one of the extremal ray of the Mori cone $\NE(S_i)$. So there are $(-1)$-curves $\ell\subset S_1$ and $m\subset S_2$ such that 
$$D_1\cdot \ell = D_2\cdot m = 0.$$
The curve $\ell\ptimes m$ has zero intersection with $D$, so it is contracted by $f$. But by Proposition \ref{prop-markedMMsample}, there is a primitive small contraction $\gamma$ of $X$ that contracts precisely the curve $\ell\ptimes m$. Hence, $f$ factors through $\gamma$, and so it is not a primitive fibration.
\end{proof}

The key of the next lemma is Theorem \ref{thm_approx_extremal_by_exposed} and a good understanding of the accumulation of certain sets of rays.
    
	\begin{lemma}\label{lem_limit rays_mori_cone_schoen} Let $X$ be a Schoen threefold. Then the extremal rays of $\NE(X)$ are contained in the set of rays generated by the fibers of the two fibrations $p_i$ and the curves of the form $\ell \ptimes m$ where $\ell$ and $m$ are $(-1)$-curves on $S_1$ and $S_2$ respectively. 
	\end{lemma}
	
	\begin{proof}
     By Straszewicz's theorem (\cite[Theorem 18.6]{Ro70}), every extremal ray arises as a limit of exposed rays. But by Propositions \ref{prop_from_ray_to_contraction} and \ref{prop_abundance_schoen}, each exposed ray can be contracted by a primitive contraction. Our classification of the primitive contraction of $X$ in Propositions \ref{prop_primitive_small_contraction_schoen} and \ref{prop_fibration_schoen} thus shows that the exposed rays of $\NE(X)$ are in the set of rays generated by the fibers of the two fibrations $p_i$ and the curves of the form $\ell \times m$ where $\ell$ and $m$ are $(-1)$-curves on $S_1$ and $S_2$ respectively. 
     
     To conclude, we are now left to show that the rays generated by the fibers of $p_1$ and $p_2$ are the only possible limit extremal rays of the set of rays of the form $\RR_{>0}[\ell\ptimes m]$.
    Let $(R_k)_{k\in\NN}$ be a sequence of pairwise distinct rays of the form 
    $$R_k = \RR_{\geq 0} [\ell_k \times_{\PP^1} m_k] \subset \NE(X),$$ which converges to an extremal ray of $\NE(X)$. Let $\xi\neq 0$ be a generator of this limit ray, and set
    $$\xi_k \colonec a_k [\ell_k \times_{\PP^1} m_k] \in R_k$$ 
    with $a_k \in \RR_{>0}$ such that $(\xi_k)$ converges to $\xi$. 
    By continuity of linear maps, for $i=1,2$, $({p_i}_{\ast}\xi_k)$ converges to ${p_i}_{\ast}\xi$. This yields a converging sequence of rays spanned by $(-1)$-curves in $S_i$, which by \cite[Proof of Theorem 8.2, p. 1193, 5th paragraph]{To08} (see also \cite[p. 833, the paragraph before Theorem 1.1]{GM93}), yields that ${p_i}_{\ast}\xi \in \RR_{\geq 0}[-K_{S_i}].$

    Let $F_i$ denote a fiber of $p_i$. Writing $(p_i)_{\ast}\xi = \gamma_i [-K_{S_i}]$ for some $\gamma_i \geq 0$, we claim that
    $$\xi = \gamma_1F_2 + \gamma_2 F_1.$$
We can check this claim dually by intersecting with any divisor $D= p_1^{\ast}D_1 + p_2^{\ast}D_2$ in $N^1(X)_{\RR}$:
\begin{align*}
    \xi \cdot D &= (p_1)_{\ast}\xi \cdot D_1 + (p_2)_{\ast}\xi \cdot D_2 \\
        &= \gamma_1 (-K_{S_1})\cdot D_1 + \gamma_2 (-K_{S_2})\cdot D_2 \\
        &= \gamma_1 F_2\cdot p_1^{\ast}D_1 + \gamma_2 F_1\cdot p_2^{\ast}D_2 \\ 
        &= (\gamma_1 F_1 + \gamma_2 F_2) \cdot (p_1^{\ast}D_1 + p_2^{\ast}D_2)\\
        &= (\gamma_1 F_1 + \gamma_2 F_2) \cdot D,
    \end{align*}
 using that $F_i\cdot p_i^*D_i=0$ for the second-to-last equality. Since we assumed that $\xi$ spans an extremal ray of $\NE(X)$, it lies in $\RR_{> 0}[F_1]$ or $\RR_{> 0}[F_2]$, as wished.
	\end{proof}

We can now prove Proposition \ref{prop_mori_cone_schoen}.

\begin{proof}[Proof of Proposition \ref{prop_mori_cone_schoen}] By Lemma \ref{lem_limit rays_mori_cone_schoen}, the extremal rays of $\NE(X)$ are contained in the set of rays generated by the fibers of the two fibrations $p_i$ and the curves of the form $\ell \ptimes m$ where $\ell$ and $m$ are $(-1)$-curves on $S_1$ and $S_2$ respectively. By Proposition \ref{prop_generating_cone_extremal_rays}, $\NE(X)$ is generated by the extremal rays, and a fortiori by the larger set of rays. But they are all in the cone ${\rm NE}(X)$, so ${\rm NE}(X)=\NE(X)$ is closed. By Proposition \ref{prop_primitive_small_contraction_schoen} (1), the ray generated by the curve $\ell \ptimes m$ is exposed. Finally, note that the fibers of $p_1$ and $p_2$ are isomorphic to fibers of $\phi_2\colon S_2\to \PP^1$ and $\phi_1\colon S_1\to \PP^1$ respectively, which are by assumption irreducible (see Construction \ref{setting_Schoen_threefold}). Hence by Lemma \ref{lem_from_contraction_to_ray_irr_fiber}, the rays generated by the fibers of $p_i$ are exposed. 
\end{proof}

Later in Subsection \ref{ssec_level_cones}, we will provide a very simple description of the cone $\NE(X)$ from the two cones $\NE(S_1)$ and $\NE(S_2)$ using only a basic operation of convex geometry. This will be the dual description to that of the nef cone $\Nef(X)$ as a Minkowski sum.

   \subsection{Classification of the minimal models, after Namikawa}\label{sec:birnotation} Namikawa classifies the marked minimal models of a Schoen threefold $X$ in \cite[Section 1]{Na91}; see especially \cite[Propositions 1.1 and 1.2]{Na91}. 
   
   In this section, we simply recall the classification due to Namikawa with two very minor adjustments. First, Namikawa works under the assumption that the singular fibers of $\phi_1$ and $\phi_2$ are irreducible nodal curves. We want to relax this assumption to our Assumption (ii) in Construction \ref{setting_Schoen_threefold} above. There is nothing to do, as Namikawa's proofs happen to still apply verbatim: we just point out where Assumption (ii) is used in Namikawa's proof.
Second, we want to rephrase Namikawa's classification in slightly combinatorial terms. Informally speaking, Namikawa's classification allows to naturally attach a Young diagram and two collections of $(-1)$-curves on the surfaces $S_1$ and $S_2$ to each minimal model $Y$ of the Schoen threefold $X$. The main contribution of our paper, as explained in the introduction, is to completely describe the geometry of $Y$, and this combinatorial data (especially the Young diagram) plays a crucial role in our description.

     The following proposition summarizes all we need from Namikawa's work \cite[Section 1]{Na91}. The upshot is that the small $\QQ$-factorial modifications of the Schoen threefold $X$ are precisely the elementary modifications of $X$ along very special sets of disjoint curves.
    
    \begin{proposition}\label{prop-markedMMsample} Let $X$ be a Schoen threefold. 
    \begin{enumerate}
    \item Let $\alpha \colon X\dashrightarrow Y$ be a small $\QQ$-factorial modification and let $\mathfrak{S}$ denote the set of curves contained in the indeterminacy locus of $\alpha$ in $X$.
    Then the following results hold:
    \begin{enumerate}
        \item For any ample divisor $H_Y$ on $Y$, we have
        $$\mathfrak{S} = \left\{ C\subset X\mbox{ reduced irreducible curve}\mid (\alpha^*H_Y)\cdot C < 0 \right\}.$$
        \item There is a unique Young diagram $T$ with $r$ rows and $c$ columns and two unique collections of disjoint $(-1)$-curves $(\ell_i)_{1\le i\le r}$ on $S_1$ and $(m_j)_{1\le j\le c}$ on $S_2$ such that 
    $$\mathfrak{S} = \{\ell_i\times_{\PP^1} m_j\mid (i,j)\in T\},$$
    where $(i,j)$ denotes the box on the $i$-th row and $j$-th column of the $r\times c$ rectangle spanned by $T$.
        \item The map $\alpha$ is isomorphic to the elementary modification of $X$ along the curves in $\mathfrak{S}$.
\end{enumerate}
    \item Conversely, consider a Young diagram $T$ with $r$ rows and $c$ columns and two collections of disjoint $(-1)$-curves $(\ell_i)_{1\le i\le r}$ on $S_1$ and $(m_j)_{1\le j\le c}$ on $S_2$. Then the elementary modification of $X$ along the disjoint curves of the form $\ell_i\ptimes m_j$ for $(i,j)\in T$ is projective.
    \end{enumerate}
	\end{proposition}

For the definition and description of an \emph{elementary modification}, we refer to Example \ref{ex_elementary modification} above. We recall that a \emph{small $\QQ$-factorial modification} is a birational map that is an isomorphism in codimension $1$ between two normal $\QQ$-factorial projective varieties.

\begin{proof}
    First, note that the proofs of \cite[Propositions 1.1, 1.2]{Na91} work verbatim in our slightly generalized setting (see Construction \ref{setting_Schoen_threefold}), since the surfaces $S_i$ still contain no $(-2)$-curves. We will use these results in our proof.
    
Let us now prove (1) and (2) by induction. At the $n$-th step, our induction hypothesis will be that (1) holds for every small $\QQ$-factorial modification of $X$ with $|\mathfrak{S}|\le n$ and that (2) holds for any Young diagram $T$ with $|T|\le n$ and any two collections of disjoint $(-1)$-curves $(\ell_i)_{1\le i\le r}$ on $S_1$ and $(m_j)_{1\le j\le c}$ on $S_2$.

For $n=0$, the hypothesis clearly holds. 

We now prove the induction step. Fix $n\ge 0$. We start by proving Part (2) for $n+1$: let $T$ be a Young diagram with $|T|= n+1$ and consider two collections of disjoint $(-1)$-curves on $S_1$ and $S_2$. Let $r_c$ denotes the number of rows of maximal length $c$ in $T$ and note that removing the cell $(r_c,c)$ from $T$ gives rise to a Young diagram $T'$ with $|T'| = n$. By the induction hypothesis, the elementary transformation of the set of curves
$$\{\ell_i\ptimes m_j\mid (i,j)\in T'\}$$
is projective. We denote it by $\alpha'\colon X\dashrightarrow Y'$. By \cite[Proposition 1.1 B)]{Na91}, there is a big and movable Cartier divisor $M$ on $X$ such that
$$\{\ell_i\ptimes m_j\mid (i,j)\in T\} = \{C\subset X\mbox{ integral curve}\mid C\cdot M < 0\}.$$
Note that the curve $\ell_{r_c}\ptimes m_c$ is disjoint from the indeterminacy locus of $\alpha$. Its image $\alpha(\ell_{r_c}\ptimes m_c)$ is the only curve in $Y'$ that has negative intersection with $\alpha_*M$. If we prove that the flop of this curve exists (as a projective variety), then we are done. By \cite[Definition 6.10, Theorem 6.14]{KM98}, it is enough to show that there is an extremal contraction of $Y'$ that only contracts the curve $\alpha(\ell_{r_c}\ptimes m_c)$. But adding a suitable multiple of an ample divisor on $Y'$ to $\alpha_*M$, we get a nef and big $\QQ$-divisor $M'$ on $Y'$ that only has zero intersection with the curve $\alpha(\ell_{r_c}\ptimes m_c)$. A sufficient multiple of $M'$ is semiample and defines the extremal contraction we wished for.

 Next we prove Part (1) for $n+1$. Let $\alpha\colon X\dashrightarrow Y$ be a small $\QQ$-factorial modification with exactly $n+1$ integral curves in its indeterminacy locus. Let $\mathfrak{S}$ denote that set of curves. Let $H_Y$ be an ample divisor on $Y$. Since a sufficient multiple of $\alpha^*H_Y$ is a big and movable Cartier divisor on $X$, by \cite[Proposition 1.1 A)]{Na91}, there is a Young diagram $T$ with $r$ rows and $c$ columns and two collections of disjoint $(-1)$-curves $(\ell_i)_{1\le i\le r}$ on $S_1$ and $(m_j)_{1\le j\le c}$ on $S_2$ such that
\begin{equation}\label{eq_helpful}
\left\{ C\subset X\mbox{ integral curve}\mid (\alpha^*H_Y)\cdot C < 0 \right\} = \{\ell_i\ptimes m_j\mid (i,j)\in T\}.
\end{equation}
By Part (2) for $n+1$, the elementary modification of the set of disjoint curves 
$$\{\ell_i\ptimes m_j\mid (i,j)\in T\}$$
is projective. Let us denote it by $\beta\colon X\dashrightarrow Z$. The indeterminacy locus of $\beta$ is the union of the curves $\ell_i\ptimes m_j$ for $(i,j)\in T$; see Example \ref{ex_elementary modification}. Hence, to prove (1), it suffices to check that $\alpha$ and $\beta$ are the same up to isomorphism on the target variety ($Y\simeq Z$). 

It suffices to show that the big divisor $\beta_*(\alpha^*H_Y)$ is nef on $Z$: indeed, the composition $\alpha\circ \beta^{-1}\colon Z\to Y$ is then a birational morphism by \cite[Lemma 4.3]{GLSW24} (see also \cite[Lemma 1.5]{Ka97}, \cite[Lemma 1.7]{HK00}, \cite[Lemma 6]{CL13}) and remains a small $\QQ$-factorial modification, hence it is an isomorphism. 
For every curve $C^+\subset Z$ in the indeterminacy locus of $\beta$, by Example \ref{ex_elementary modification} and the equality \eqref{eq_helpful} we have
$$\beta_*(\alpha^*H_Y) \cdot C^+ = - \alpha^*H_Y\cdot C > 0,$$
as wished.
Now let $C^+\subset Z$ be a curve not contained in the indeterminacy locus of $\beta^{-1}$ and denote by $C$ its strict transform in $X$. The fact that $\beta_*\alpha^*H_Y\cdot C^+ \ge 0$ is proven as \cite[Proposition 1.2]{Na91}.
\end{proof}

The following corollary is proven by Namikawa in \cite[Section 2, pp. 160-161]{Na91}. 
    
 \begin{corollary}\label{cor-uniqueYoung} Let $Y$ be a minimal model of a Schoen threefold $X$. Let $\alpha$ and $\alpha'\colon X\dashrightarrow Y$ be two small $\QQ$-factorial modifications, with associated Young diagrams $T$ and $T'$ respectively by Proposition \ref{prop-markedMMsample} (1b). Then $T=T'$.
 \end{corollary}

\begin{proof}
    This result is essentially due to Namikawa. Let us just note that his proof of the equality of the Young diagrams still holds in our slightly more general setting (see Construction \ref{setting_Schoen_threefold}). The key is to avoid using \cite[Proposition 2.2]{Na91}, whose proof indeed requires the two rational elliptic surfaces to be general. 
    
    We first note that the proof of \cite[Proposition 2.1]{Na91} still holds verbatim in our setting, as well as the discussion \cite[p. 160, from ``We are now in a position...'' to ``Then $\sigma$ must send each curve in $T_1$ to a curve in $T_2$.'']{Na91}. These results show that there exists $\sigma\in\Aut(X)$ that send the set of curves
    $\mathfrak{S} = \{\ell_i\ptimes m_j\mid (i,j)\in T\}$ to the set of curves
    $\mathfrak{S}' = \{\ell'_i\ptimes m'_j\mid (i,j)\in T'\}$.

    Now, by Assumption (i) in Construction \ref{setting_Schoen_threefold}, the two surfaces $S_1$ and $S_2$ are not isomorphic, so the proof of \cite[Corollary 2.3]{Na91} still works verbatim until the last sentence, showing that, for every $(-1)$-curve $\ell$ in $S_1$, there is a $(-1)$-curve $\ell^+$ in $S_1$ such that
    $$\sigma(\ell\ptimes S_2)=\ell^+\ptimes S_1,$$
    and similarly for $(-1)$-curves in $S_2$. For $1\le i\le r$, denote by $c_i$ and $c'_i$ the respective lengths of the $i$-th rows of $T$ and $T'$.

    Fix $i$ and note that the surface $\ell_i\ptimes S_2$ contains exactly $c_i$ curves of the set $\mathfrak{S}$. Hence, its image by $\sigma$ also contains exactly $c_i$ curves of the set $\mathfrak{S}'$. We denote this image by $\ell_i^+\ptimes S_2$. This means that $\ell_i^+ = \ell'_{f(i)}$ for some $1\le f(i)\le r'$ with $c'_{f(i)} = c_i$. Since $\sigma$ is an automorphism, $f$ induces a bijection $\{1,\ldots, r\}\to\{1,\ldots,r'\},$ so $r=r'$. Moreover, $f$ only permutes indices of rows of $T$ and $T'$ that have the same length. So $f$ identifies the two Young diagrams $T$ and $T'$, as wished. 
\end{proof}
 
     As a consequence, to every minimal model of a Schoen threefold, one naturally associates a unique Young diagram $T$, independently of the choice of a marking. Another notable consequence of this corollary is Namikawa's explicit count of the isomorphism classes of minimal models of a \textit{general} Schoen threefold: There are over $5 \times 10^{19}$ of them \cite{Na91}.

\section{The fibrations of a minimal model}

In this section, we classify the fibrations of a non-trivial minimal model $Y$ of a Schoen threefold. We also highlight the role of two \textit{distinguished fibrations} of $Y$ to smooth del Pezzo surfaces. Throughout this section, we work with the following setting and notation.

\begin{setting}\label{setting_collection} 
Let $X$ be a Schoen threefold. Let $\alpha: X \dashrightarrow Y$ be a small $\QQ$-factorial modification of $X$ that is not an isomorphism. Following Proposition \ref{prop-markedMMsample}, we attach to $\alpha$ the following data:
\begin{itemize}
    \item the Young diagram $T$ with $r$ rows and $c$ columns;
    \item the two collections of disjoint $(-1)$-curves $(\ell_u)_{1\le u\le r}$ on $S_1$ and  $(m_v)_{1\le v\le c}$ on $S_2$.
\end{itemize}
Recall that $T$ depends on the minimal model $Y$, but is independent of the choice of the marking $\alpha$ by Corollary \ref{cor-uniqueYoung}.
We denote by $r_v$ and $c_u$ the lengths of the
$v$-th column and $u$-th row of $T$, respectively.

Recall that $\alpha \colon X \dashrightarrow Y$ is the elementary modification of $Y$ along all of the curves 
$\ell_u \times_{\PP^1} m_v\mbox{ with }(u, v) \in T$; see also Example \ref{ex_elementary modification}.
For each $(u, v) \in T$, this lets us introduce $C_{uv}$ the curve on $Y$ corresponding to $\ell_u \times_{\PP^1} m_v$. The curves $(C_{uv})_{(u,v)\in T}$ are still disjoint smooth rational curves of type
$(-1, -1)$, and the elementary modification of $Y$ along them is the map $\alpha^{-1} \colon Y \dashrightarrow X$.   
\end{setting}

\subsection{The two distinguished fibrations}\label{ssec_distinguished_fibration}

We start by constructing two natural fibrations of the minimal model $Y$. Since they play an important role in the rest of the paper, we call them the \textit{distinguished fibrations} of $Y$.

Let $p\colon W\to X$ denote the blow-up of the set of disjoint curves 
$$\ell_u\ptimes m_v\mbox{ for }(u,v)\in T$$
in $X$. By Proposition \ref{prop-markedMMsample},  it resolves the map $\alpha$ and yields the following commutative diagram:
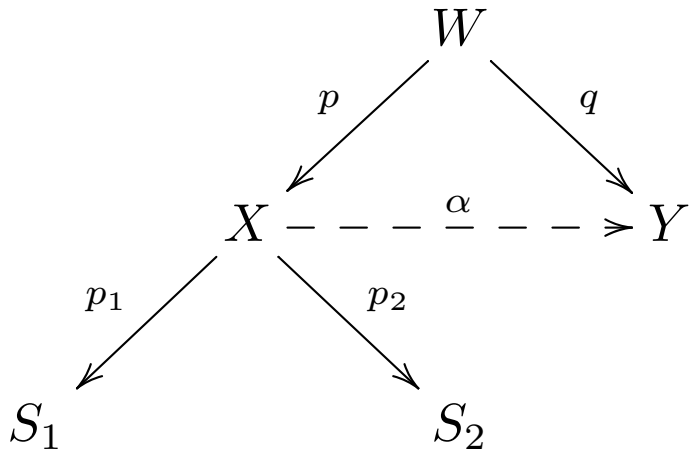
\begin{center}  
	\begin{minipage}{0.9\textwidth}
	\xymatrix{ &&W \ar[dl]_{p} \ar[dr]^{q} & \\
    &X\ar[dl]_{p_1}\ar[dr]^{p_2} \ar@{-->}[rr]^{\alpha} & & Y\\
	S_1 & & S_2 & }
	\end{minipage}
\end{center}
with $\mathrm{Exc}(p)=\mathrm{Exc}(q)$. We let $\varepsilon_1:S_1\to \Sigma_1$ and $\varepsilon_2:S_2\to \Sigma_2$
denote the blow-downs of the curves $\ell_1, \dots, \ell_r$ and $m_1, \dots, m_c$, respectively. The surfaces $\Sigma_1$ and $\Sigma_2$ are smooth del Pezzo surfaces of degree $r$ and $c$ respectively. 

Take $i=1,2$. By the rigidity lemma (\cite[Lemma 1.15]{Deb01}), since the morphism $\varepsilon_i \circ p_i \circ p\colon W\to \Sigma_i$ contracts the exceptional locus $\mathrm{Exc}(q)$ to a finite set of points, it msut factor through $q$. This yields a genus one fibration 
$\pi_i \colon Y\to \Sigma_i$ of the minimal model $Y$ to the del Pezzo surface $\Sigma_i$. It sits in the following commutative diagram.

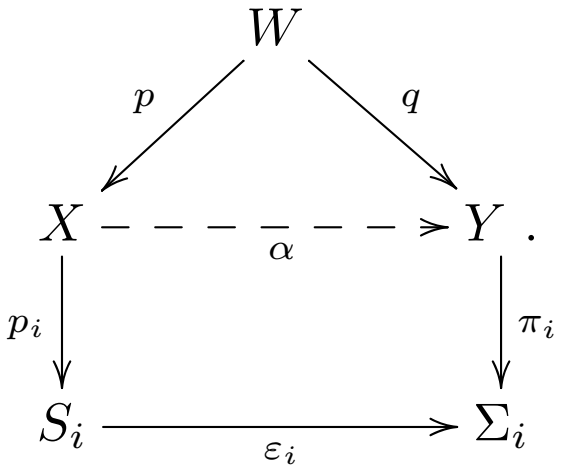
\begin{equation}\label{eq_distinguished_fibration} \xymatrix{ 
& W \ar[dl]_{p} \ar[dr]^{q} \\ 
X \ar[d]_{p_i} \ar@{-->}[rr]_{\alpha} & & Y \ar[d]^{\pi_i} \ . \\
S_i \ar[rr]_{\varepsilon_i} & & \Sigma_i } 
\end{equation}

We refer to $\pi_1,\pi_2$ as the two \emph{distinguished fibrations} of $Y$.

\subsection{Controlling other fibrations} Next, we want to describe all fibrations of $Y$. Since every fibration of $Y$ corresponds to a semiample non-big Cartier divisor class, we will in fact describe the set of nef non-big $\RR$-divisor classes on $Y$, that is $\Nef(Y)\cap\partial\Eff(X)$. Our main result is essentially a consequence of Proposition \ref{prop_movnonbig} for the Schoen threefold $X$.

\begin{proposition}\label{prop_nef_nonbig_minimal_model} Consider a minimal model $Y$ of a Schoen threefold $X$ as in Setting \ref{setting_collection}. Denote by $\pi_i\colon Y\to\Sigma_i$, with $i=1,2$, its two distinguished fibrations. The intersection $\Nef(Y)\cap\partial\,\Eff(Y)$ is equal to the following set:
\begin{align*}
\pi_1^{\ast}\Nef(\Sigma_1) \cup \pi_2^{\ast}\Nef(\Sigma_2)\cup \left\{\pi_1^*D_1 + \pi_2^*D_2\mid D_i\in\Nef(\Sigma_i), \, {D_i}^2=0\right\}.
\end{align*}
\end{proposition}

\begin{proof} We first claim that:
\begin{equation}\label{eq_nef_nonbig_schoen}
\begin{aligned}
   \alpha^*\left( \Nef(Y)\cap\partial\,\Eff(Y)\right) = \Nef(X)\cap\partial\,\Eff(X)\cap \ker a
\end{aligned} 
\end{equation}
where $a\colon N^1(Y)_{\RR}\to \RR^{\# T}$ is the linear map whose coordinates are given by the intersection forms
$a_{(u,v)}\colon D\mapsto D\cdot (\ell_u\ptimes m_v)$ for each $(u,v)\in T$.

The reverse inclusion follows immediately from Lemma \ref{lem_intersection_elementary_modification} (2). We prove the direct inclusion. By Proposition \ref{prop_movnonbig}, we have
\begin{equation*}
\alpha^{\ast}\left(\Nef(Y)\cap\partial\,\Eff(Y)\right) \subset \Mov(X)\cap\partial\,\Eff(X) = \Nef(X)\cap\partial\,\Eff(X). 
\end{equation*}
Now let $D$ be a nef divisor on $X$ such that $\alpha^*D$ is also nef on $Y$. By Lemma \ref{lem_intersection_elementary_modification} (1), we obtain that $D \cdot C = 0$ for any curve $C$ in the indeterminacy locus of $\alpha$, that is for $C=\ell_u\ptimes m_v$ for any $(u,v)\in T$. This proves our claim.

Now we use Proposition \ref{prop_movnonbig} to describe the right hand side of Identity \eqref{eq_nef_nonbig_schoen}. It indeed shows that $\Nef(X)\cap\partial\,\Eff(X)$ equals:
\begin{equation}\label{eq_nef_nonbig_schoen2}
    p_1^{\ast}\Nef(S_1) \cup p_2^{\ast}\Nef(S_2) 
\cup \left\{p_1^*\overline{D}_1+p_2^*\overline{D}_2\mid \overline{D}_i\in\Nef(S_i), \,{\overline{D}_i}^2=0\right\}.
\end{equation}

We are left to compute the intersection of that set with $\ker a$.

First, take classes $\overline{D}_i \in \Nef(S_i)$ for $i=1,2$ such that $\overline{D} = p_1^{\ast}\overline{D}_1 + p_2^{\ast}\overline{D}_2$
belongs to the kernel of $a$. By the projection formula, we get
$\overline{D}_1 \cdot \ell_u + \overline{D}_2 \cdot m_v = 0$ for any $(u,v)\in T$. The nefness of both divisor classes implies that
$\overline{D}_1 \cdot \ell_u = 0$ for all $1\leq u \leq r$ and $\overline{D}_2 \cdot m_v = 0$ for all $1\leq v \leq c$.  
By construction of the blow-down maps $\varepsilon_i\colon S_i\to \Sigma_i$, we get that $\overline{D}_i = \varepsilon_i^{\ast} D_i$ for some class $D_i \in \Nef(\Sigma_i)$. Of course, we have
$$\alpha^*(\pi_1^*D_1+\pi_2^*D_2) = p_1^*\overline{D}_1+p_2^*\overline{D}_2.$$
If $\overline{D}_i = 0$, then of course $D_i = 0$. If ${\overline{D}_i}^2 = 0$, then ${D_i}^2 = 0$.
This shows that the intersection of the set in \eqref{eq_nef_nonbig_schoen2} with $\ker a$ is contained in the set
\begin{equation*}
\alpha^*\pi_1^{\ast}\Nef(\Sigma_1) \cup \alpha^*\pi_2^{\ast}\Nef(\Sigma_2)\cup \left\{\alpha^*(\pi_1^*D_1 + \pi_2^*D_2)\mid D_i\in\Nef(\Sigma_i), \, {D_i}^2=0\right\}.
\end{equation*}
The reverse inclusion follows elementarily from a similar argument. This concludes this proof.
\end{proof}

This rudimentary analysis of the fibrations of $Y$ is more than enough to describe the Mori cone of $Y$. In fact, we will show in in Section \ref{ssec_small} that $Y$, unlike the Schoen threefold, admits no primitive fibration. The reason is that every fibration of $Y$ factors through a small contraction of $Y$.

\subsection{Rational sections of the distinguished fibrations} We next study the rational sections of the two distinguished fibrations $\pi_i\colon Y\to\Sigma_i$. First recall the following definition. 

\begin{definition}\label{def_rational_section} Let $f: W \to B$ be a fibration between normal projective varieties. A (\emph{normal}) \emph{rational section} of $f$ is a (normal) closed subvariety $S \subset W$ such that $f|_S: S \to B$ is a birational morphism. 
\end{definition}

\begin{remark} The above definition is essentially the same as the usual one, that is, a rational map $\gamma: B \dashrightarrow W$ such that $f\circ \gamma = \id_B$. Indeed, the image of $B$ under $\gamma$ gives a rational section in the sense of Definition \ref{def_rational_section}. Conversely, just notice the inverse map $B \dashrightarrow S \subset W$ of $f|_S$. 
\end{remark}

As before, the rational sections of $\pi_i$ relate to those of $p_i\colon X\to S_i$, which we describe now.

\begin{lemma}\label{lem_rational_section_schoen} Let $X$ be a Schoen threefold as in Setting \ref{setting_Schoen_threefold}. For $i=1,2$ let $p_i \colon X \to S_i$ be the natural fibrations. Every rational section of $p_1$ $($respectively $p_2$$)$ is of the form $S_1\times_{\PP^1} m$ for some $(-1)$-curve $m$ in $S_2$ $($respectively $\ell\times_{\PP^1} S_2$ for a $(-1)$-curve $\ell$ in $S_1$$)$.
\end{lemma}

\begin{proof}This is essentially proven in \cite[Proof of Corollary 2.3]{Na91}.
Let $\Lambda$ be a rational section of $p_1$. Take a $(-1)$-curve $m_0$ in $S_2$. Then $S_1\times_{\PP^1} m_0$ is clearly a section of $p_1$. Since $p_1$ is an elliptic fibration, the fiberwise translation that generically sends $S_1\times_{\PP^1} m_0$ to $\Lambda$ defines a unique birational automorphism $\tau$ on $X$ (\cite[Lemma 6.2]{To08}). From \cite[Proposition 2.1]{Na91}, we get that $\tau\in \Aut(X)$, and conclude that $\Lambda \simeq S_1$.

By Corollary \ref{cor_extremal_ray_cone_schoen}, the prime divisor $S_1\times_{\PP^1} m_0$ generates an extremal ray of $\Eff(X)$, and so does its image by any (pseudo)automorphism, such as $\Lambda$. By Proposition \ref{prop_decomposition_cones}, $\Lambda$ is a pullback of a $(-1)$-curve on $S_1$ or $S_2$. But since $\Lambda\simeq S_1$ is not isomorphic to $S_2$ by Assumption (i) in Construction \ref{setting_Schoen_threefold}, we get $\Lambda = S_1\ptimes m$ for some $(-1)$-curve $m\subset S_2$.
\end{proof}

We summarize some properties about rational sections of the two distinguished fibrations on $Y$ as follows. We start with a basic remark.

\begin{remark}\label{rem-ratsections}
Let $\alpha\colon X\dashrightarrow Y$ be a minimal model of a Schoen threefold as in Setting \ref{setting_collection} and let $\pi_i \colon Y \to \Sigma_i$ be its two distinguished fibrations constructed in Section \ref{ssec_distinguished_fibration}. For $i=1,2$, every rational section of $\pi_i$ is of the form $\alpha_*(\Lambda)$ for $\Lambda$ a section of the natural fibration $p_i$ on $X$. 

By Lemma \ref{lem_rational_section_schoen}, this means that the sections of $p_1$ are the $\alpha_*(S_1\ptimes m)$ with $m\subset S_2$ ranging among the $(-1)$-curves. The similar result holds for $\pi_2$ by symmetry.
\end{remark}

\begin{proposition}\label{prop-ratsections}
    Let $\alpha\colon X\dashrightarrow Y$ be a minimal model of a Schoen threefold as in Setting \ref{setting_collection} and let $\pi_i \colon Y \to \Sigma_i$ be its two distinguished fibrations constructed in Section \ref{ssec_distinguished_fibration}. Recall that $T$ denotes the Young diagram associated to $Y$ and $r_v$ and $c_u$ are respectively the length of the $v$-th column and $u$-th row of $T$.
  
Let $\Lambda \colonec \alpha_*(S_1\times_{\PP^1} m)$ be a normal rational section of $\pi_1$. 
    
    \begin{enumerate}
    \item If $m$ is not one of the curves $m_1, \dots, m_c$, then the morphism $p_1\circ \alpha^{-1}$ restricts to a birational morphism $\alpha_*(S_1\times_{\PP^1} m) \to S_1$. 

    \item The surface $\alpha_*(S_1\times_{\PP^1} m)$ has big anti-canonical divisor if and only if $m = m_v$ for some $v$, and in this case, it is a del Pezzo surface isomorphic to the blow-down of $S_1$ along the curves $\ell_1, \dots, \ell_{r_v}$.
    \end{enumerate}

    The similar result holds for $\pi_2$  by symmetry.
\end{proposition}

\begin{proof}
(1) Since $m$ is not one of the curves $m_v \, (1\leq v \leq c)$, the surface $S_1\times_{\PP^1} m$ intersects the indeterminacy locus of $\alpha$ at (at most) finitely many points. Since by assumption $\Lambda$ is normal, by Zariski's main theorem (\cite[Theorem V.5.2]{HarBook}), the restriction $(p_1\circ \alpha^{-1})|_{\Lambda}\colon \Lambda \dashrightarrow S_1$ is a birational morphism. 

(2) Assume first that $m$ is not one of the curves $m_v$. Denote by $\varphi$ the birational morphism $(p_1\circ \alpha^{-1})|_{\Lambda}\colon \Lambda \to S_1$. 
Note that $E \colonec K_\Lambda - \varphi^*K_{S_1}$ is effective, because $S_1$ is smooth. Recall that $S_1$ is a rational elliptic surface, so $\kappa(-K_{S_1}) = 1$. Thus, we have 
$$\kappa(-K_\Lambda) \leq \kappa(-K_\Lambda + E) = \kappa(-\varphi^*K_{S_1}) = \kappa(-K_{S_1}) = 1,$$ 
and hence $-K_\Lambda$ is not big.

Now assume that $m = m_v$ for some $1\leq v \leq c$. Note that the surface $S_1\times_{\PP^1} m_v \subset X$ only intersects the indeterminacy locus of $\alpha$ at points of the curves of the form $\ell_u\times_{\PP^1} m_v$ with $(u,v)\in T$. In fact, the surface $S_1\times_{\PP^1} m_v$ contains these curves. So the restriction
$\alpha|_{S_1}\colon S_1\to \Lambda$
is isomorphic to the blow-down of $S_1$ along all curves of the form $\ell_u \subset S_1$ with $(u,v)\in T$, that is $1\le u\le r_v$. Since these are disjoint $(-1)$-curves, the rational section $\Lambda$ is a smooth del Pezzo surface.
\end{proof}

\begin{definition}\label{def_designated_rational_section} The rational sections 
$$\Sigma_1^{v}\colonec \alpha_*(S_1\times_{\PP^1} m_v), \quad 1 \leq v \leq c$$
are called the \emph{designated rational sections} of $\pi_1\colon Y \to \Sigma_1$, and the 
rational sections 
$$\Sigma_2^{u}\colonec \alpha_*(\ell_u\times_{\PP^1} S_2), \quad 1 \leq u \leq r$$
are called the \emph{designated rational sections} of $\pi_2\colon Y \to \Sigma_2$. 
\end{definition}

We summarize some basic facts on designated rational sections. Recall that the degree of a del Pezzo surface $S$ refers to the number $(K_S)^2\in\{1,\ldots, 9\}$ and that $\rho(S) + (K_S)^2 = 10$ holds.

\begin{corollary}\label{cor_designated_rational_sections}
The surfaces $\Sigma_1^{v}$ and $\Sigma_2^{u}$ are smooth del Pezzo surfaces of degree $r_v$ and $c_u$ respectively.
    In particular, the Picard ranks satisfy 
    $$ \rho(\Sigma_1^{1}) \leq \cdots \leq \rho(\Sigma_1^{c}) \quad \text{and} \quad \rho(\Sigma_2^{1}) \leq \cdots \leq \rho(\Sigma_2^{r}).$$
  
\end{corollary}

\begin{proof} By Proposition \ref{prop-ratsections}, $\Sigma_1^{v}$ is isomorphic to the blow-down of $S_1$ along all curves of the form $\ell_u \subset S_1$ with $(u, v) \in T$. Since $(K_{S_1})^2 = 0$, the degree of $\Sigma_1^{v}$ equals the number of curves that were blown down, that is the length $r_v$ of the $v$-th column of the Young diagram $T$. By our definition, a Young diagram is given by left-justified rows of non-increasing length. Hence $r_v \geq r_{v'}$ whenever $1\leq v \leq v' \leq c$. Now other claims can be proven similarly or follow easily. 
\end{proof}

The distinguished fibrations and their designated rational sections provide a particularly nice basis of the N\'eron--Severi space of our minimal model.

\begin{lemma}\label{lem_n1dec}
Let $Y$ be a minimal model of a Schoen threefold as in Setting \ref{setting_collection}, let $\pi_i \colon Y \to \Sigma_i$ be its two distinguished fibrations and let $\Sigma_1^1,\ldots,\Sigma_1^c$ and $\Sigma_2^1,\ldots,\Sigma_2^r$ be their respective designated rational sections.
Then, there is an exact sequence of $\RR$-vector spaces
\begin{equation}\label{eq-ses-n1model}
 0\to 
\RR\overset{a}{\to} N^1(\Sigma_1)_{\RR}\oplus \RR^r \oplus N^1(\Sigma_2)_{\RR}\oplus \RR^c
\overset{b}{\to}
N^1(Y)_{\RR}
\to 0,   
\end{equation}
where $a$ and $b$ are defined as follows. Denoting by $(e_u)_{1\le u\le r}$ and $(f_v)_{1\le v\le c}$ the canonical bases on $\RR^r$ and $\RR^c$ respectively, we define
\[b = (\pi_1^*, b_2, \pi_2^*, b_1),\]
where $b_1$ and $b_2$ are defined on the basis vectors by
$b_2\colon e_u\mapsto [\Sigma_2^u]$ and $b_1\colon f_v\mapsto [\Sigma_1^v]$ for every $u$ and $v$ respectively.
We define
\[a(1) = K_{\Sigma_1} + \sum_{u=1}^r e_u - K_{\Sigma_2} - \sum_{v=1}^c f_v.\] 
\end{lemma}

\begin{proof}
    In \cite[Proof of Proposition 1.1 (A), 1st paragraph]{Na91}, the following exact sequence is produced
\[
0\to 
\RR\overset{\iota}{\to} N^1(S_1)_{\RR}\oplus N^1(S_2)_{\RR}
\overset{(p_1^*,p_2^*)}{\longrightarrow}
N^1(X)_{\RR}
\to 0,
\]
where $\iota$ is given by $\iota(1)= K_{S_1} - K_{S_2}$. To conclude, it suffices to connect the two exact sequences by vertical linear isomorphisms that make the diagram commute. We recall that $\varepsilon_1\colon S_1\to \Sigma_1$ is the blow-down of the curves $\ell_1,\ldots,\ell_u$. We now take
\begin{itemize}
    \item $(\alpha^{-1})^{\ast}\colon N^1(X)_{\RR} \overset{\sim}{\to} N^1(Y)_{\RR}$,
    \item
    $N^1(S_1)_{\RR} \simeq \varepsilon_1^*N^1(\Sigma_1)_{\RR} \oplus \RR^u$, 
    \item  $N^1(S_2)_{\RR} \simeq \varepsilon_2^*N^1(\Sigma_2)_{\RR} \oplus \RR^c$,
    \item and last, $K_{S_1} - K_{S_2} = \varepsilon_1^*K_{\Sigma_1} + \sum\limits_{u=1}^r e_u -\varepsilon_2^*K_{\Sigma_2} - \sum\limits_{v=1}^c f_v.$
\end{itemize}
The fact that the diagram commutes follows from the following identities
\begin{itemize}
    \item $(\alpha^{-1})^{\ast}p_1^*(\ell_u)=\Sigma_2^u$, 
    \item $(\alpha^{-1})^{\ast}p_2^*(m_v)=\Sigma_1^v$, \item  for $i=1,2$, we have $\pi_i^{\ast} = (\alpha^{-1})^{\ast} p_i^{\ast} \varepsilon_i^{\ast}$ (see Diagram \eqref{eq_distinguished_fibration}). \qedhere
\end{itemize}
\end{proof}

To conclude this subsection, we study the pushforward map between the spaces of curve classes on a rational section of a distinguished fibration of $Y$ and on $Y$ itself. This will be used in our study of primitive divisorial contractions on $Y$ in Section \ref{ssec_divisorial}.

\begin{lemma}\label{lem_inclratsec}
Let $\pi\colon Y\to \Sigma$ be one of the distinguished fibrations. 
Let $\iota\colon Q\hookrightarrow Y$ be a normal rational section of $\pi$, and $\iota_*\colon N_1(Q)_{\RR}\to N_1(Y)_{\RR}$ the pushforward map. 

\begin{enumerate}
    \item If $Q$ is not a designated rational section, then $\dim \iota_{\ast} N_1(Q)_{\RR} \geq 10$. 

    \item If $Q$ is a designated rational section, then $\iota_*$ is injective. 
\end{enumerate}
\end{lemma}

\begin{proof} By symmetry, we may assume $\pi=\pi_1$ and $\Sigma = \Sigma_1$. By Remark \ref{rem-ratsections}, we write $\beta_*(Q) = S_1 \ptimes m$ for some $(-1)$-curve $m$ in $S_2$, and for $\beta\colon Y\dashrightarrow X$ the inverse of the elementary modification from $X$ to $Y$ defined in Construction \ref{setting_collection}. Note that $Q$ is a designated rational section if and only if $m = m_v$ for some $1\leq v \leq c$.

We prove (1). Assume that $m$ is not one of the $m_v$. By Proposition \ref{prop-ratsections}, the morphism $p_1\circ \beta$ restricts to a birational morphism $Q \to S_1$. We denote by $\eta \colon S_1 \hookrightarrow X$ the section of $p_1\colon X\to S_1$ induced by the fact that $m$ is a section of $S_1\to\PP^1$. Since $(p_1)_{\ast} \eta_{\ast}= (p_1 \circ \eta)_{\ast} = \id$ on $N_1(S_1)_{\RR}$, the pushforward $\eta_{\ast} \colon N_1(S_1)_{\RR} \to N_1(X)_{\RR}$ is injective. The image of $\eta$ is $S_1\ptimes m$. It also coincides with the image $\beta(Q)$. Hence, the restriction $\beta|_Q\colon Q\to S_1\ptimes m \overset{\sim}{\to} S_1$ is again a birational morphism.

Consider the commutative diagram: 
\[ \xymatrix{ 
Q \ar@{^{(}->}[d]_{\iota} \ar[r]^{\beta|_Q} & S_1 \ar@{^{(}->}[d]^{\eta} \\
Y \ar@{-->}[r]_{\beta} & X \ .} \]

Let $V \subset N_1(Q)_{\RR}$ be the subspace generated by the classes of irreducible curves disjoint from $\Exc(\beta|_Q)$. Then $(\beta|_Q)_{\ast}V = N_1(S_1)_{\RR}$. Indeed, the set of classes of the form $(\beta|_Q)^*H$ with $H$ very ample on $S_1$ spans the linear space $N_1(S_1)_{\RR}$. For such class, a general member $C\in |H|$ avoids the image of the exceptional locus of $\beta_Q$, thus $(\beta|_Q)^*H \equiv (\beta|_Q)^{-1}(C)$ is in $V$.

Now we claim that $(\beta^{\ast})^{\vee}\iota_{\ast} = \eta_{\ast}(\beta|_Q)_{\ast}$ on $V$, where $(\beta^{\ast})^{\vee}\colon N_1(Y)_{\RR} \to N_1(X)_{\RR}$ is the dual isomorphism to $\beta^{\ast} \colon N^1(X)_{\RR} \to N^1(Y)_{\RR}$. Let $B$ be an irreducible curve in $Q$ disjoint from $\Exc(\beta|_Q)$. Note that $\iota(B) \cap \Ind(\beta) = \varnothing$ in $Y$. For any divisor class $D \in N^1(X)_{\RR}$, we have
\begin{equation*}
(\beta^{\ast})^{\vee}\iota_{\ast}B \cdot D = \iota(B) \cdot \beta^{\ast} D = \beta(\iota(B)) \cdot \beta_*\beta^*D = (\beta|_Q)_*\eta_* B \cdot D.
\end{equation*}
So $(\beta^{\ast})^{\vee}\iota_{\ast}B = (\beta|_Q)_*\eta_* B$ for any $B\in V$, as wished.

This shows that $(\beta^{\ast})^{\vee}\iota_{\ast}V = \eta_{\ast}(\beta|_Q)_{\ast}V \cong N_1(S_1)_{\RR}$. Since $(\beta^{\ast})^{\vee}$ is an isomorphism, we have $\dim \iota_{\ast}V = \dim N_1(S_1)_{\RR} = 10$. This proves (1).

We now prove (2). Assume that $m = m_v$ for some $1\leq v \leq c$.  Let $r_v$ denote the length of the $v$-th column of $T$. 
By Proposition \ref{prop-ratsections}, the rational section $Q = \Sigma_1^{v} = \alpha_{\ast}(S_1 \ptimes m_v)$ is isomorphic to the blow-down of $S_1$ along all the curves $\ell_1, \dots, \ell_{r_v}$ . So $\pi_1|_{\Sigma_1^{v}} \colon \Sigma_1^{v} \to \Sigma_1$ is the blow-down of $\Sigma_1^{v}$ along all the curves $$\alpha(\ell_{r_v + 1} \times_{\PP^1} m_v), \dots, \alpha(\ell_{r_T} \times_{\PP^1} m_v),$$ where we note that $\ell_{r_v + 1} \times_{\PP^1} m_v, \dots, \ell_{r_T} \times_{\PP^1} m_v$ are disjoint from $\Ind(\alpha)$.

Let $\xi \in N_1(\Sigma_1^{v})_{\RR}$ satisfying $\iota_{\ast}\xi = 0$. We aim to show that $\xi = 0$. Since $$(\pi_1|_{\Sigma_1^{v}})_{\ast}\xi = (\pi_1\circ \iota){_\ast} \xi = {\pi_1}_{\ast}(\iota_{\ast}\xi) = 0,$$
we can write
$$\xi = \sum_{u=r_v + 1}^{r} \lambda_u \,  \alpha(\ell_u\times_{\PP^1} m_v)\;\in N_1(\Sigma_1^v)_{\RR}$$
with coefficients $\lambda_u\in\RR$.
For each $r_{v} + 1 \leq u, u'\le r$, we compute the following intersection number: 
$$\Sigma_2^u \cdot \alpha(\ell_{u'}\times_{\PP^1} m_v) = (\ell_u \times_{\PP^1} S_2) \cdot (\ell_{u'}\times_{\PP^1} m_v) = -\delta_{u u'}.$$
Here, $\delta$ stands for the Kronecker symbol and for the first equality follows from the fact that $\ell_{u'}\times_{\PP^1} m_v$ is disjoint from $\Ind(\alpha)$ and Lemma \ref{lem_intersection_elementary_modification} (3). Therefore, for any $r_{v} + 1 \leq u \le r$, we have
$$-\lambda_u = \Sigma_2^u\cdot \left(\sum_{u' = r_v + 1}^{r_T} \lambda_{u'}\, \alpha(\ell_{u'}\times_{\PP^1} m_v)\right ) =\Sigma_2^u \cdot \iota_*\xi = 0,$$
where the second equality follows by translating intersection numbers in $Y$ to intersection numbers in $\Sigma_1^v$. Hence $\xi = 0$, as wished. 
\end{proof}

\subsection{The Mori cone of a section}
We start this subsection by a result that may be of independent interest. Concretely, it helps us construct many extremal rays for the Mori cone of a minimal model of a (non-trivial) minimal model of a Schoen threefold.

\begin{proposition}\label{prop_inclsec} 
Let $\pi\colon W\to S$ be a fibration of relative dimension $1$ from a klt Calabi--Yau variety $W$ to a klt Fano variety $S$, with a section $\iota\colon S\hookrightarrow W$. Assume that $\iota(S)$ is a Cartier divisor on $W$. Then the pushforward map $\iota_*\colon N_1(S)_{\RR}\to N_1(W)_{\RR}$ is injective and 
sends every extremal ray of $\NE(S)$ to an extremal ray of $\NE(W)$. 
\end{proposition}

Of course if $W$ is smooth, $\iota(S)$ is automatically a Cartier divisor on $W$. 

\begin{proof} 
Since $\pi\circ \iota = \id_S$, we have $\pi_{\ast} \iota_{\ast} = \id$ on $N_1(S)_{\RR}$, thus $\iota_*$ is injective. Note also the inclusion $\iota_{\ast}\NE(S) \subset \NE(W)$.

Let $C$ be an
integral curve on $S$ spanning an extremal ray of $\NE(S)$. Suppose by contradiction that we can write 
$$\iota_{\ast}[C] \equiv \xi_1 + \cdots + \xi_k,$$ 
where for every $j$, the ray $\RR_{\geq 0} \xi_j$ is extremal in $\NE(W)$ and $\iota_*[C] \notin \RR_{\geq 0} \xi_j$.
Pushing forward by $\pi$, since $C$ spans an extremal ray of $\NE(S)$, we conclude that each $\pi_*\xi_j$ is proportional to $[C]$.

Since $W$ is klt, it is Cohen--Macaulay (by \cite[Theorems 5.10 and 5.22]{KM98}). Since $S$ is Fano and $W$ is Calabi--Yau, the adjunction formula (\cite[Proposition 5.73]{KM98}) together with \cite[Proposition 5.75]{KM98}) yields 
$$0 > K_S\cdot C = \iota(S)\cdot \iota_*[C] = \iota(S)\cdot \xi_1+\cdots +\iota(S)\cdot \xi_k,$$
where we view $\iota(S)$ as a Cartier divisor on $W$.
So there is an index $1\le j\le k$ such that $\iota(S)\cdot \xi_j < 0$. Since $\xi_j$ spans an extremal ray in $\NE(W)$, it can be obtained as a limit of classes $(\lambda_n C_n)_{n\in\NN}$, for $\lambda_n \in \RR_{>0}$ and $C_n$ an integral curve in $W$ (by Lemma \ref{lem_closure_convex_hull}). We still have $\iota(S)\cdot C_n < 0$ for $n$ large enough, i.e., the curves $C_n$ are eventually all contained in the variety $\iota(S)\subset W$. This means that $[C_n]$ belongs to $\iota_*\NE(S)$ for all $n$ large enough, and taking the limit, we obtain that $\xi_j\in \iota_*\NE(S)$. 

Write $\xi_j = \iota_*\xi'_j$ for some $\xi'_j \in \NE(S)$, and then $\xi'_j = \pi_* \iota_{\ast}\xi'_j = \pi_*\xi_j$, which is numerically proportional to $[C]$. Hence $\xi_j$ is numerically proportional to $\iota_*[C]$, a contradiction.   
\end{proof}

Note that Proposition \ref{prop_inclsec} can fail it we replace the section by a rational section, even if the pushforward by inclusion is injective. We will illustrate that in Example \ref{ex_non-extremal_mori_cone_rational_section} below. Prior to this, let us introduce some special curves on the minimal models of a Schoen threefold.

\begin{proposition}\label{prop_flopped_curves}  Let $\alpha\colon X\dashrightarrow Y$ be a minimal model of a Schoen threefold and keep the notation defined in Setting \ref{setting_collection} and Definition \ref{def_designated_rational_section}. The following hold.

\begin{enumerate} 
    
    \item For $1\leq u, u' \leq r$ and $1\leq v, v' \leq c$, we have
    \[C_{uv}\cdot \Sigma_1^{v'} = \delta_{vv'} \quad \text{and} \quad C_{uv}\cdot \Sigma_2^{u'} = \delta_{uu'}, \]
    where $\delta$ stands for the Kronecker symbol. 

    \item If an integral curve $\Gamma \subset Y$ satisfying $[\Gamma] \in \RR_{\geq 0} [C_{uv}]$, then $\Gamma = C_{uv}$. 

    \item Let $B_1$ and $B_2$ be two integral curves on $X$, both disjoint from the indeterminacy locus of $\alpha$. Then $B_1$ and $B_2$ generate the same ray in $\NE(X)$ if and only if their strict transforms $\alpha(B_1)$ and $\alpha(B_2)$ generate the same ray in $\NE(Y)$. 
\end{enumerate}
\end{proposition}

\begin{proof} (1) Fix $1\le u\le r$ and $1\le v,v'\le c$. By Lemma \ref{lem_intersection_elementary_modification} (1), we 
have 
$$C_{uv}\cdot \Sigma_1^{v'} = - (\ell_u \times_{\PP^1} m_v) \cdot (S_1 \times_{\PP^1} m_{v'}) = - (m_v \cdot m_{v'}) = \delta_{vv'}.$$
The equalities involving the $\Sigma_2^{u'}$ then hold by symmetry.

(2) Let $\Gamma \subset Y$ be an integral curve satisfying $[\Gamma] \in \RR_{\geq 0} [C_{uv}]$ and suppose by contradiction that $\Gamma \neq C_{uv}$. By (1), $\Gamma$ is thus different from any of the $C_{u'v'}$, i.e., $\Gamma$ is not contained in $\Ind(\alpha^{-1})$. Let $C\subset X$ be the strict transform of $\Gamma$ under $\alpha^{-1}$. 
Since $[\Gamma] \in \RR_{\geq 0} [C_{uv}]$, we see that $\Gamma$ is contracted by both $\pi_i$, and hence $C$ is contracted by both $\varepsilon_i \circ p_i$. So for $i=1,2$, either $p_i$ contracts $C$, or it sends it to an exceptional curve $\ell_1,\ldots,\ell_r$ (for $i=1$) or $m_1,\ldots,m_c$ (for $i=2$). 

We claim that $C$ is not contained in any of the surfaces of the form $S_1\times_{\PP^1} m_v$ or $\ell_u\times_{\PP^1} S_2$. Indeed, if it was, then $\Gamma$ would be contained in a designated rational section of $\pi_1$ or $\pi_2$, say $\Lambda \subset X$. As $\Lambda$ is a smooth del Pezzo surface (Proposition \ref{def_designated_rational_section}), the adjunction formula yields $\Gamma \cdot \Lambda = \Gamma\cdot K_{\Lambda} < 0$ and hence $C_{uv}\cdot \Lambda < 0$, a contradiction with (1).

So $C$ is contracted by both $p_1$ and $p_2$. Since $p_1$ and $p_2$ are the two projections of a fibered product, this is a contradiction. 

(3) For any class $D_Y \in N^1(Y)_{\RR}$, since $B_1$ and $B_2$ are disjoint from the indeterminacy locus of $\alpha$, we can apply Lemma \ref{lem_intersection_elementary_modification} (3) and get
$$ D_Y \cdot \alpha(B_i) = \alpha^{\ast}D_Y \cdot B_i$$
for $i=1,2$. Since $\alpha^{\ast}\colon N^1(Y)_{\RR}\to N^1(X)_{\RR}$ is an isomorphism, this fully determines the linear forms induced by $B_1$ and $B_2$. We thus see that $\alpha(B_1)$ and $\alpha(\beta_2)$ are proportional if and only if $B_1$ and $B_2$ are proportional.
\end{proof}

As promised, we will now illustrate the failure of Proposition \ref{prop_inclsec} when we replace the section by a rational section.
The idea presented here will be useful again in the proof of Proposition \ref{prop-divisorial}.

\begin{example}\label{ex_non-extremal_mori_cone_rational_section} 
Let $\alpha\colon X\dashrightarrow Y$ be a minimal model of a Schoen threefold and keep the notation defined in Setting \ref{setting_collection} and Definition \ref{def_designated_rational_section}. Assume moreover that the Young diagram $T$ associated to $Y$ has $c = 9$ columns and admits a row of length $8$, i.e., that for some $1\le u\le r$, we have $c_u = 8$. 

By Section \ref{ssec_distinguished_fibration} and Proposition \ref{prop-ratsections}, we know that $\Sigma_2\simeq \PP^2$ and that $\Sigma_2^u = \alpha_{\ast}(\ell_u \times_{\PP^1} S_2)$ is isomorphic to the Hirzebruch surface $\mathbb{F}_1$. We denote by $F \subset \Sigma_2^u$ a general fiber of the ruling $\mathbb{F}_1\to\PP^1$. While $F$ generates an extremal ray of $\NE(\Sigma_2^u)$, we claim that the pushforward $\iota_*F \in \NE(Y)$ does not generate an extremal ray.

Let $\Gamma\subset \Sigma_2^u$ denote the $(-1)$-section of the fibration $\mathbb{F}_1\to\PP^1$. Then $F-2\Gamma$ is orthogonal to the canonical class $K_{\Sigma_2^u}$, so by adjunction
$$\iota_*(F-2\Gamma)\cdot \Sigma_2^u = 0.$$
Since $\Sigma_2^u$ is contracted by $\pi_1$ and disjoint from all $\Sigma_2^{u'}$ with $u'\neq u$ and from all $\Sigma_1^v$ with $v\neq 9$, we get that
$$\iota_*(F-2\Gamma)\cdot D = 0$$
for any class $D\in\pi_1^*N^1(\Sigma_1)_{\RR}+\displaystyle\sum_{v=1}^8\RR[\Sigma_1^v] + \displaystyle\sum_{u=1}^r\RR[\Sigma_2^u].$ 

This fact and Lemma \ref{lem_n1dec} show that the class $\iota_*(F-2\Gamma)$ is determined by its intersection number with the surface $\Sigma_1^9$ (that is $3$) and by its pushforward by $\pi_2$ (that is the class of a line in $\Sigma_2\cong \PP^2$). 
Denoting by $L$ the class of a line in the section $\Sigma_2^1 \cong \PP^2$, it is now easy to check that
\begin{equation}
    \iota_*F \equiv \iota_*(2\Gamma) + L + 3C_{19}.
\end{equation} 
This proves our claim of non-extremality.
\end{example}

Of course, the Mori cone of a designated rational section may still contain some of the extremal rays of $\NE(Y)$. In Example \ref{ex_non-extremal_mori_cone_rational_section} for instance, the curve $\Gamma$ is contained not only in the rational section $\Sigma_2^u$ of $\pi_2$, but also in the section $\Sigma_1^9$ of $\pi_1$. As $\Gamma \subset \Sigma_1^9$ is a $(-1)$-curve, it generates an extremal ray of $\NE(\Sigma_1^9)$. Thus, by Proposition \ref{prop_inclsec} for $\pi_1$, the pushforward $\iota_*\Gamma$ generates an extremal ray of $\NE(Y)$. 

Other curves contained in designated rational sections of $\pi_1$ and $\pi_2$ and spanning extremal rays of $\NE(Y)$ will play a role in the classification of primitive small contractions of $Y$; see Proposition \ref{prop-small} below. 

     \section{The primitive birational contractions of a minimal model} 

     We describe the primitive birational contractions of a non-trivial minimal model of a Schoen threefold. 
     Throughout the section, we continue to work with the notation of Setting \ref{setting_collection}.

     \subsection{The primitive small contractions}\label{ssec_small}

    The goal of this subsection is to classify the primitive small contractions of a non-trivial minimal model $\alpha\colon X\dashrightarrow Y$ of a Schoen threefold. We set ourselves in Setting \ref{setting_collection}. We recall that $T$ denotes the Young diagram associated to $Y$ and we recall that the complementary diagram $T^{\vee}$ and the block corners of $T$ and $T^{\vee}$ are defined in Section \ref{sec:young}. 
    
    \begin{listnot}\label{notation_list_curves} We consider the following list of curves in $Y$.
        \begin{enumerate}
\item The curves $C_{uv}$, for every $(u,v)$ labeling a cell in a block corner of $T$;

\item The curves $\alpha(\ell_i\ptimes m_j)$, for every $(i,j)$ labeling a cell in a block corner of the complementary diagram $T^{\vee}$;

\item The curves $\alpha(\ell\ptimes m_v)$, for every $(-1)$-curve $\ell$ on $S_1$ disjoint from $\ell_1\sqcup\ldots\sqcup \ell_r$ and for every integer $1\le v\le c$ labeling a column of length $r$ of $T$;

\item The curves $\alpha(\ell_u\ptimes m)$, for every $(-1)$-curve $m$ on $S_2$ disjoint from $m_1\sqcup \ldots\sqcup m_c$ and every integer $1\le u\le r$ labeling a row of length $c$ of $T$.
\end{enumerate}
    \end{listnot}

We claim the following classification.

\begin{proposition}\label{prop-small}
The primitive small contractions of $Y$ are precisely the respective contractions of the curves in List \ref{notation_list_curves}.
\end{proposition}

We first need to establish that each curve in the list can be realized as the exceptional locus of a primitive small contraction.

\begin{lemma}\label{lem-small}
Let $B$ be a curve appearing in List \ref{notation_list_curves}. There is a primitive small contraction $\phi\colon Y\to \overline{Y}$ with exceptional locus $B$.
\end{lemma}

\begin{proof}
Consider the elementary modification $\alpha' \colon X \dashrightarrow Y'$ along the following set of disjoint $(-1,-1)$-curves:
\begin{enumerate}
    \item For $B=\ell_u \ptimes m_v$ with $(u,v)$ labeling a block corner of $T$, along the set of curves $$\{\ell_i\ptimes m_j\mid (i,j)\in T\setminus \{(u,v)\}\}.$$
    \item For $B=\alpha(\ell_i \ptimes m_j)$ with $(i,j)$ labeling a block corner of $T^{\vee}$, along the set of curves $$\{\ell_u\ptimes m_v\mid (u,v)\in T\sqcup \{(i,j)\}\}.$$
    \item For $B=\alpha(\ell \ptimes m_v)$ as in List \ref{notation_list_curves}, along the set of curves $$\{\ell_i\ptimes m_j\mid (i,j)\in T\sqcup \{(r+1,v)\}\},$$
    where we set $\ell_{r+1}\cnec \ell$.
    \item For $B=\alpha(\ell_u \ptimes m)$ as in List \ref{notation_list_curves}, along the set of curves $$\{\ell_i\ptimes m_j\mid (i,j)\in T\sqcup \{(u,c+1)\}\},$$
    where we set $m_{c+1}\cnec m$.
\end{enumerate}
In each case, by Lemma \ref{lem_elementary_young_diagram}, we may apply  Proposition \ref{prop-markedMMsample} (2) to a suitable Young diagram and obtain that $Y'$ projective.

The induced birational map $\alpha' \circ \alpha^{-1} \colon Y \dashrightarrow Y'$ is now an elementary modification along the $(-1,-1)$-curve $B$. Since both $Y$ and $Y'$ are projective, by \cite[Lemma 7.2]{Fr91}, there is a primitive small contraction $\phi\colon Y\to \overline{Y}$ to a projective variety $\overline{Y}$ which contracts exactly the curve $B$. The associated flop is $\alpha' \circ \alpha^{-1}$.
\end{proof}

We are now ready to prove Proposition \ref{prop-small}.

\begin{proof}[Proof of Proposition \ref{prop-small}] By Lemma \ref{lem-small}, each curve in List \ref{notation_list_curves} can be realized as the exceptional locus of a primitive small contraction. Since the curves are distinct, these contractions are distinct. We now prove that $Y$ admits no other primitive small contraction.

Let $\phi \colon Y \to \overline{Y}$ be a primitive small contraction and denote the associated flop by $g \colon Y \dashrightarrow Y^{+}$ (\cite[Definition 6.10, Theorem 6.14]{KM98} and \cite[Paragraph below Definition 1.1]{Ue04} to see that there is
a klt pair $(Y, \Delta)$ for which $\phi$ is a $(K_Y + \Delta)$-negative contraction). Of course, the threefold $Y^+$ is a minimal model of the Schoen threefold $X$, with a natural marking by $\beta\cnec g\circ\alpha$. By Proposition \ref{prop-markedMMsample}, the small $\QQ$-factorial modifications $\alpha$ and $\beta$ are the elementary modifications of $X$ along two sets of curves. For $\alpha$, we already know the set as $\{\ell_u\ptimes m_v\mid (u,v)\in T\}$. For $\beta$, we denote this set by $\mathfrak{B}$. 

If the indeterminacy locus of $g$ is contained in that of $\alpha^{-1}$, then it consists in one or several curves of the form $C_{uv}$ for $(u,v)\in T$. The primitivity of $\phi$ forces it to be only one curve of this form, say $C_{ab}$. Therefore, the composition $\beta$ is the elementary modification of $X$ along the set of curves
$$\mathfrak{B}=\{\ell_u\ptimes m_v\mid (u,v)\in T, (u,v)\neq (a,b)\}.$$
By Proposition \ref{prop-markedMMsample}, there must be a permutation of lines and columns that turns $T\setminus \{(a,b)\}$ into a Young diagram. So by Lemma \ref{lem_elementary_young_diagram}, the cell labeled by $(a,b)$ is in a block corner of $T$ and we are in Case (1) of List \ref{notation_list_curves}.

Otherwise, the indeterminacy locus of $g$ is not contained in the indeterminacy locus of $\alpha^{-1}$. In this case, the indeterminacy locus of $\beta$ is:
$$(\alpha^{-1})_*\mathrm{Ind}(g)\cup \bigsqcup_{(u,v)\in T} \ell_u\ptimes m_v
= \bigsqcup_{B\in\mathfrak{B}} B.$$
Since the right hand-side is a disjoint union, the sets $(\alpha^{-1})_*\mathrm{Ind}(g)$ and $\mathrm{Ind}(\alpha)$ are disjoint.

By Proposition \ref{prop-markedMMsample}, every curve in $\mathfrak{B}$ is of the form $\ell\ptimes m$ for some $(-1)$-curves $\ell$ in $S_1$ and $m$ in $S_2$. So every curve in $\mathrm{Ind}(g)$ is of the form $\alpha(\ell\ptimes m)$ for a curve of the form $\ell\ptimes m \subset X$ that is disjoint from
$\mathrm{Ind}(\alpha)$. Note that for two $(-1)$-curves $\ell'$ in $S_1$ and $m'$ in $S_2$ such that $\ell'\ptimes m' \subset X$ is disjoint from
$\mathrm{Ind}(\alpha)$, we have a numerical relation
$$[\alpha(\ell'\ptimes m')] \in \RR_{>0}[\alpha(\ell\ptimes m)] \subset \NE(Y)_{\RR}$$
if and only if $\ell= \ell'$ and $m=m'$. This can be seen by intersecting with the surfaces $\alpha_*(\ell\ptimes S_2)$ and $\alpha_*(S_1\ptimes m)$. Thus, the primitivity of $\phi$ shows that $\mathrm{Ind}(g)$ consists in exactly one curve, which we denote by $\alpha(\ell\ptimes m)$. We have now shown that
$$\mathfrak{B} = \{\ell\ptimes m\}\sqcup \{\ell_u\times_{\PP^1}m_v\mid (u,v)\in T\}.$$

We want to reduce to Cases (2), (3), and (4) of List \ref{notation_list_curves}.
Applying Proposition \ref{prop-markedMMsample} to $\beta$ again and projecting all of the curves in $\mathfrak{B}$ to $S_1$, we should get a disjoint union of $(-1)$-curves. So $\ell$ is either one of the $\ell_u$, or disjoint from $\ell_1\sqcup \ldots \sqcup \ell_r$. The same holds for $m$ and the $m_v$.

Still by Proposition \ref{prop-markedMMsample}, there must be a way to re-index the sets of curves $\{\ell,\ell_1,\ldots,\ell_r\}$ and $\{m,m_1,\ldots,m_c\}$ in such a way that the pairs of curves involved in $\mathfrak{B}$ are given by a Young diagram. From there, Lemma \ref{lem_elementary_young_diagram} (2) concludes, with (i) therein corresponding to Case (2), (ii) to Case (3), and (iii) to Case (4).
\end{proof}

Lemma \ref{lem-small} also implies that $Y$ admits no primitive fibration.

\begin{proposition}\label{prop_imprimitivity_fibration_minimal_model} Let $Y$ be a non-trivial minimal model of a Schoen threefold. Every fibration $f\colon Y\to B$ with $\dim B < \dim Y$ factorizes through a primitive small contraction of $Y$. 
\end{proposition}

\begin{proof} We claim that, for every cell $(u,v)$ in $T$, the curve $C_{uv}$ is contracted by $f$. Once that is established, since $T$ is non-empty (as $Y$ is not a Schoen threefold), we pick one cell $(a,b)$ in a block corner of $T$. By Lemma \ref{lem-small}, there is a primitive small contraction $\phi\colon Y\to \overline{Y}$ that only contracts $C_{ab}$. The rigidity lemma (\cite[Lemma 1.15]{Deb01}) allows to factor $f$ through $\phi$. This shows that $f$ is not primitive.

We prove our claim by a simple computation. Let $H_B$ be a very ample divisor on $B$. Then $f^*H_B$ is nef and not big, i.e., it belongs to $\Nef(Y)\cap\partial\Eff(Y)$. By Equation \eqref{eq_nef_nonbig_schoen} (in the proof of Proposition \ref{prop_nef_nonbig_minimal_model}), we have 
$$(\alpha^*f^*H_B)\cdot \left(\ell_u\ptimes m_v \right)= 0$$
for any $(u,v)\in T$. Since $\alpha$ is the elementary modification of the $\ell_u\ptimes m_v$, we get that
$f^*H_B\cdot C_{uv} = 0$ for every $(u,v)\in T$.
So $f$ indeed contracts all of the $C_{uv}$.
\end{proof}

	\subsection{The primitive divisorial contractions}\label{ssec_divisorial}

   In this subsection, we characterize the primitive divisorial contractions of each non-trivial minimal model of a Schoen threefold. In essence, the proof relies on the rather explicit description of the exceptional divisors of primitive divisorial contractions of smooth Calabi--Yau threefolds due to Reid \cite{Re80} and Wilson \cite{Wi92,Wi93}. We avoid using the full description claimed in \cite[Theorem 2.2]{Wi92}, as it is known to be in part incorrect (see \cite{Wi93}), in part unproven (if the exceptional divisor is contracted to a curve $C$, it is unclear whether $C$ really is smooth).

\begin{proposition}\label{prop-divisorial}
Let $\alpha \colon X \dashrightarrow Y$ be a minimal model of a Schoen threefold as in Setting \ref{setting_collection}. Let $T$ denote the Young diagram with $r$ rows and $c$ columns that is associated to $Y$. Suppose that we have a primitive divisorial contraction $f\colon Y\to Z$ with exceptional divisor $E$. Then one of the following holds.

\begin{enumerate}
    \item Either $r\ge 8$ and $E = \Sigma_1^v$ for $v$ labeling a column of length $r$ of $T$; 
        
    \item or $c\ge 8$ and $E=\Sigma_2^u$ for $u$ labeling a row of length $c$ of $T$.
    \end{enumerate}
\end{proposition}

\begin{proof}By Lemma \ref{lem_extremality_exceptional_divisor}, the class of $E$ spans an extremal ray in the cone $\Eff(Y) = \alpha_{\ast}\Eff(X)$. By Corollary \ref{cor_extremal_ray_cone_schoen}, this means that, for $i=1$ or $2$, the class of $\alpha^*E$ lies the pullback by $p_i$ of an extremal ray of the cone $\Eff(S_i)$. By symmetry, let us assume that $i=1$ and prove that we are in Case (2) of our proposition. Since $E$ is not movable, the class $\alpha^*E$ is not nef. Therefore, by Lemma \ref{lem_to8.2} (1), we can write
$$\alpha^{\ast}E \equiv t\,(p_1^*[\ell])$$
for some $(-1)$-curve $\ell$ in $S_1$ and for some $t\in\RR_{>0}$. We have 
$$E\equiv t\, \left(\alpha_{\ast}(\ell \times_{\PP^1} S_2)\right)$$
in $N^1(Y)_{\RR}$. By Lemma \ref{lem_extremality_exceptional_divisor} again, we derive that $E = \alpha_{\ast}(\ell \times_{\PP^1} S_2)$ in $Y$.

Let $\iota: E \hookrightarrow Y$ be the natural inclusion. We proceed step by step.

\begin{step}\label{step_8or9}
If $\ell=\ell_u$ for some $1\le u\le r$, then we are done.
\end{step}

\begin{proof}[Proof of Step \ref{step_8or9}.] We now know that $E = \alpha_{\ast}(\ell_u \times_{\PP^1} S_2)$ for some $1\le u\le r$. By Lemma \ref{lem_inclratsec}, we have an injection $\iota_*\colon N_1(E)_{\RR}\to N_1(Y)_{\RR}$. Hence, by Lemma \ref{lem_primitive_contraction_N_1_cy}, we have that $\dim N_1(E)_{\RR} = \dim \iota_* N_1(E)_{\RR} \leq 2$ . But $E=\Sigma_2^u$ has Picard rank $10-c_u$ by Corollary \ref{cor_designated_rational_sections}. So $c\ge c_u \ge 10 -2 = 8$.

To conclude, we only have to rule out the situation where $c=9$ and $u$ labels a row of length $8$. In this situation, the surface $\Sigma_2$ is isomorphic to $\PP^2$ and the divisor $E = \Sigma_2^u$ is isomorphic to the Hirzebruch surface $\mathbb{F}_1$. By Lemmas \ref{lem_primitive_contraction_N_1_cy} and \ref{lem_inclratsec}, since $\rho(\mathbb{F}_1) = 2$, the map $f$ contracts $E$ to a curve. Thus, $f|_E$ is the ruling $E\cong \mathbb{F}_1\to\PP^1$ and the general fiber $F \subset E$ generates the extremal ray of $\NE(Y)$ associated with $f$. But this contradicts Example \ref{ex_non-extremal_mori_cone_rational_section}. 
\end{proof}

\begin{step}\label{step_intersects}
The curve $\ell$ has non-trivial intersection with the union $\ell_1\sqcup\ldots\sqcup \ell_r$ of curves in $S_1$ labeling the rows of the Young diagram $T$. 
\end{step}

\begin{proof}[Proof of Step \ref{step_intersects}.]
By contradiction, assume that $\ell$ is disjoint from the union $\ell_1\sqcup\ldots\sqcup \ell_r$. Then $\ell\times_{\PP^1} S_2$ is disjoint from the curves flopped by $\alpha$, thus $E$ is a smooth surface isomorphic to $S_2$. Again, by Lemmas \ref{lem_primitive_contraction_N_1_cy} and \ref{lem_inclratsec}, we get $10 = \dim \iota_*N^1(E) \le 2$, a contradiction.
\end{proof}

\noindent \textit{From now on we assume that $\ell$ is not one of the $\ell_i$ for $1\le i\le r$, in hope for a contradiction.}

\medskip
 
\begin{step}\label{step_justone_ellu}
     There is a unique index $1\le u\le r$ such that $\ell\cdot\ell_u>0$. Moreover, this index labels a row of $T$ of length one. Furthermore, $f(E)$ is a curve in $Z$ and the cone $\iota_*\NE(E)$ is spanned by $C_{u1}$ and the class of a general fiber $F$ of $f|_E$.
\end{step}

\begin{proof}[Proof of Step \ref{step_justone_ellu}.]
Let $(u,v)\in T$. Recall that $C_{uv}$ is a $(-1,-1)$-curve in $Y$. Note that we have 
$$E\cdot C_{uv}= - (\ell\times_{\PP^1} S_2)\cdot(\ell_u\times_{\PP^1}m_v) = -\ell\cdot \ell_u.$$
Hence, for a fixed $1\le u\le r$ such that $\ell\cdot\ell_u > 0$, denoting by $c_u$ the length of the $u$-th row of $T$, we see that the classes of the curves $C_{uv}$ for $1\le v\le c_u$ all belong to the linear subspace $\iota_*N_1(E)$ in $N_1(Y)$. Intersecting with the surfaces $\alpha_*(S_1\times_{\PP^1} m_j)$ for $1\le j\le c_u$ shows that these classes are linearly independent. Thus, they span a linear subspace of dimension $c_u$ in $\iota_*N_1(E)$. This yields $c_u\le 2$.

By Proposition \ref{prop-small}, the curve $C_{uc_u}$ spans an extremal ray of the cone $\NE(Y)$. The inclusion $C_{uc_u}\subset E$ shows that it also is an extremal ray of the cone $\iota_*\NE(E)$. Since this ray corresponds to a flop of $Y$, it does not contain any ruling of $E$. So the divisorial contraction $f$ contracts $E$ to a curve $B$ and the cone $\iota_*\NE(E)$ is spanned by the general fiber $F$ of $f|_E\colon E\to B$ and $C_{uc_u}$. 

If $c_u=2$, then this cone also contains the class of $C_{u1}$. Thus, in $N_1(Y)$, a relation of the following form holds:
$$C_{u1} = \lambda C_{u2} + \mu F,$$
with $\lambda,\mu > 0$. Since the effective divisor $\alpha_*(S_1\times_{\PP^1} m_2)$ is not $E$, the general fiber of $f|_E$ is not contained in it. So intersecting with $\alpha_*(S_1\times_{\PP^1} m_2)$ yields
$$0 = \lambda + \mu\, (F\cdot \alpha_*(S_1\times_{\PP^1} m_2)) \ge \lambda > 0,$$
a contradiction. So $c_u=1$, i.e., $u$ labels a row of $T$ of length one.

Assume now that there exists another $1\le u'\le r$ such that $\ell\cdot\ell_{u'} > 0$. Then, since $u$ and $u'$ label rows of $T$ of length one, the two curves $C_{u1}$ and $C_{u'1}$ span extremal rays of $\NE(Y)$, and thus of $\iota_*\NE(E)$. So the cone $\iota_*\NE(E)$ is in fact spanned by the classes of $C_{u1}$ and $C_{u'1}$, neither of which can represent the ruling of $E$ given by the primitive contraction $f$, a contradiction.
\end{proof}

\noindent \textit{From now on we suppose without loss of generality that $\ell$ is disjoint from $\ell_1\sqcup\ldots\sqcup \ell_{r-1}$, that $\ell\cdot \ell_r > 0$, and that the bottom row of $T$ has length one.}

\medskip
 
\begin{step}\label{step_Edescribed}
    We have $\ell\cdot\ell_r=1$. Moreover, the surface $E$ is smooth.
\end{step}

\begin{proof}[Proof of Step \ref{step_Edescribed}.] 
Let $V$ denote the closed subscheme of $m_1$ (and a fortiori of $S_2$) obtained by base change of the scheme-theoretic intersection $\ell\cap \ell_r\hookrightarrow \ell_r \to \PP^1$ under the projection $m_1\to\PP^1$ induced by the anticanonical fibration $S_2\to \PP^1$. It is a zero-dimensional scheme of length equal to the intersection number $\ell\cdot \ell_r$. Since $S_2$ and $m_1$ are smooth, an easy local computation shows that the exceptional locus of the blow-up $\varepsilon_V\colon \mathrm{Bl}_V S_2\to S_2$ consists of $\ell\cdot \ell_r$ irreducible, smooth rational curves. We now view $\mathrm{Bl}_V S_2$ as a closed subscheme of $\tilde{X} = \mathrm{Bl}_{\ell_r\times_{\PP^1} m_1} X$ and note that the exceptional divisor of $\varepsilon_V$ is obtained by intersecting the exceptional divisor $E_{r1}$ of $\varepsilon\colon \tilde{X}\to X$ with the closed subscheme $\mathrm{Bl}_V S_2$. The flop of $\ell_r\times{\PP^1} m_1$ in $X$ is given by a commutative diagram
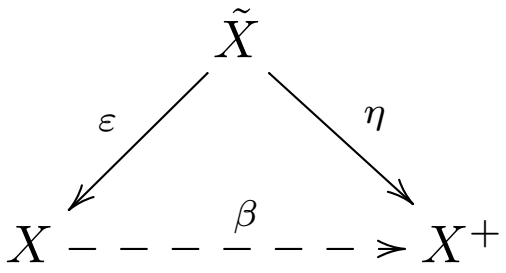
\begin{center}  
			\begin{minipage}{0.9\textwidth}
				\xymatrix{
					&&\tilde{X} \ar[dl]_{\varepsilon} \ar[dr]^{\eta} &\\
					&X\ar@{-->}[rr]^{\beta} & & X^+\\
				}
			\end{minipage}
		\end{center}
where $\eta$ also contracts $E_{r1}$ to a curve in $X^+$. Since the further flops $X^+\dashrightarrow Y$ do not affect it, the surface $E$ is naturally isomorphic to the image of $\mathrm{Bl}_V S_2$ by the birational contraction $\eta$.

Note that $\eta\colon \mathrm{Bl}_V S_2\to E$ is a birational morphism. It is in fact an isomorphism over $E\setminus C_{r1}$, so $E$ is smooth outside of $C_{r1}$. Since the pre-image of $C_{r1}$ by $\eta$ in $\mathrm{Bl}_V S_2$ is the union of the $\ell\cdot\ell_r$ irreducible exceptional curves in $\mathrm{Bl}_V S_2$, the morphism $\eta$ is also finite. Over $C_{r1}$, it has degree $\ell\cdot\ell_r$. This shows that $\eta\colon \mathrm{Bl}_V S_2\to E$ is the normalization of $E$, that $E$ is smooth if and only if $\ell\cdot\ell_r = 1$, and that $E$ has a nodal singularity at the general point on $C_{r1}$ if and only if $\ell\cdot\ell_r = 2$. By Lemma \ref{lem_primitive_contraction_cy_easy} (4), we have $\ell\cdot \ell_r \in\{ 1,2\}$.

Let us now assume by contradiction that $\ell\cdot\ell_r = 2$. By Lemma \ref{lem_primitive_contraction_cy_easy} (4), the normalization $E'$ of $E$ is now a smooth $\PP^1$-bundle over $\PP^1$. In particular, the surface $E'$ has Picard rank $2$. But this is $\mathrm{Bl}_V S_2$, which has Picard rank larger than $\rho(S_2)=10$, a contradiction. So $\ell\cdot \ell_r = 1$ and $E$ is smooth.
\end{proof}

\medskip
 
\noindent {\it Conclusion.} The exceptional divisor $E$ is a smooth surface, isomorphic to the blow-up of $S_2$ at one point on the $(-1)$-curve $m_1$. In particular, the strict transform $m'_1$ is a $(-2)$-curve in $E$. Thus, by the adjunction formula in the Calabi--Yau threefold $Y$, we have $E\cdot m'_1 = 0$. Note however that $m'_1\in \iota_*\NE(E)$. This cone is spanned by the two $E$-negative classes of the flopped curve $C_{r1}$ and of the ruling $F$, a contradiction. This completes the proof of Proposition \ref{prop-divisorial}. 
\end{proof}

The following example proves that all divisors described in Proposition \ref{prop-divisorial} can indeed be realized as exceptional divisors. It is worth mentioning that Example \ref{ex_divisorial} (2)(ii) below illustrates that two different primitive divisorial contractions on a Calabi--Yau threefold can have the same exceptional divisor. 

\begin{example}\label{ex_divisorial} Let $\alpha \colon X \dashrightarrow Y$ be a minimal model of a Schoen threefold as in Setting \ref{setting_collection}. Suppose that $v$ labels a column of maximal length $r$ of the Young diagram $T$. Consider the corresponding designated section $E = \Sigma_1^v$ of the fibration $\pi_1\colon Y\to \Sigma_1$ and let $\iota\colon E\to Y$ be the inclusion. By Proposition \ref{prop_inclsec}, the pushforward $\iota_*$ sends extremal rays of $\NE(E)$ to extremal rays of $\NE(Y)$ injectively.

\begin{enumerate}
    \item Assume that $r=9$.
    Then $E \cong \PP^2$. The halfline spanned by a line is exactly $\iota_*\NE(E)$, that is an extremal ray of $\NE(Y)$. Thus, it induces a primitive divisorial contraction $\phi\colon Y\to Z$ which sends $E$ to a point. 
    
    \item Assume that $r = 8$. Then there are two cases: $\Sigma_1 \cong \PP^1\times \PP^1$ or $\FF_1$.
    \begin{enumerate}
        \item[(i)] If $\Sigma_1 \cong \mathbb{F}_1$, then $E \cong \mathbb{F}_1$ as well. The cone $\NE(E)$ has two extremal rays, corresponding to the blow down to $\PP^2$, and the natural fibration to $\PP^1$ with fiber $F$. So in this case, the ray $\iota_*\RR_{> 0}[F]$ is extremal in $\NE(Y)$ and corresponds to the unique primitive divisorial contraction of $E$ in $Y$. It contracts $E$ to $\PP^1$. 

        \item[(ii)] If $\Sigma_i \cong \PP^1\times \PP^1$, then $E \cong \PP^1\times \PP^1$ as well, and $\NE(E)$ has two extremal rays, each corresponding to a fibration to $\PP^1$. So in this case, the threefold $Y$ admits two primitive divisorial contractions induced by the two extremal rays of $\iota_*\NE(E)$, each of which contracts $E$ to $\PP^1$. 
    \end{enumerate} 
\end{enumerate}
Of course, the same discussion applies to $\Sigma_2^u$ for any $u$ that labels a row of maximal length $c$ of the Young diagram.
\end{example}

	\section{Proof of Theorem \ref{th:main}, Corollaries \ref{cor_otherpresentation} and \ref{cor:count}} 

Up to now, we have worked on classifying all exposed rays of the Mori cone of a non-trivial minimal model of a Schoen threefold. 

\begin{proposition}\label{cor_contractrays} Let $Y$ be a minimal model of a Schoen threefold $X$, that is not isomorphic to $X$. The Mori cone $\NE(Y)$ is rational polyhedral. Its extremal rays are generated by the classes of the curves contracted by the primitive birational contractions of $Y$.
\end{proposition}

The rational polyhedrality, which is an important part of this proposition, was already established in \cite[Corollary 1.7]{GLSW24}.
We present an independent proof to illustrate that in very well-behaved situations, a thorough classification of primitive contractions can give the rational polyhedrality of the Mori cone.

\begin{proof}
We claim that the exposed rays of the Mori cone $\NE(Y)$ are exactly those spanned by the curve classes contracted by primitive birational contractions of $Y$. Indeed, for any exposed ray $R$ of $\NE(Y)$, there is a nef Cartier divisor $L$ on $Y$ such that $L\cdot\xi = 0$ precisely for the classes $\xi\in R$. By Proposition \ref{prop_abundance_schoen}, $L$ is semiample, thus the class $\xi$ is that of the curves contracted by a primitive contraction $\phi\colon Y\to Z$.
By Proposition \ref{prop_imprimitivity_fibration_minimal_model}, none of the fibrations of $Y$ are primitive. So $\phi$ is a primitive birational contraction. Conversely, by Lemma \ref{lem_from_contraction_to_ray_cy}, for any birational contraction $\phi: Y \to Z$, the subcone $\mathrm{NE}(\phi)$ is an exposed ray of $\NE(Y)$. This shows our claim. 

Propositions \ref{prop-small} and \ref{prop-divisorial} show that there are only finitely many primitive birational contractions on $Y$. Thus, the Mori cone $\NE(Y)$ has finitely many exposed rays. 
 
 By Straszewicz's theorem (\cite[Theorem 18.6]{Ro70}), any extremal ray of $\NE(Y)$ is a limit of exposed rays. So the extremal rays of $\NE(Y)$ are precisely the exposed ray: they correspond to primitive birational contractions of $Y$ and are only finitely many. Therefore, $\NE(Y)$ and its dual cone $\Nef(Y)$ are both rational polyhedral. 
\end{proof}

With this proposition, we can proceed to the proof of several of our main results.

\begin{proof}[Proof of Theorem \ref{th:main}] By Proposition \ref{cor_contractrays}, the Mori cone $\NE(Y)$ is generated by the rays of the form $\mathrm{NE}(\phi)$ for $\phi$ ranging the primitive contractions of $Y$. These are classified in Propositions \ref{prop-small}, \ref{prop-divisorial}, and Example \ref{ex_divisorial}. Theorem \ref{th:main} follows. 
\end{proof}

\begin{proof}[Proof of Corollary \ref{cor_otherpresentation}.]
It follows from Theorem \ref{th:main} and the following simple remark. For $1\le v\le c$ labelling a column of length $r$ of the Young diagram, the extremal rays of the Mori cone of the designated section $\Sigma_1^v$ come in two types: 
\begin{itemize}
    \item those corresponding to primitive Mori fiber space structures of the surface $\Sigma_1^v\simeq \Sigma_1$, i.e., to primitive divisorial contractions of $Y$ with exceptional divisor $\Sigma_1^v$,
    \item and those corresponding to $(-1)$-curves of the surface $\Sigma_1^v\simeq \Sigma_1$, i.e., to curves of the form $\ell\ptimes m_v$ where $\ell$ is a $(-1)$-curves on the rational elliptic surface $S_1$ that is disjoint from $\ell_1\sqcup\ldots\sqcup \ell_r$.
\end{itemize}
  Of course, the same can be said of the extremal rays of the cone $\NE(\Sigma_2^u)$ for $1\le u\le r$ labeling a row of length $c$ in the Young diagram.
\end{proof}

\begin{proof}[Proof of Corollary \ref{cor:count}] 
We use the list of extremal rays given in Corollary \ref{cor_otherpresentation}. The number of curve classes corresponding to Items (iii) and (iv) in Corollary \ref{cor_otherpresentation} is clearly $\BC_{T}+\BC_{T^{\vee}}$.

The number of columns of length $r$ of $T$ equals $c-c_{T^{\vee}}$. For any $v$ labeling a column of length $r$ of $T$, the cone
$\NE(\Sigma_1^v)$ has $P(r)$ extremal rays, since $\Sigma_1^v\cong \Sigma_1$ is a del Pezzo surface of degree $r$ by Corollary \ref{cor_designated_rational_sections}. So there are $(c-c_{T^{\vee}})P(r)$ many curve classes described by Item (i) in Corollary \ref{cor_otherpresentation}.
Symmetrically, we count $(r-r_{T^{\vee}})P(c)$ many curve classes described by Item (ii) in Corollary \ref{cor_otherpresentation}. Adding up these four contributions, we obtain the desired formula.
\end{proof}

\section{Examples for special minimal models}\label{sec-exmples}

Let $\alpha \colon X \dashrightarrow Y$ be as in Setting \ref{setting_collection} with the Young diagram $T$. By\ Corollary \ref{cor:count}, we now know that the number of the extremal rays of the Mori cone $\NE(Y)$ only depends on the diagram $T$. We denote this number by $R(T)$. The goal of this section to compute this number for some concrete examples and to characterize extremal cases. For convenience, let us recall the function $P$ defined in Definition \ref{def_number_extremal_rays_Mori_cone_del_pezzo_surface}: 
\[\begin{array}{|c|ccccccccc|}
	\hline
	n & 1 & 2 & 3 & 4 & 5 & 6 & 7 & 8 & 9 \\
	\hline
	P(n) & 240 & ~56 & ~27 & ~16 & ~10 & ~6~ & ~3~ & ~2~ & ~1~ \\
	\hline
    \end{array}
\]

Let $T_{r, c}$ denote the Young diagram shaped as an $(r \times c)$ rectangle.

\begin{example}\label{ex-rectangle}
Let $1\le r\le c\le 9$ be integers.
Consider the rectangular Young diagrams $T_{r, c}$ and in particular the square Young diagrams $T_{r, r}$. Then $T^{\vee} = \varnothing$ and $\BC_T = r c$. So we have
$$R(T_{r, c}) = r P(c) + c P(r)+ r c,$$ and $R(T_{r, r}) = 2 r  P(r) + r^2$. In particular, $R(T_{1, 9}) = 2170$, and $R(T_{1, 1}) = 481$. 
\end{example}

It is easy to check that the minimal models of a Schoen threefold that are associated to rectangular Young diagrams have the Mori cones with the highest numbers of extremal rays. The absolute maximum is realized by the rectangle $T_{1,9}$.

\begin{proposition}\label{prop:maxRT} Let $1 \leq r \leq  c \leq 9$ be integers and let $T$ be a Young diagram with $r$ rows and $c$ columns.
\begin{enumerate}
    \item We have $R(T) \leq R(T_{r, c})$, with equality if and only if $T = T_{r, c}$.
    \item We have $R(T) \leq 2170$, with equality if and only if $T=T_{(1,9)}$.
\end{enumerate}  
\end{proposition}

\begin{proof} (1) Assume that $T$ is not rectangular. Then the complementary diagram $T^{\vee}$ is non-empty. Hence $r - r_{T^{\vee}} < r$ and $c - c_{T^{\vee}} < c$. Note that $\BC_T + \BC_{T^{\vee}} \leq rc$. So 
$$R(T) = (r - r_{T^{\vee}})P(c) + (c - c_{T^{\vee}})P(r) + \BC_T + \BC_{T^{\vee}} < R(T_{r, c})$$ by Corollary \ref{cor:count} and Example \ref{ex-rectangle}.

(2) This can be easily done by elementary estimates, for instance by checking that $R(T_{1,c})$ is a strictly increasing function of $c$ and that 
$$R(T_{r,c}) \le 2P(2) + 9P(2) +9\cdot 9 = 697$$ for $r\ge 2$. Alternatively, we can simply tabulate the values and compare; see Table \ref{tab_rectangle} below.
\end{proof}

\begin{table}[htbp]
   \begin{tabular}{|c|c|c|c|c|c|c|c|c|c|}
\hline
$r\backslash c $& 1 & 2 & 3 & 4 & 5 & 6 & 7 & 8 & 9\\ 
\hline
1 & 481 & 538 & 750 & 980 & 1215 & 1452 & 1690 & 1930 & 2170\\
\hline
2 && 228 & 228 & 264 & 310 & 360 & 412 & 468 & 524\\
\hline
3 &&& 171 & 168 & 180 & 198 & 219 & 246 & 273\\
\hline
4 &&&& 91 & 140 & 91 & 152 & 168 & 184\\
\hline
5 &&&&& 125 & 120 & 120 & 130 & 140\\
\hline
6 &&&&&& 108 & 102 & 108 & 114\\
\hline
7 &&&&&&& 91 & 94 & 97\\
\hline
8 &&&&&&&& 96 & 98\\
\hline
9 &&&&&&&&& 99\\
\hline
\end{tabular} 
\vspace{2mm}\caption{The values of $R(T_{r, c})$}\label{tab_rectangle}
\end{table}

Since $R(T)$ counts the number of extremal rays of a full-dimensional cone in a vector space of dimension $19$, we always have $R(T)\ge 19$, with equality if and only if the Mori cone $\NE(Y)$ is simplicial. It is quite easy to provide examples of diagrams with $R(T)=19$.

\begin{example}\label{ex_staircase} Assume that the Young diagram $T$ is the staircase with $r$ steps. We depict the staircase with $6$ steps in Figure \ref{fig:staircase} below. 
\begin{figure}[h]
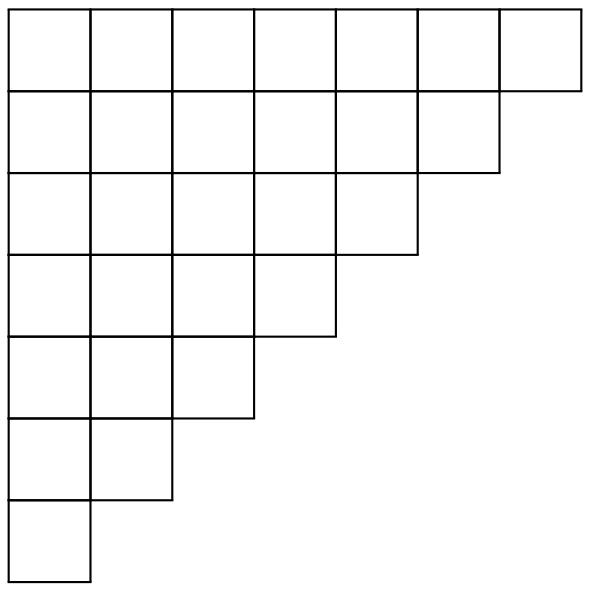

    \centering
    \[ \ydiagram{7,6,5,4,3,2,1} \]
    \caption{A staircase Young diagram $T$ with $R(T)=19$}
    \label{fig:staircase}
\end{figure}
Then $T^{\vee}$ is the staircase with $(r-1)$ steps and $\BC_T = r$ and $\BC_{T^{\vee}} = r-1$. So
$$R(T) = 2P(r) + 2r - 1.$$ 
In particular, $R(T) = 19$ whenever $r = 7$, $8$, or $9$. 
\end{example}

Let us characterize the Young diagrams such that $R(T)=19$. 

\begin{proposition}\label{prop:simplicialchar} Let $1 \leq r \leq  c \leq 9$ be integers and let $T$ be a Young diagram with $r$ rows and $c$ columns. We have $R(T)=19$ if and only if $r\ge 7$ and $T$ is a staircase.
\end{proposition} 

\begin{proof}
    Since the union of the block corners of $T$ and $T^{\vee}$ draws a continuous path from the bottom-left to the top-right corner of the diagram $T$, we have that $\BC_T + \BC_{T^{\vee}} \ge r + c - 1$, with equality if and only if $T^{\vee}$ is a staircase. Morever, note that $P(k)\ge 10 -k$ for any $1\le k\le 9$, with equality if and only if $k\ge 7$. We also have $r-r_{T^\vee}\ge 1$ and $c-c_{T^\vee}\ge 1$.
    So by Corollary \ref{cor:count}, we get 
    $$R(T)\ge 10-r + 10 -c + r+c -1 = 19,$$
    with equality if and only if $r\ge 7$, $T^{\vee}$ is a staircase, and $T$ has exactly one row of maximal length $c$ and one column of maximal length $r$. But the fact that $T^{\vee}$ is a staircase and $T$ has exactly one row of maximal length $c$ and one column of maximal length $r$ means precisely that $T$ is itself a staircase.
\end{proof}

\begin{remark}\label{rem-funexample}
    The geometry of minimal models with simplicial Mori cones can still be quite interesting. For instance, consider a minimal model $Y$ of a Schoen threefold with associated Young diagram $T_{9,9}$. Then, by Theorem \ref{th:main}, the threefold $Y$ admits $18$ primitive divisorial contractions with exceptional divisor $\simeq \PP^2$. Since the contractions are primitive, those $18$ exceptional divisors are disjoint in $Y$. 
    They can be contracted simultaneously, yielding a canonical $\QQ$-factorial Calabi--Yau threefold $Y_0$ with Picard rank $1$.
\end{remark}

We conclude by discussing L-shaped diagrams.

\begin{example}\label{ex-l-shape} Let $2 \leq r, c \leq 9$ be integers and pick $1\leq r' \leq r-1$ and $1\leq c' \leq c-1$. Take an $(r \times c)$ rectangle and remove the $(r' \times c')$ rectangle in the lower right corner. Denote by $T$ the resulting Young diagram. It looks like the letter L, rotated 90 degrees clockwise. 

The complementary diagram $T^{\vee}$ is a $(r' \times c')$ rectangle. So $r_{T^{\vee}} = r'$, $c_{T^{\vee}} = c'$, $\BC_T = r'(c-c') + c'(r-r')$, and $\BC_{T^{\vee}} = r'c'$. We can compute 
$$R(T) = (r - r') \cdot P(c) + (c - c') \cdot P(r) + r'c + rc' - r'c'.$$
In particular, when $r' = r - 1$ and $c' = c - 1$, we have 
$$R(T) = P(c) + P(r) + rc - 1;$$
when $r' = c' =1$, we have 
$$R(T) = (r - 1) \cdot P(c) + (c - 1) \cdot P(r) + c + r - 1.$$
\end{example}

\begin{remark} Following Example \ref{ex-l-shape}, consider the Young diagram $T$ obtained by taking a $(2 \times 9)$ rectangle and removing the $(1 \times 1)$ square in the lower right corner. We get $R(T) = 459$. By Table \ref{tab_rectangle} and Proposition \ref{prop:maxRT} (1), any non-rectangular Young diagram $T'$ with $R(T')\ge 459$ must have $2$ rows and $9$ columns. By Example \ref{ex-l-shape}, we see that the largest number $R(T')$ obtained for a \emph{non-rectangular} Young diagram $T'$ is in fact $459$, and that only our example $T$ above realizes this upper bound.
\end{remark}

\section{The shape of the Mori cone}\label{sec_shape_Mori_cone}

The goal of this section is to provide a formula for the Mori cone of a minimal model of a Schoen threefold. This is achieved in Theorem \ref{thm_Mori_cone_snake_cone}, which describes the Mori cone of a minimal model $Y$ up to isomorphism. Here, two cones are said to be \emph{isomorphic} if
they can be identified by a linear isomorphism between their linear spans that preserves the underlying natural lattices. 

Theorem \ref{thm_Mori_cone_snake_cone} describes the Mori cone of $Y$ in terms of several simpler cones and of two basic operations. The building blocks here are the Mori cones of the two del Pezzo surfaces $\Sigma_1$ and $\Sigma_2$ that arise as bases of the distinguished fibrations of $Y$ (see Subsection \ref{ssec_distinguished_fibration}), and a few simplicial cones, that are used to express the curve classes corresponding to block-corners of the Young diagrams $T$ and $T^{\vee}$ associated to the model $Y$. We use two important operations to write out the formula: the Minkowski sum and a rather natural notion of fiber product for non-degenerate convex cones.

\subsection{Level cones, fiber product, and the Mori cone of a Schoen threefold}\label{ssec_level_cones}

We start by introducing our fiber product of cones. We are not aware of previous work on this operation, but argue that it is rather natural. Any non-degenerate convex cone in $\RR^N$ can be thought of as the cone over a convex subset of an affine chart $\RR^{N-1}$ in $\RR\PP^{N-1}$. Given two convex subsets of $\RR^{N-1}$ and $\RR^{M-1}$, we can take their Cartesian product; it is a convex subset of $\RR^{N+M-2}$. The fiber product simply translates this operation to the cones. To define the fiber product canonically, we will fix a level function on each cone, which makes the relation between the cone and its affine convex slice natural.

\begin{definition}\label{def_level_cone_general} Let $V$, $V_1$, $V_2$ be $\RR$-vector spaces of finite dimension. 
	\begin{enumerate} 
		\item A \emph{level cone} in $V$ is a pair $(\mathcal{C},f)$ consisting of a closed convex cone $\mathcal{C}$ of full dimension in $V$ and a non-zero linear function $f \in \mathcal{C}^{\vee} \setminus \{0\}$. We call $f$ a \emph{level function}.
 		
		\item The \textit{inversion} $(\mathcal{C} ,f)^-$ of a level cone $(\mathcal{C} ,f)^-$ in $V$ is defined as 
		$$(\mathcal{C} ,f)^- \colonec (-C, -f).$$
		It is again a level cone in $V$. 
		
		\item Given level cones $(\mathcal{C}_i, f_i)$ in $V_i$ for $i=1,2$, we define their \textit{fiber product}
        $\left(\mathcal{C}, f\right) = (\mathcal{C}_1,f_1)\cdot (\mathcal{C}_2,f_2)$ 
		by: 
		\begin{align*}
		    \mathcal{C}&\cnec \left\lbrace(c_1,c_2)\in \mathcal{C}_1\times\mathcal{C}_2\mid f_1(c_1)=f_2(c_2)\right\rbrace,\\
            f &\cnec \ol{f_1} + \ol{f_2},
		\end{align*}
        where $\ol{f_i}$ denote the linear form on $V_1 \times V_2$ given by $f_i$ on $V_i$ and zero on the other direct summand.
		We will also write $\mathcal{C} = \mathcal{C}_1 \cdot \mathcal{C}_2$ by a slight abuse of notation. One easily checks that $$\mathcal{C}_1\cdot\mathcal{C}_2 = (\cC_1 \times \cC_2) \cap \ker(\ol{f_1}-\ol{f_2})$$ is a strictly convex closed cone of full dimension in the linear subspace $\ker(\ol{f_1}-\ol{f_2})\subset V_1\times V_2$.
	\end{enumerate}
\end{definition}

\begin{lemma}\label{lem_extremal_ray_fiber_product_general}
    Let $(\mathcal{C}_1,f_1)$ and $(\mathcal{C}_2,f_2)$ be two level cones and let $(\mathcal{C}, f)$ denote their fiber product. Then the extremal rays of $\mathcal{C}$ are the rays obtained as 
    \begin{itemize}
        \item[(i)] $P_1\cdot P_2 = \left\{ (r_1, r_2) \in P_1 \times P_2 \mid f_1(r_1) = f_2(r_2) \right\},$ where $P_i$ is an extremal ray of $\cC_i$ satisfying $f_i(P_i) \neq 0$ for both $i=1,2$.

        \item[(ii)] $\{ (r_1, 0) \mid r_1 \in Q_1\}$ where $Q_1$ is an extremal ray of $\cC_1$ satisfying $f_1(Q_1) = 0$.
        
        \item[(iii)] $\{ (0, r_2) \mid r_2 \in Q_2\}$, where $Q_2$ is an extremal ray of $\cC_2$ satisfying $f_2(Q_2) = 0$. 
    \end{itemize} 
    In particular, the cone $\mathcal{C}$ is polyhedral if and only if $\mathcal{C}_1$ and $\mathcal{C}_2$ both are.
\end{lemma} 

\begin{remark}
Note that when both $f_i$ are contained in the interior of the dual cone $ (\cC_i^{\vee})$, Cases (ii) and (iii) of Lemma \ref{lem_extremal_ray_fiber_product_general} cannot occur.
\end{remark}

\begin{proof}[Proof of Lemma \ref{lem_extremal_ray_fiber_product_general}] The rays in Cases (ii) and (iii) are clearly extremal in the cone $\cC$. For $i=1,2$, let $P_i$ be an extremal ray of $\mathcal{C}_i$ satisfying $f_i(P_i)\neq 0$. Then the fiber product $P\cnec P_1 \cdot P_2$ is a ray in the cone $\mathcal{C}$. We claim that it is an extremal ray. Consider two elements $c = (c_1, c_2), d = (d_1, d_2) \in \mathcal{C}$ such that $c+d \in P$, where we decompose with $c_1, d_1 \in \cC_1$ and $c_2, d_2 \in \cC_2$. Then we have $c_i+d_i \in P_i$. Hence $c_i,d_i\in P_i$ by extremality of $P_i$ in $\mathcal{C}_i$, which implies $c, d\in P$. So $P$ is an extremal ray.

Conversely, let $P$ be an extremal ray of the cone $\mathcal{C}$ and denote by $x = (x_1, x_2)$ a generator of $P$. First, assume $x_2 = 0$. Then $P = \{ (r_1, 0) \mid r_1 \in Q_1\}$ for some ray $Q_1$ of $\cC_1$. The extremality of $P$ clearly implies the extremality of $Q_1$, so we are in Case (ii). Similarly, if $x_1=0$, we are in Case (iii).

Now, assume that both $x_i$ are non-zero. Then $f_1(x_1) = f_2(x_2) > 0$; because otherwise, $(x_1, x_2) = (x_1, 0) + (0, x_2)$ is a decomposition in $\cC$. Letting $P_i \subset \cC_i$ be the ray generated by $x_i$, we have $P = P_1 \cdot P_2$. Suppose now that one of the two $P_i$ is not extremal; say $P_1$. Then we can write $x_1 = y + z$ with $y, z \in \cC_1 \setminus \{0\}$ such that $y$ and $z$ are not proportional. Then $f_1(y), f_1(z) > 0$. Set $t \colonec f_1(y) / f_1(x_1) \in (0, 1)$. We may write 
$$x = (x_1, x_2) = \left( y, t x_2 \right) + \left( z, (1 - t) x_2 \right),$$
and $\left( y, t x_2 \right), \left( z, (1 - t) x_2 \right) \in \cC$. This contradicts the extremality of $P$. So $P_1$ and $P_2$ are extremal and we are in Case (i).

The last assertion follows immediately from the classification of the extremal rays of $\mathcal{C}$ and from the fact that a cone is polyhedral if and only if it has finitely many extremal rays.
\end{proof}

\begin{remark}
    If the cones $\mathcal{C}_1$ and $\mathcal{C}_2$ are rational polyhedral and their level functions $f_1,f_2$ are defined over $\QQ$, then their fiber product is rational polyhedral with a level function $f$ defined over $\QQ$. We thus say that a level cone is rational polyhedral when its underlying cone is rational polyhedral and its level function is defined over $\QQ$.
\end{remark}

\begin{example}\label{ex_two_level_cones} These are two crucial examples of level cones used in this paper. 
\begin{enumerate}
    \item The level cone $\Delta(n)$ is defined as the closed positive orthant in $\RR^n$, namely, 
    $$\{ (x_1, \dots, x_n) \in \RR^n : x_1, \dots, x_n \geq 0 \},$$
    together with the linear function $\delta_n \colon (x_1, \dots, x_n) \mapsto x_1 + \cdots + x_n$ given by the sum of the standard coordinates on $\RR^n$. We endow $\RR^n$ with the natural lattice $\ZZ^n$ of integral points.
    
    \item Let $Z$ be a normal projective variety with $-K_Z$ nef $\QQ$-Cartier but not numerically trivial. The level cone $(\NE(Z), -K_Z)$ is defined as the Mori cone of $Z$ in the space of curves $N_1(Z)_{\RR}$ (endowed with the natural lattice of curve classes $N_1(Z)$), together with the linear function given by intersecting with $-K_Z$. 
    This linear function is in $(\NE(Z)^{\vee})^{\circ} = \Amp(Z)$ if and only if $-K_Z$ is ample. 
\end{enumerate}
\end{example}

Using this new formalism, we can already give a convenient description of the Mori cone of a Schoen threefold.

\begin{corollary}\label{cor_Mori_cone_fiber_product} Let $X=S_1\ptimes S_2$ be a Schoen threefold as in Setting \ref{setting_Schoen_threefold}. Then the Mori cone $\NE(X)$ is naturally isomorphic to the fiber product of the level cones $(\NE(S_1), -K_{S_1})$ and $(\NE(S_2), -K_{S_2})$. 
\end{corollary}

\begin{proof} The first paragraph of Section \ref{ssec-schoen-cones} provides an exact sequence of torsion free $\ZZ$-modules
\[0\to \ZZ \to  N^1(S_1)\oplus N^1(S_2)\overset{(p_1^*,p_2^*)}{\looongrightarrow} N^1(X)\to 0,\]
where the first morphism is defined by $1\mapsto K_{S_1}-K_{S_2}$. Dualizing yields an exact sequence
$$0\to \ZZ \leftarrow N_1(S_1)\oplus N_1(S_2)\overset{({p_1}_*,{p_2}_*)}{\looongleftarrow} N_1(X)\leftarrow  0,$$
where the last morphism is defined by $(\xi_1,\xi_2)\mapsto K_{S_1}\cdot \xi_1 - K_{S_2}\cdot \xi_2$. It induces a lattice-preserving linear isomorphism
$\tau\colon N_1(X)_{\RR} \to V_{\RR},$
where
$$V_{\ZZ}\cnec \{(\xi_1,\xi_2)\in N_1(S_1)\times N_1(S_2)
 \mid -K_{S_1}\cdot \xi_1 = -K_{S_2}\cdot \xi_2\}.$$
Denote by $\mathcal{C}$ the fiber product of $(\NE(S_1), -K_{S_1})$ and $(\NE(S_2), -K_{S_2})$. It is a full-dimensional cone in the subspace $V_{\RR}$. We notice that
 $$\cC = \left(\NE(S_1)\oplus \NE(S_2)\right)\cap V_{\RR}.$$
To conclude, we will prove that 
$$\tau(\NE(X)) = \left(\NE(S_1)\oplus \NE(S_2)\right)\cap V_{\RR}.$$
The direct inclusion is clear. For the other inclusion, it is enough to check that for a nef class $D$ on $X$ and for $C\in \cC$, we have $D\cdot C \ge 0$. By the the description of the nef cone of $X$ (Proposition \ref{prop_decomposition_cones}), we may write $D=p_1^*D_1+p_2^*D_2$ for nef classes $D_1,D_2$ on $S_1$ and $S_2$, and $C=(\xi_1,\xi_2)\in \NE(S_1)\oplus \NE(S_2)$. Now, the projection formula immediately yields
$$D\cdot C = D_1\cdot \xi_1 + D_2\cdot \xi_2 \ge 0,$$
as wished.
\end{proof}

\begin{remark}
    Alternatively, we can also compare the extremal rays of $\NE(X)$ and of the fiber product $(\NE(S_1), -K_{S_1})\cdot(\NE(S_2), -K_{S_2})$ using Proposition \ref{prop_mori_cone_schoen} and Lemma \ref{lem_extremal_ray_fiber_product_general}. Of course, $\tau$ induces a one-to-one correspondence between them.
\end{remark}

\subsection{Snake product}

Since we have classified the extremal rays of the Mori cones of the non-trivial minimal models of the Schoen threefold, we can also try to provide a better description of these Mori cones.
To do this, we induce a new operation on convex cones, the so-called \textit{snake product}.
Recall that level cones and their fiber products are defined in Definition \ref{def_level_cone_general}.

\begin{definition}\label{def_snake_cone}
Let $k$ be a positive integer. Let $\mathbf{A} = ( (A_i,\alpha_i),\, 0\le i\le k)$ and $\mathbf{B} = ( (B_i,\beta_i),\, 0\le i\le k)$ be two ordered collections of level cones. Consider the vector space
\begin{equation}\label{eq_ambient_space}
	V \colonec \Span A_0 \oplus \Span B_0\oplus \cdots \oplus \Span A_k\oplus \Span B_k.
\end{equation}
The {\it snake cone} $S(\mathbf{A}, \mathbf{B})$ associated to $\bA$ and $\bB$, or the \textit{snake product of $\bA$ and $\bB$} is defined as the Minkowski sum
$$S(\bA, \bB) = \sum_{i=0}^{k}(A_i,\alpha_i)\cdot (B_i,\beta_i) + \sum_{j=0}^{k-1} (A_{j+1},\alpha_{j+1})^-\cdot (B_{j},\beta_{j})^-$$
in $V$. Here, once we have formed all relevant fiber products, we may forget the level function and embed the resulting cones in $V$ before taking the Minkowski sum. 
\end{definition}

Let us give one remark about Definition \ref{def_snake_cone}: It extends naturally to the case when $k = 0$, where the snake cone shall be defined as the fiber product $(A_0, \alpha_0)\cdot (B_0, \beta_0)$.

We can already compute an example of a snake product for $k=1$.

\begin{example}\label{ex_special_snake_cone} Let $k = 1$ and assume that $(A_1,\alpha_1) = (B_0,\beta_0) = \Delta(1)$ are halflines. Let  
$$V \colonec \Span A_0 \oplus \RR \oplus \RR \oplus \Span B_1.$$
We compute the relevant fiber products
\begin{align*}
    C_{00} &\colonec (A_0, \alpha_0) \cdot (B_0, \beta_0) = \{ (v, \alpha_0(v), 0, 0) \in V \mid v \in A_0 \} \cong (A_0,\alpha_0),\\
    C_{11} &\colonec (A_1, \alpha_1) \cdot (B_1, \beta_1) = \{ (0, 0, \beta_1(w), w) \in V \mid w \in B_1 \} \cong (B_1,\beta_1),\\
    C_{10} &\colonec (A_1, \alpha_1)^- \cdot (B_0, \beta_0)^- = \{ (0, t, t, 0) \in V \mid t \leq 0 \} \simeq \Delta(1).
\end{align*}
It is not hard to see that we have a direct sum
$$\Span(C_{00}) \oplus \Span(C_{11}) \oplus \Span(C_{10})=V.$$ Hence, we derive a simpler expression for the snake product 
$$S \simeq A_0 \oplus B_1 \oplus \RR_{\geq 0}.$$ As a result, $S^{\vee} \simeq A_0^{\vee} \oplus B_1^{\vee} \oplus \RR_{\geq 0}$, where the dual $(\cdot)^{\vee}$ is taken in the vector space spanned by each cone respectively. 
\end{example}

We prove basic properties of the snake product as an operation.

\begin{lemma}\label{lem_snake_cone} 
Let $k$ be a positive integer. Let $\mathbf{A} = ( (A_i,\alpha_i),\, 0\le i\le k)$ and $\mathbf{B} = ( (B_i,\beta_i),\, 0\le i\le k)$ be two ordered collections of level cones and let $S = S(\bA, \bB)$ be their snake product. Assume that $\alpha_i \in (A_i^{\vee})^{\circ}$ and $\beta_i \in (B_i^{\vee})^{\circ}$ for all $0 \leq i \leq k$.

	\begin{enumerate}
		\item The cone $S$ is a strictly convex closed cone.

		\item The linear projection
		$$V \twoheadrightarrow {\rm Span}\, A_0 \oplus {\rm Span}\, B_k$$
		sends the snake cone $S$ to the direct sum of the two cones $A_0\oplus B_k$.

        \item The linear span of $S$ is the hyperplane 
		$$\ker(\ol{\alpha_0}+\cdots+\ol{\alpha_k} - \ol{\beta_0} - \cdots - \ol{\beta_k}) \ \subset \ V.$$ 
		Here $\ol{\alpha_i}$ and $\ol{\beta_i}$ denote the extensions of $\alpha_i\colon \Span A_i\to \RR$ and $\beta_i\colon \Span B_i\to \RR$ by zero on all the other summands of the direct sum decomposition \eqref{eq_ambient_space}, respectively.

		\item  The set of extremal rays of $S$ is the union of the sets of extremal rays of $(A_i,\alpha_i)\cdot (B_i,\beta_i) \ (0\le i\le k)$ and $(A_{i+1},\alpha_{i+1})^-\cdot (B_{i},\beta_{i})^- \ (0\le i\le k-1)$. In other words, it is the disjoint union of
        \begin{itemize}
            \item the set $\{P\cdot Q' \mid P, Q \mbox{ extremal rays of }A_i, B_i,\; 0\le i\le k \}$ and
            \item the set $\{-(P'\cdot Q') \mid P', Q' \mbox{ extremal rays of }A_{i+1}, B_{i},\; 0\le i\le k-1\}.$
        \end{itemize}
		In particular, the snake cone $S$ is polyhedral if and only if the cones $A_i$ and $B_i$ are polyhedral for all $0 \leq i \leq k$.
	\end{enumerate}
\end{lemma}

\begin{proof} We first prove (1). We let 
$$\cC_+ \colonec \sum_{i=0}^{k}(A_i,\alpha_i)\cdot (B_i,\beta_i) \quad \text{and} \quad \cC_- \colonec \sum_{j=0}^{k-1} (A_{j+1},\alpha_{j+1})^-\cdot (B_{j},\beta_{j})^-$$
which are embedded into $V$. First note that the Minkowski sums used in defining $\cC_+$ and $\cC_-$ are in fact direct sums of cones; see \cite[Theorem 3.5 and below]{Ro70}. In particular, as they are direct sums of strictly convex cones, both $\cC_+$ and $\cC_-$ are strictly convex cones themselves. Since their summands are also closed cones, both $\cC_+$ and $\cC_-$ are closed cones by Lemma \ref{lem_sum_cone} (2) applied inductively.

To prove that $S$ is strictly convex and closed, by Lemma \ref{lem_sum_cone} (2) again, it is enough to define a linear function $\sigma\colon V\to \RR$ that takes positive values on $S\setminus\{0\}$. We set
$$\sigma(x) \cnec \sum_{i=0}^k \  (2i+1) \beta_i(b_i) - 2i \,\alpha_i(a_i),$$
for any $x = (a_0, b_0, \dots, a_k, b_k) \in V\cong \Span A_0 \oplus \Span B_0\oplus \cdots \oplus \Span A_k\oplus \Span B_k.$

To check that $\sigma$ takes positive values on $S\setminus\{0\}$, by convexity, it is enough to check that $\sigma$ takes positive values on each fiber product:
\begin{enumerate}
    \item[(i)] $(A_i,\alpha_i)\cdot (B_i,\beta_i)\subset V$ 
for $0\le i\le k$,
    \item[(ii)] and 
$(A_{j+1},\alpha_{j+1})^-\cdot (B_{j},\beta_{j})^- $
for $0\le j\le k-1$.
\end{enumerate}
 
For (i), we take $x\in (A_i,\alpha_i)\cdot (B_i,\beta_i)\setminus\{0\}$. We have $\alpha_i(a_i) = \beta_i(b_i) > 0$, and hence 
$$\sigma(x) = (2i+1) \cdot \beta_i(b_i) - 2i \cdot \alpha_i(a_i) = \beta_i(b_i) > 0.$$

For (ii), we take $x \in (A_{j+1},\alpha_{j+1})^-\cdot (B_{j},\beta_{j})^- \setminus\{0\}$. We have $\alpha_{j+1}(a_{j+1}) = \beta_j(b_j) < 0$, and hence 
$$\sigma(x) = (2j+1) \cdot \beta_j(b_j) - 2(j+1) \cdot \alpha_{j+1}(a_{j+1}) = -\beta_j(b_j) > 0.$$
This proves (1).

Next we prove (2). Clearly the projection $\pi\colon V \twoheadrightarrow \Span A_0\oplus\Span B_k$ sends all summands of $S$ of the form $A_i\cdot B_i$ with $i\ge 1$ or $A_{j+1}\cdot B_{j}$ with $j\le k - 2$ to zero. Hence, we have
	$$\pi(S) = \pi(A_0\cdot B_0 \oplus A_k\cdot B_k) = A_0 \oplus B_k,$$
	using that $k\ge 1$ to see that the sums are direct and to get the last equality.
	
In what follows, we show (3) and (4). Let $W_+$ and $W_-$ be the respective linear spans of the cones $\cC_+$ and $\cC_-$ in $V$. Note that the span of the snake cone $S$ is the linear subspace $W_++W_-$ of $V$. Since the sums defining $\cC_+$ and $\cC_-$ are direct sums, it is easy to describe $W_+$ and $W_-$, indeed:
	\begin{equation*}
    \begin{split}
    W_+ &= \left\{ (a_0, b_0, \dots, a_k, b_k) \in V \mid \alpha_i(a_i) = \beta_i(b_i) \text{ for } 0 \leq i \leq k \right\},\\
	W_- &= \left\{(a_0, b_0, \dots, a_k, b_k) \in V \;\left\lvert\; 
    \begin{split}
    &a_0 = b_k = 0, \\
    &\alpha_{j+1}(a_{j+1}) = \beta_j(b_j) \text{ for } 0 \leq j \leq k-1
    \end{split}
    \right.
    \right\}.
    \end{split}
    \end{equation*}
Now it is easy to compute the intersection
\begin{equation*}
		W_+ \cap W_- = \left\{(a_0, b_0, \dots, a_k, b_k) \in V \;\left\lvert\; 
    \begin{aligned}
    &a_0 = b_k = 0,\\
    &a_i\in\ker\alpha_{i} \text{ for } 0 \leq i \leq k,\\
    &b_j \in \ker\beta_j \text{ for }0 \leq j \leq k-1
    \end{aligned}\right.
    \right\}.
	\end{equation*}
	In particular, we have
	$\dim W_+ = \dim V - (k+1)$, and $\dim W_- = \dim V - k,$ and $\dim(W_+ \cap W_-) = \dim V - (2k+1)$, so the linear subspace $W_+ + W_-$ is a hyperplane in $V$. Clearly, the linear function
    $$\gamma\cnec \ol{\alpha_0}+\cdots+\ol{\alpha_k} - \ol{\beta_0} - \cdots - \ol{\beta_k},$$ is non-zero on $V$ and satisfies
    $W_+ + W_- \subset \ker(\gamma)$. They have the same dimension, so (3) is proved.
	
	We finally prove (4). By Lemmas \ref{lem_extremal_ray_sum_of_cones} (2) and \ref{lem_extremal_ray_fiber_product_general}, it suffices to show 
    $$W_- \cap \cC_+ = W_+ \cap \cC_- = \{0\},$$
    where $\cC_+$ and $\cC_-$ are both viewed as cones of lower dimension inside $V$. Fix $\varepsilon\in\{+,-\}$. We want to show that $W_+\cap W_- \cap \cC_{\varepsilon} =\{0\}$.
    
    Let $x = (a_0, b_0, \dots, a_k, b_k) \in \left(W_+ \cap W_- \cap \cC_\varepsilon\right) \setminus \{0\}$. Then by the description of $W_+ \cap W_-$, we have $a_0 = b_k = 0$, $a_i \in \ker\alpha_i$, and $b_j \in \ker\beta_j$ for $0 \leq i \leq k$, $0 \leq j \leq k-1$. Since $x$ belongs to the cone $\cC_{\varepsilon}$ and is non-zero, we can write it as a  positive linear combination involving elements in the summands of $\cC_{\varepsilon}$. Moreover, since we have assumed that for every $0\le m\le k$, we have $\alpha_m \in \left( (A_m)^{\vee} \right)^{\circ}$ and $\beta_m \in \left( (B_m)^{\vee} \right)^{\circ}$ , we can find
    \begin{itemize}
        \item if $\varepsilon=+$, an integer $i$ such that $\overline{\alpha_i}(x)=\overline{\beta_i}(x) > 0$;
        \item if $\varepsilon=-$, an integer $j$ such that $\overline{\alpha_{j+1}}(x)=\overline{\beta_j}(x) < 0$.
    \end{itemize}
    In both cases, we obtain a contradiction. This completes the proof of (4). 
\end{proof}

\subsection{Mori cones of the other minimal models}

We can now describe the Mori cones of all non-trivial minimal models of a Schoen threefold as certain snake products. Recall that two cones are \textit{isomorphic} if they can be identified by a linear isomorphism between their linear spans that preserves the natural underlying lattices.

	\begin{theorem}\label{thm_Mori_cone_snake_cone}
    Let $\alpha\colon X\dashrightarrow Y$ be a minimal model of a Schoen threefold as in Setting \ref{setting_collection} and let $\pi_i \colon Y \to \Sigma_i$ be its two distinguished fibrations constructed in Section \ref{ssec_distinguished_fibration}. Let $T$ be the Young diagram associated to $Y$ and let $R_1,\ldots, R_k$ denote the block corners of $T$, listed from the bottom-left to the top-right. 
    Then the Mori cone $\NE(Y)$ is isomorphic to the snake product $S(\mathbf{A}, \mathbf{B})$ of the following two collections of level cones:
    \begin{equation*}
        \begin{split}
            \mathbf{A} & = \left( \NE(\Sigma_1);\;  \Delta(c_{R_i}) ,\, 1\le i\le k \right), \\
    \mathbf{B} &= \left( \Delta(r_{R_{i}}),\, 1\le i\le k;\; \NE(\Sigma_2)\right).
        \end{split}
    \end{equation*}
	\end{theorem}

\begin{proof} Let $c$ and $r$ denote the number of columns and rows of $T$. Let $\Sigma^1_1,\ldots,\Sigma^c_1$ denote the designated rational sections of the distinguished fibration $\pi_1\colon Y\to \Sigma_1$ and let $\Sigma^1_2,\ldots,\Sigma^r_2$ denote the designated rational sections of the distinguished fibration $\pi_2\colon Y\to \Sigma_2$ (see Definition \ref{def_designated_rational_section}). The natural partition of the rows of $T$ into the different block rows yields a natural decomposition of ordered sets
$$\{1,\ldots,c\} = \{1,\ldots, c_{R_1}\}\sqcup \{1,\ldots, c_{R_2}\}\sqcup \ldots\sqcup \{1,\ldots, c_{R_k}\}.$$
We have a similar decomposition for columns of $T$. With this convention in mind, let us introduce $(e_u,\,{1\le u\le r})$ and $(f_v,\, 1\le v\le c)$, the standard bases of 
$$V_r = \mathop{\bigoplus}\limits_{i=1}^k \ZZ^{r_{R_i}} \quad \text{and} \quad V_c = \mathop{\bigoplus}\limits_{i=1}^k \ZZ^{c_{R_i}}$$ 
respectively. We define the following morphism of $\ZZ$-modules
\begin{equation}\label{eq_explicit_action_tau}
    \begin{split}
\tau\colon N_1(Y) &\to N^1(\Sigma_1) \oplus
V_c
\oplus
V_r
\oplus 
N^1(\Sigma_2)\\
\xi &\mapsto 
{\pi_1}_*(\xi) - \sum_{u=1}^r (\xi\cdot \Sigma_2^u)e_u  
- \sum_{v=1}^c (\xi\cdot \Sigma_1^v)f_v + {\pi_2}_*(\xi).
    \end{split}
\end{equation}

This is the dual of the surjective linear map $b$ appearing in the short exact sequence (\ref{eq-ses-n1model}) in Lemma \ref{lem_n1dec}. Thus, it is injective and, in the notation of Lemma \ref{lem_n1dec}, its image is the kernel of the linear form $a(1)$ on $N^1(\Sigma_1) \oplus
V_c
\oplus
V_r
\oplus 
N^1(\Sigma_2)$. By Lemma \ref{lem_snake_cone} (3), this kernel is precisely the span of the snake cone $S$. So corestricting to the image, we get a linear isomorphism
$$\tau\colon N_1(X)_{\RR}\to \Span_{\RR} S$$
preserving the natural lattices on both sides.

To conclude, it suffices to show that $\tau$ induces a one-to-one correspondence between the extremal rays of the strictly convex closed cones $\NE(Y)$ and $S$, which are listed as follows. The extremal rays of $\NE(Y)$ are classified by Corollary \ref{cor_otherpresentation}, while the extremal rays of $S$ are listed in Lemma \ref{lem_snake_cone} (4). We claim that $\tau$ induces one-to-one correspondences between the following subsets of extremal rays:
\begin{enumerate}
    \item The extremal rays of the cones $\NE(\Sigma_1^v)$ with $1\le v\le c$ labeling a column of length $r$ correspond to the extremal rays of the fiber product $(A_0,\alpha_0)\cdot (B_0,\beta_0)$.
     \item The extremal rays of the cones $\NE(\Sigma_2^u)$ with $1\le u\le r$ labeling a row of length $c$ correspond to the extremal rays of the fiber product $(A_k,\alpha_k)\cdot (B_k,\beta_k)$.
     \item For each fixed $1\le m\le k$, the extremal rays spanned by the curve classes $[C_{uv}],$ where $(u,v)$ ranges the block corner $R_m$ of $T$, correspond to the extremal rays of the fiber product $(A_m,\alpha_m)^-\cdot (B_{m-1},\beta_{m-1})^-$.
     \item For a fixed $1\le m\le k-1$, let $S_m$ denote the block corner of the complementary diagram $T^{\vee}$ that has the same rows as $R_m$ and the same columns as $R_{m+1}$; the extremal rays spanned by the curve classes $[\ell_i\ptimes m_j],$ where $(i,j)$ ranges $S_m$, correspond to the extremal rays of the fiber product $(A_m,\alpha_m)\cdot (B_m,\beta_m)$.
\end{enumerate}

We now check each of the claimed correspondences:
\begin{enumerate}
    \item Fix $1\le v\le c$ labeling a column of length $r$, i.e., $1 \le v\le c_{R_1}$. By \eqref{eq_explicit_action_tau}, any element $\xi$ in the cone $\NE(\Sigma_1^v)$ is sent to 
    $$\tau(\xi) =  {\pi_1}_*(\xi) - (K_{\Sigma_1^v}\cdot \xi) f_v.$$
    Since $\Sigma_1^v$ is a section of $\pi_1$, the cone $\NE(\Sigma_1^v)$ is in fact sent by $\tau$ to the subcone 
    $$\{\xi + rf_v\mid \xi \in \NE(\Sigma_1), r\in\RR \text{ with } -K_{\Sigma_1}\cdot \xi = r\}.$$
    This subcone is exactly the fiber product of the level cone $\NE(\Sigma_1)$ with the extremal ray $\RR_{> 0}f_v$ of $\Delta(c_{R_1})$. Thus, the extremal rays of $\NE(\Sigma_1^v)$ are sent to the extremal rays of the form $P \cdot (\RR_{> 0}f_v)$ of the fiber product $\NE(\Sigma_1)\cdot\Delta(c_{R_1})$, with $P$ ranging among the extremal rays of $\NE(\Sigma_1)$.
    
    Varying $v$ between $1$ and $c_{R_1}$, by Lemma \ref{lem_extremal_ray_fiber_product_general}, we obtain all of the extremal rays of the fiber product $\NE(\Sigma_1)\cdot\Delta(c_{R_1})$.
    
    \item The argument is essentially the same as in Case (1) by symmetry.
    
    \item Fix $1\le m\le k$. For each cell $(i,j)$ in the block corner $R_m$ of $T$, we have $\tau([C_{ij}]) = -e_i - f_j$ by Proposition \ref{prop_flopped_curves} and since $C_{ij}$ is contracted by both $\pi_1$ and $\pi_2$. By Lemma \ref{lem_extremal_ray_fiber_product_general}, the extremal rays of the fiber product $(A_m,\alpha_{m})^-\cdot (B_{m-1},\beta_{m-1})^- = \Delta(r_{R_m})^-\cdot \Delta(c_{R_m})^-$ are precisely the rays spanned by the $-e_i - f_j$, with $i$ ranging the rows of $R_m$ and $j$ the columns.
    
    \item The argument here is similar to the one for Case (3). Fix $1\le m\le k-1$. For each cell $(i,j)$ in the block corner $S_m$ of $T^{\vee}$, we have $\tau([\ell_i\ptimes m_j]) = e_i + f_j$. By Lemma \ref{lem_extremal_ray_fiber_product_general} again, the extremal rays of the fiber product $(A_m,\alpha_{m})\cdot (B_{m},\beta_{m}) = \Delta(r_{R_m})\cdot \Delta(c_{R_{m+1}})$ are precisely the rays spanned by the $e_i + f_j$, with $i$ ranging the rows of $R_m$ and $j$ the columns of $R_{m+1}$.
\end{enumerate}
This completes the proof of this theorem. 
\end{proof}

This theorem allows to describe the nef cone of the simplest non-trivial minimal model of a Schoen threefold, that is obtained by flopping a single $(-1,-1)$-curve. To some extent, it illustrates that the extremal rays of the nef cone of a non-trivial minimal model of a Schoen threefold may be much more numerous than those of the Mori cone. By duality, we can equivalently note that the extremal rays of the Mori cone are much easier to describe than its facets.

\begin{example}\label{ex_nef_cone_certain_minimal_model} Let $Y$ be a minimal model obtained from a Schoen threefold $X=S_1\ptimes S_2$ by flopping one curve of the form $\ell\ptimes m$, with $\ell\subset S_1$ and $m\subset S_2$ two $(-1)$-curves. (See Proposition \ref{prop-markedMMsample} for a proof that $Y$ is projective.) 
The associated Young diagram is the $1\times 1$ square, earlier denoted by $T_{1,1}$. 

By Theorem \ref{thm_Mori_cone_snake_cone} and Example \ref{ex_special_snake_cone}, we have 
$$\NE(Y) \simeq \NE(\Sigma_1) \oplus \NE(\Sigma_2) \oplus \RR_{\geq 0} \quad \text{and} \quad \Nef(Y) \simeq \Nef(\Sigma_1) \oplus \Nef(\Sigma_2) \oplus \RR_{\geq 0},$$
where both $\Sigma_i$ are smooth del Pezzo surfaces of degree 1. 
By \cite[Section 8.2.6]{Dol12}, \cite[Section 2.1]{CCF19}, the nef cone of a del Pezzo surface of degree $1$ has $2160 + 17280 = 19440$ extremal rays. Hence, the nef cone of $Y$ has $19440 \times 2 + 1= 38881$ extremal rays. 

More generally, one could count the number of faces of the Mori cone of $Y$ in each dimension by relating them to the faces of the Mori cone of a del Pezzo surface of degree $1$. Those are in one-to-one correspondence with the faces of the so-called \textit{Gosset polytope} $4_{21}$; see \cite{Lee12} for more details on this polytope and its relationship with del Pezzo surfaces of degree $1$.
\end{example}

    \bibliographystyle{alpha}
	\bibliography{Mov}
	
\end{document}